\documentclass[a4paper]{amsart}
\usepackage[margin=2.5cm]{geometry}
\usepackage{amssymb,mathtools}
\usepackage{microtype}
\usepackage{etoolbox}
\patchcmd{\abstract}{\leftmargin3pc}{\leftmargin1pc}{}{}
\usepackage{booktabs,array,longtable,multirow}
\usepackage[shortlabels]{enumitem}
\usepackage{placeins}
\usepackage{graphicx}
\usepackage{xcolor}
\usepackage{colortbl}
\usepackage{tikz}
\usetikzlibrary{arrows.meta,calc,decorations.markings}
\usepackage[hidelinks]{hyperref}

\hypersetup{
  pdftitle={Joint signature sequences and the affine classification of intersections of two quadrics},
  pdfauthor={Weixun Deng, Rilun Xia, Xiaohong Jia}
}

\setlist{itemsep=2pt,topsep=4pt}
\AtBeginDocument{\setlength{\LTcapwidth}{\textwidth}}
\newtheorem{theorem}{Theorem}[section]
\newtheorem{proposition}[theorem]{Proposition}
\newtheorem{lemma}[theorem]{Lemma}
\newtheorem{corollary}[theorem]{Corollary}
\theoremstyle{definition}
\newtheorem{definition}[theorem]{Definition}
\newtheorem{example}[theorem]{Example}
\newtheorem{remark}[theorem]{Remark}

\newcommand{\RR}{\mathbb{R}}
\newcommand{\CC}{\mathbb{C}}
\newcommand{\PP}{\mathbb{P}}
\newcommand{\QQ}{\mathbb{Q}}
\newcommand{\FF}{\mathbb{F}_2}
\newcommand{\Nb}{N_{\mathrm{b}}}
\newcommand{\Nu}{N_{\mathrm{u}}}
\newcommand{\X}{\mathcal{X}}
\newcommand{\Xa}{X_{\mathrm{aff}}}
\newcommand{\Hinf}{H_\infty}
\newcommand{\one}{\mathbf{1}}
\newcommand{\In}{\operatorname{sig}}
\newcommand{\ip}{i^{+}}
\newcommand{\im}{i^{-}}
\newcommand{\rank}{\operatorname{rank}}
\newcommand{\corank}{\operatorname{corank}}
\newcommand{\sgn}{\operatorname{sgn}}
\newcommand{\ord}{\operatorname{ord}}
\newcommand{\adj}{\operatorname{adj}}
\newcommand{\disc}{\operatorname{disc}}
\newcommand{\diag}{\operatorname{diag}}
\newcommand{\hyp}{\textup{(Reg)}}
\newcommand{\Disk}{\mathbb{D}}
\newcommand{\M}[1]{\hyperref[type:#1]{\textsf{#1}}}
\newcommand{\route}[1]{\textsf{#1}}
\makeatletter
\newcommand{\figcaption}{\def\@captype{figure}\caption}
\renewcommand{\paragraph}{\@startsection{paragraph}{4}{\z@}{\z@}{-\fontdimen2\font}{\normalfont\itshape}}
\makeatother
\definecolor{cA}{HTML}{1565C0}
\definecolor{cB}{HTML}{D04A23}
\definecolor{cC}{HTML}{17845E}
\definecolor{cD}{HTML}{8753A1}

\title[Affine classification of intersections of two quadrics]{Joint signature sequences and the affine classification of intersections of two quadrics}

\newcommand{\sharedaffiliation}{State Key Laboratory of Mathematical Sciences,
  Academy of Mathematics and Systems Science, Chinese Academy of Sciences, Beijing, China
  and University of the Chinese Academy of Sciences, Beijing, China}

\author{Weixun Deng}
\address[W.D.]{\sharedaffiliation}
\email{\href{mailto:wxdeng@amss.ac.cn}{wxdeng@amss.ac.cn}}

\author{Rilun Xia}
\address[R.X.]{\sharedaffiliation}
\email{\href{mailto:xiarilun@amss.ac.cn}{xiarilun@amss.ac.cn}}

\author[Xiaohong Jia]{Xiaohong Jia$^{*}$}
\address[X.J.]{\sharedaffiliation}
\email{\href{mailto:xhjia@amss.ac.cn}{xhjia@amss.ac.cn}}
\thanks{$^{*}$\,Corresponding author (\href{mailto:xhjia@amss.ac.cn}{\texttt{xhjia@amss.ac.cn}}).}

\date{}
\subjclass[2020]{14P25, 14H50, 15A22, 14Q05, 65D18}
\keywords{Intersection of quadrics, pencil of quadrics, signature sequence, real algebraic curve, affine classification, spectral sequence}

\begin{document}

\begin{abstract}
We classify the intersections of two linearly independent real quadrics in $\RR^3$ with a regular homogenized pencil and obtain exactly $148$ affine morphologies.
Each morphology describes the topology of the real affine curve and specifies which parts lie on each complex irreducible component.
We record the degree, multiplicity and geometric genus of each component and specify how complex conjugation permutes the components.
At each finite real singularity of the reduced curve, we also record the local analytic type and branch incidences.
We first use the spectral sequences of Agrachev and Lerario to derive two counting formulas valid for arbitrary pairs of real quadrics.
The formulas give the number of bounded connected components of the real affine intersection and, when finite, the number of real points at infinity.
When the homogenized pencil is regular, we then prove that the joint signature record of the pencil and its restriction to the plane at infinity determines the affine morphology.
On a common parameter circle, we record both index functions and mark the real roots of each nonzero characteristic polynomial with their multiplicities.
We also record Jordan block data when necessary.
The resulting exact classification algorithm runs in time polynomial in the bit size of the rational input.
\end{abstract}

\vspace*{-22pt}
\maketitle
\vspace{-5pt}

\section{Introduction}\label{sec:intro}

\subsection{Background}\label{subsec:background}

Quadric surfaces such as spheres, ellipsoids, cylinders and cones are widely used in computer graphics and geometric modeling.
In collision detection, pairs of objects with disjoint bounding ellipsoids can be excluded from further testing~\cite{CCWKE09,JTMW20,WWK01}.
Quadric intersections also play a central role in computer-aided design and manufacturing (CAD/CAM)~\cite{TWMW09}.
In Boolean operations on solids bounded by quadric patches, the intersection curves determine where to trim the patches and join the remaining pieces~\cite{YJWYXY25}.
Constructing the resulting boundary requires tracing the curves and determining how the branches are connected.
Parametrization and classification are two fundamental problems in the study of quadric intersection curves.

In the 1970s, Levin~\cite{Lev76,Lev79} developed a parametrization method based on the \emph{pencil} generated by two quadrics.
Write the two equations in homogeneous coordinates as $u^{\mathsf T}A_i u=0$, where $A_1$ and $A_2$ are real symmetric $4\times4$ matrices.
The pencil consists of all quadrics of the form
\[
 u^{\mathsf T}M(\lambda,\mu)u=0,\qquad M(\lambda,\mu)=\lambda A_1+\mu A_2,\qquad [\lambda:\mu]\in\PP^1(\RR).
\]
Any two distinct members of the pencil intersect in the original curve.
Levin chose a ruled member, that is, a quadric swept out by a one-parameter family of lines.
Intersecting each line with a second member gives a quadratic equation.
Solving the equation generally introduces the square root of a quartic in the parameter indexing the lines.
Wang, Goldman and Tu~\cite{WGT03} used the roots of this quartic to classify irreducible intersections and obtain rational parametrizations in the singular case.
Wang, Joe and Goldman~\cite{WJG02} instead projected the intersection from a point on the curve onto a plane and used the resulting cubic to classify and parametrize the space curve.
For quadrics defined over~$\QQ$, Dupont et al.~\cite{DLLP08a,DLLP08b,DLLP08c} developed exact parametrization algorithms.
The number of distinct square roots in the coefficients of the resulting parametrizations exceeds the minimum by at most one.
A single algorithm handles smooth quartics.
For singular intersections, Dupont et al.\ classified the pencils over~$\RR$ and devised an algorithm for each case.

\begin{figure}[t]
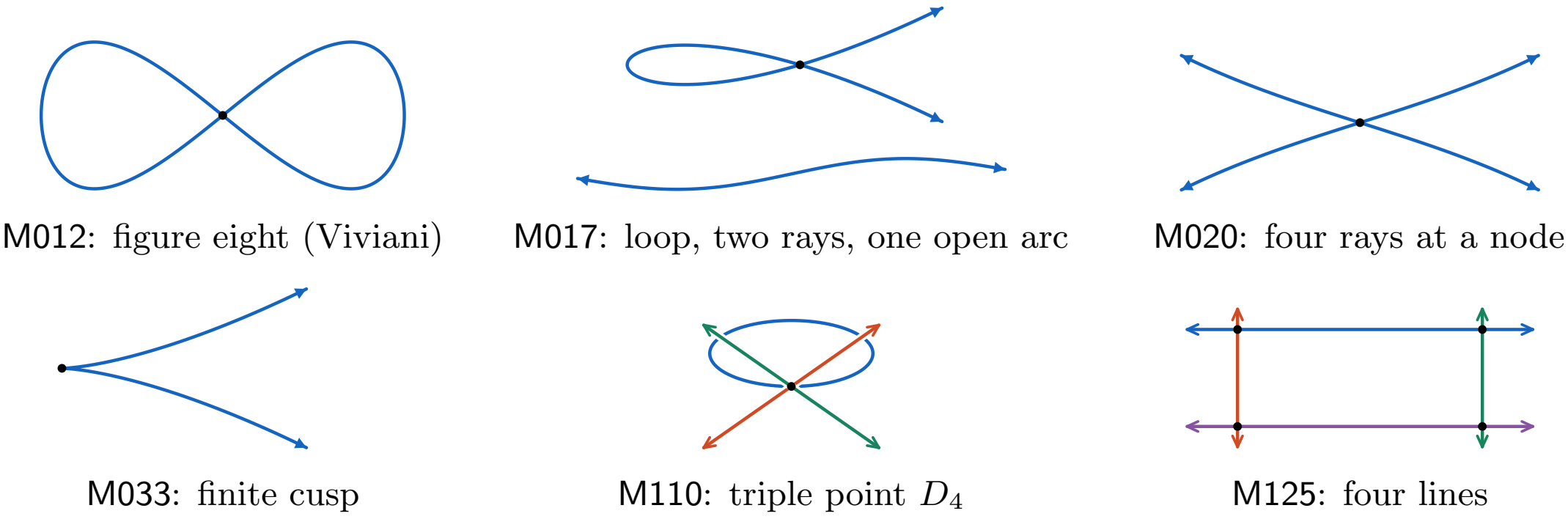

\centering
\setlength{\tabcolsep}{2pt}
\begin{tabular}{ccc}
\includegraphics[page=12,width=0.31\linewidth,trim=0 14.5pt 0 14.5pt,clip]{figures.pdf}&
\includegraphics[page=17,width=0.31\linewidth,trim=0 6.0pt 0 9.0pt,clip]{figures.pdf}&
\includegraphics[page=20,width=0.31\linewidth,trim=0 17.5pt 0 17.0pt,clip]{figures.pdf}\\
\small \M{M012}: figure eight (Viviani) & \small \M{M017}: loop, two rays, one open arc & \small \M{M020}: four rays at a node\\[4pt]
\includegraphics[page=33,width=0.31\linewidth,trim=0 12.5pt 0 12.0pt,clip]{figures.pdf}&
\includegraphics[page=110,width=0.31\linewidth,trim=0 20.0pt 0 17.5pt,clip]{figures.pdf}&
\includegraphics[page=125,width=0.31\linewidth,trim=0 16.5pt 0 16.5pt,clip]{figures.pdf}\\
\small \M{M033}: finite cusp & \small \M{M110}: triple point $D_4$ & \small \M{M125}: four lines
\end{tabular}
\caption{Six affine morphologies. The top row shows three affine forms of a projective figure eight. Colors distinguish complex irreducible components, black dots mark finite real singularities and arrows indicate unbounded ends.}
\label{fig:samples}
\end{figure}

The projective classification starts with the \emph{characteristic polynomial} $F(\lambda,\mu)=\det M(\lambda,\mu)$ of the pencil.
The pencil is \emph{regular} if $F\not\equiv0$.
Over~$\CC$, the Segre characteristic records the multiplicities of the roots of $F$ and the sizes of the corresponding Jordan blocks~\cite{HP52,Seg83}.
Over~$\RR$, smooth quartics with the same Segre characteristic may have zero, one or two real connected components~\cite{TWW02}.
Tu, Wang, Mourrain and Wang~\cite{TWMW08,TWMW09} used the \emph{signature sequence} to track the numbers of positive, negative and zero eigenvalues along the pencil.
For regular pencils, the resulting algorithm distinguishes $35$ \emph{projective morphologies}, with minimal polynomial tests in exceptional cases.
Shao and Chen~\cite{SC23} later gave a classification based on discriminants.
A projective morphology records the topology of the real projective locus, the singularities of the curve and the degrees of its irreducible components.

A projective morphology does not specify how the curve meets the plane at infinity.
Removing this plane from the real projective intersection gives the affine curve used in geometric modeling.
Consider a nodal quartic whose real projective locus is a figure eight (Figure~\ref{fig:samples}, top row).
With no real points at infinity, the figure eight remains intact (\M{M012}).
Now suppose that exactly two real points lie at infinity, neither at the node.
The affine curve has two connected components if both points lie on the same lobe (\M{M017}) and only one if they lie on different lobes (\M{M020}).
The projective figure eight alone gives rise to eleven affine morphologies (Table~\ref{tab:routes}, Family~5).

Several algorithms use factorization or parametrization to study the affine part of a quadric intersection.
For singular intersections, Farouki, Neff and O'Conner~\cite{FNO89} factor the projecting cone to identify components at infinity and parametrize the real affine pieces.
Wilf and Manor~\cite{WM93} determine the graph structure of nonplanar intersections by parametrization and factorization.
Lazard, Pe\~naranda and Petitjean~\cite{LPP06} compute exact parametrizations in homogeneous coordinates for quadrics with integer coefficients.
The parameter values at which the homogenizing coordinate vanishes give the points at infinity.
For smooth projective intersections, Tu, Wang and Wang~\cite[Theorem~5]{TWW02} use the roots of the characteristic polynomial to determine whether a real connected component can be bounded in some affine chart.
In geometric modeling, the input equations already fix the affine chart.
The problem is to determine the morphology of the entire affine intersection directly from the two equations.

\subsection{Main results}\label{subsec:intro-results}

We classify the intersections of two linearly independent real quadrics in $\RR^3$ whose homogenizations generate a regular pencil.
The classification yields exactly $148$ \emph{affine morphologies} (Theorem~\ref{thm:classification}).
An affine morphology records the topology of the real affine curve and the multiplicities of the complex irreducible components.
We specify which parts of the real curve lie on each irreducible component.
At a real singularity, we record the local analytic type and specify which two arcs form each real analytic branch (Definition~\ref{def:morphology}).
For example, consider~\M{M110} (Figure~\ref{fig:samples}, bottom center).
An ellipse and two lines, all of multiplicity one, form a connected curve.
The ordinary triple point lies on all three components, and every other point lies on just one.
The six incident arcs form three branches, one~of~each~color.

We first derive two explicit counting formulas using \emph{spectral sequences}.
One counts the bounded connected components of the real affine intersection (Theorem~\ref{thm:bounded}).
The other counts the real points at infinity when there are finitely many (Theorem~\ref{thm:section}).
Both formulas apply to arbitrary pairs of real quadrics.
For a smooth projective intersection curve, removing $j>0$ points at infinity from a real oval leaves $j$ unbounded arcs.
The two counts therefore determine the topology of the real affine curve.
For a singular projective curve, determining the affine morphology may require additional information about the distribution of the points at infinity (Figure~\ref{fig:samples}, top row, and Remark~\ref{rem:unbounded}).

We recover this information by comparing the pencil $M$ with its restriction $R$ to the plane at infinity.
On a common parameter circle, we track both signatures and record how the real roots of the two characteristic polynomials interleave or coincide.
We prove that the resulting \emph{joint signature record}, supplemented by Jordan block data in two exceptional cases, determines the affine morphology for every regular pencil (Theorem~\ref{thm:reduced}).
In the figure-eight example, the record reveals whether the two points at infinity lie on the same lobe (\M{M017}) or on different lobes (\M{M020}).
Applying the theorem to the $35$ projective families yields all $148$ affine morphologies.
Our exact classification algorithm runs in time polynomial in the bit size of the rational input (Section~\ref{sec:algorithm}).

Section~\ref{sec:setup} defines the affine morphology and the joint signature record and reviews the projective classification of Tu et al.~\cite{TWMW09}.
Section~\ref{sec:counting} derives the counting formulas from the spectral sequences of Agrachev~\cite{Agr88} and Agrachev and Lerario~\cite{AL12}.
Section~\ref{sec:reduced} proves that the record suffices and examines which data are necessary.
Section~\ref{sec:algorithm} presents the algorithm, lists the $197$ decision routes and works through an example.
Section~\ref{sec:classification} gives the catalogue of all $148$ affine morphologies.
Appendix~\ref{sec:canonical} analyzes how an arbitrary plane at infinity cuts the canonical models of the singular projective families.

\section{The two pencils and the affine morphology}\label{sec:setup}

\subsection{Notation and standing assumptions}\label{subsec:pencils}
We use homogeneous coordinates $[x:y:z:w]$ on $\PP^3$, with $\Hinf=\{w=0\}$ as the plane at infinity.
Setting $w=1$ identifies the affine chart with $\RR^3$.
In coordinates $v=(x,y,z)^{\mathsf T}$, a real polynomial of degree at most two has the form
\[
 q(v)=v^{\mathsf T}Bv+2\ell^{\mathsf T}v+c,
 \qquad B=B^{\mathsf T}\in\RR^{3\times3},\quad \ell\in\RR^3,\quad c\in\RR .
\]
Its homogenization $Q$ and the restriction of $Q$ to $\Hinf$ are given by
\[
 Q(v,w)=\begin{pmatrix}v\\w\end{pmatrix}^{\mathsf T} A\begin{pmatrix}v\\w\end{pmatrix},
 \qquad A=\begin{pmatrix}B&\ell\\ \ell^{\mathsf T}&c\end{pmatrix},
 \qquad Q(v,0)=v^{\mathsf T}Bv.
\]

For $i=1,2$, let $Q_i$ denote the homogenization of $q_i$ and let $A_i,B_i$ be the corresponding matrices.
In these coordinates the \emph{restricted pencil} $R$ is the leading $3\times3$ principal submatrix of the \emph{pencil} $M$.
Following~\cite{TWMW09}, we call the determinant of a pencil its \emph{characteristic polynomial} and write
\[
 \begin{aligned}
 M(\lambda,\mu)&=\lambda A_1+\mu A_2, & F(\lambda,\mu)&=\det M(\lambda,\mu),\\
 R(\lambda,\mu)&=\lambda B_1+\mu B_2, & G(\lambda,\mu)&=\det R(\lambda,\mu).
 \end{aligned}
\]
At $[\lambda:\mu]\in\PP^1(\RR)$, the quadric defined by $M(\lambda,\mu)$ is singular if and only if $F(\lambda,\mu)=0$.
A pencil is \emph{regular} if it contains a nonsingular member.
Except in Section~\ref{sec:counting}, we assume
\begin{center}
\begin{tabular}{@{}l@{\quad}l@{}}
\hyp & $Q_1,Q_2$ are linearly independent and $F\not\equiv0$.
\end{tabular}
\end{center}
Under~\hyp, the pencil $M$ is regular (\emph{non-degenerate} in~\cite{TWMW09}), so $F$ is a binary quartic.
The restricted pencil need not be regular, and $G$ is either a binary cubic or identically zero.

To distinguish the projective and affine loci, write
\[
 \X=V(Q_1,Q_2)\subset\PP^3_\CC,\qquad X=\X(\RR),\qquad D=X\cap\Hinf,\qquad \Xa=X\setminus D .
\]
Here $\X$ is the complex projective intersection and $X$ is its real locus.
Removing the real points at infinity $D$ from $X$ gives the real affine curve $\Xa$.
Let $\Nb$ and $\Nu$ denote the numbers of bounded and unbounded connected components of $\Xa$, respectively.

Since $Q_1$ and $Q_2$ are linearly independent, any nonconstant common factor over $\CC$ would have to be linear.
Every member of the pencil would then factor into two linear forms and hence be singular, contradicting~\hyp.
Thus $Q_1$ and $Q_2$ have no common surface component, and $\X$ is a complete intersection curve of degree four.
The curve $\X$ is smooth if and only if $F$ has four distinct roots in $\PP^1(\CC)$~\cite{HP52,Seg83}, \cite[Section~2]{DLLP08b}.

\subsection{Signatures on the parameter circle}\label{subsec:signature}
For a real symmetric matrix $T$, the \emph{signature}
$\In(T)=(\ip(T),\im(T),i^0(T))$ counts the positive, negative and zero eigenvalues, respectively.
Following~\cite{TWMW09}, we call $\ip(T)$ the \emph{index} of $T$.

Replacing $(\lambda,\mu)$ by $(-\lambda,-\mu)$ leaves the projective quadric unchanged but interchanges the positive and negative eigenvalue counts.
We therefore parametrize both pencils by $\omega=(\lambda,\mu)$ on the unit circle $S^1\subset\RR^2$, where $\omega$ and $-\omega$ are distinct.
The \emph{index functions} of $M$ and $R$ on $S^1$ are $\omega\mapsto\ip(M(\omega))$ and $\omega\mapsto\ip(R(\omega))$, respectively.
Since $M(-\omega)=-M(\omega)$,
\begin{equation}\label{eq:antipodal}
 \im(M(\omega))=\ip(M(-\omega)),\qquad \rank M(\omega)=\ip(M(\omega))+\ip(M(-\omega)).
\end{equation}
The same identities hold for $R$.
For either pencil, the index values at $\omega$ and $-\omega$ determine the signature at $\omega$.

Each real projective root of $F$ gives two antipodal points on $S^1$.
For a regular pencil, the \emph{signature sequence} lists the signatures at the roots and on the intervening arcs, together with the root multiplicities~\cite{TWMW09}.

The counting formulas in Section~\ref{sec:counting} use the sets
\[
 \Omega^j=\{\omega\in S^1:\ip(M(\omega))\ge j\},\qquad \Lambda^j=\{\omega\in S^1:\ip(R(\omega))\ge j\},\qquad j\ge0 .
\]
Since positive eigenvalues remain positive under sufficiently small perturbations, the sets $\Omega^j$ and $\Lambda^j$ are open.
Each set is either empty, the whole circle, or a finite union of disjoint open arcs.
Two adjacent arcs on which the index is at least $j$ join across a root if and only if the index at the root is also at least $j$.

\begin{example}\label{ex:circle}
Consider the quadrics $x^2=y^2+y$ and $5z^2=5y^2-10y+1$.
The homogenizations $Q_1=x^2-y^2-yw$ and $Q_2=5z^2-5y^2+10yw-w^2$ give the restricted matrices $B_1=\diag(1,-1,0)$ and $B_2=\diag(0,-5,5)$.
The characteristic polynomials factor as
\[
 F=-\tfrac54\,\lambda\mu(\lambda-4\mu)(\lambda-20\mu),\qquad G=-5\lambda\mu(\lambda+5\mu).
\]
\par\noindent
\begin{minipage}[t]{0.55\linewidth}
\vspace{0pt}
\hyphenpenalty=1500\relax
\setlength{\parskip}{4pt}
Figure~\ref{fig:circle} shows two \emph{index sequences} on the same parameter circle.
The black labels give $t=\lambda/\mu$.
On the upper semicircle, $t$ increases clockwise from $-\infty$ to $+\infty$.
Both endpoints represent $t=\infty$.

\emph{Outer ring.} The roots $0,4,20$ of $F$ divide the upper semicircle into four open arcs.
The orange numbers $2,3,2,3$ give the successive indices of $M$.\footnotemark

\emph{Inner ring.} The roots $-5,0$ of $G$ give three arcs.
Since $R(\omega)=\mu\diag(t,-t-5,5)$, the successive indices of $R$ are $2,1,2$, shown in blue.

Each tick marks a simple root, so the index at the tick is the smaller of the adjacent values.
Equation~\eqref{eq:antipodal} gives both indices on the lower semicircle.

\emph{Comparing the rings.} Each ray from the center gives the same $\omega$ on both rings.
The common roots are $0$ and $\infty$.
On the upper semicircle, the index of $R$ stays at $2$ for all $t>0$.
Only the index of $M$ changes at $4$ and $20$, so both orange arcs $(0,4)$ and $(20,\infty)$ lie in the same blue arc $J_2$.
\end{minipage}\hfill
\begin{minipage}[t]{0.42\linewidth}
\vspace{0pt}
\centering
\hypertarget{plot:circle}{}%
\resizebox{0.95\linewidth}{!}{%
\begin{tikzpicture}[scale=0.82]
\definecolor{omegacol}{RGB}{214,128,0}
\definecolor{lambdacol}{RGB}{0,82,165}
\def\Ro{2.3}
\def\Ri{1.55}
\draw[gray!35] (-3.3,0) -- (3.3,0) node[right,black] {$\lambda$};
\draw[gray!35] (0,-3.3) -- (0,3.3) node[above,black] {$\mu$};
\draw[gray!70] (0,0) circle (\Ro);
\draw[gray!70] (0,0) circle (\Ri);
\draw[omegacol,line width=2.6pt] (55:\Ro) arc (55:90:\Ro);
\draw[omegacol,line width=2.6pt] (0:\Ro) arc (0:22:\Ro);
\draw[lambdacol,line width=2.6pt] (135:\Ri) arc (135:180:\Ri);
\draw[lambdacol,line width=2.6pt] (0:\Ri) arc (0:90:\Ri);
\draw[lambdacol,line width=2.6pt] (270:\Ri) arc (270:315:\Ri);
\foreach \a in {0,22,55,90,180,202,235,270} \draw[line width=0.6pt] (\a:\Ro-0.13) -- (\a:\Ro+0.13);
\foreach \a in {0,90,135,180,270,315} \draw[line width=0.6pt] (\a:\Ri-0.13) -- (\a:\Ri+0.13);
\foreach \a in {55,90,0,22} \filldraw[fill=white,draw=omegacol,line width=0.8pt] (\a:\Ro) circle (1.6pt);
\foreach \a in {135,180,0,90,270,315} \filldraw[fill=white,draw=lambdacol,line width=0.8pt] (\a:\Ri) circle (1.6pt);
\foreach \a in {135,315} \draw[gray!65,densely dashed,line width=.3pt] (\a:\Ri+0.10) -- (\a:\Ro+0.35);
\foreach \a/\l in {0/\infty,22/20,55/4,90/0,135/-5,180/\infty,202/20,235/4,270/0,315/-5} \node[font=\footnotesize] at (\a:\Ro+0.62) {$\l$};
\foreach \a/\v in {11/3,38.5/2,72.5/3,122/2,191/1,218.5/2,252.5/1,302/2} \node[font=\footnotesize,text=omegacol!70!black] at (\a:\Ro+0.27) {$\v$};
\foreach \a/\v in {45/2,112.5/1,157.5/2,225/1,292.5/2,337.5/1} \node[font=\footnotesize,text=lambdacol!80!black] at (\a:\Ri-0.27) {$\v$};
\node[font=\footnotesize,text=lambdacol] at (157.5:\Ri-0.72) {$J_1$};
\node[font=\footnotesize,text=lambdacol] at (45:\Ri-0.72) {$J_2$};
\node[font=\footnotesize,text=lambdacol] at (292.5:\Ri-0.72) {$J_3$};
\end{tikzpicture}%
}\par
\setlength{\abovecaptionskip}{5pt}
\setlength{\captionindent}{0pt}
\figcaption{The orange arcs form $\Omega^3$ and the blue arcs form $\Lambda^2=J_1\cup J_2\cup J_3$. Open circles mark excluded endpoints. Angles are not drawn to scale.}
\label{fig:circle}
\end{minipage}
\par\footnotetext{Reading the outer ring clockwise from a point with $\mu<0$ and $0<t<4$ to its antipode gives
$\langle 1|2|1|2|3\rangle$, the index sequence of Case~1 in Tu et al.~\cite[Table~1]{TWMW09}.
The real projective curve consists of two ovals.}
\end{example}

\subsection{Canonical forms and projective families}\label{subsec:canonical}

The projective classification uses the sizes of the Jordan blocks at each root of the characteristic polynomial.
Consider a regular real symmetric pencil $M(\lambda,\mu)=\lambda A_1+\mu A_2$.
Since the pencil contains a nonsingular member, we can choose the generators so that $A_1$ is invertible.
Then $[1:0]$ is not a root of $\det M$, so all roots are finite in the parameter $t=\lambda/\mu$.
Writing $M(t)=M(t,1)$, we have
\[
 M(t)=tA_1+A_2=A_1(tI-T),\qquad T=-A_1^{-1}A_2.
\]
Thus the roots of $\det M(t)$ are the eigenvalues of $T$.
The Jordan block sizes of the pencil at each root $\zeta$ are the sizes of the Jordan blocks of $T$ associated with $\zeta$.

Let $E_s$ be the $s\times s$ matrix with ones on the antidiagonal and zeros elsewhere.
Let $J_s(0)$ be the nilpotent Jordan block with ones on the superdiagonal.
At a real root $\zeta$, the symmetric block of size $s$ and sign $\epsilon\in\{\pm1\}$ is
\[
 C_{s,\epsilon}(t)=\epsilon E_s\big((t-\zeta)I_s+J_s(0)\big).
\]
For even-sized blocks, our sign convention is opposite to that of~\cite[Eq.~(6)]{TWMW09}.
The sign $\epsilon$ is an additional invariant over $\RR$, since congruence preserves signatures.
For instance, $t-\zeta$ and $-(t-\zeta)$ have the same Jordan structure but different signatures for $t>\zeta$.

\begin{theorem}[Quadric Pair Canonical Form~{\cite[Theorem~1]{TWMW09}}, see also~\cite{LR05,Tho91,Uhl76}]\label{thm:canonical-form}
Every regular real symmetric pencil is congruent over $\RR$ to a direct sum of blocks $C_{s,\epsilon}$ at the real roots and real blocks associated with pairs of nonreal conjugate roots.
Two such pencils are congruent over $\RR$ if and only if the roots agree, the Jordan block sizes agree at each root, and the signs agree for matching blocks at each real root.
\end{theorem}

The \emph{Segre characteristic} lists the sizes of the Jordan blocks, grouping blocks at a common root in parentheses.
For example, $[2(11)]$ denotes a block of size two at one root and two blocks of size one at another.
To obtain the \emph{signed Segre characteristic}, we distinguish real from nonreal roots and record the sign of each block at a real root.
Neither characteristic records the order of the real roots.

To identify the projective family of an intersection, we also record the order of the real roots.
We use the term \emph{ordered signed block data} for the signed blocks at the real roots in increasing order of $t$, together with the block sizes at the nonreal roots.
We refer to the $35$ projective morphologies classified by Tu et al.~\cite{TWMW09} as \emph{families} and retain the original numbering.
For each family, Table~\ref{tab:routes} gives the Segre characteristic, the number of distinct real roots of $F$, a canonical model and the real projective morphology.

A congruence that puts the pencil in canonical form may move the plane at infinity.
We therefore allow an arbitrary real plane $H=\PP(V)$, where $V\subset\RR^4$ is a three-dimensional subspace.
If the columns of a $4\times3$ matrix $L$ form a basis of $V$, the restricted pencil and its characteristic polynomial are
\[
 R(\lambda,\mu)=L^{\mathsf T}M(\lambda,\mu)L,\qquad G(\lambda,\mu)=\det R(\lambda,\mu).
\]
Replacing $L$ by $LS$ for an invertible matrix $S$ preserves all signatures and multiplies $G$ by $(\det S)^2$.
In particular, the roots of $G$ and the root multiplicities are independent of the basis.
For $H=\Hinf$, the standard basis gives $R=\lambda B_1+\mu B_2$.

With $H$ as the plane at infinity, set $D=X\cap H$ and $\Xa=X\setminus D$.
We define $\Nb$, $\Nu$ and $\Lambda^j$ as before, with $H$ in place of $\Hinf$.
A connected component $C$ of $\Xa$ is unbounded if and only if the closure of $C$ in the usual topology of $\PP^3(\RR)$ meets $H$.
Otherwise, $C$ is bounded.

For singular intersections, the following lemma allows us to fix the pair of quadrics and vary only $H$.

\begin{lemma}[Canonical models for singular curves]\label{lem:transfer}
Suppose that two pairs $(Q_1,Q_2)$ and $(Q_1',Q_2')$ of real quadrics satisfy~\hyp\ and have singular projective intersection curves.
Assume that $A_1$ and $A_1'$ are nonsingular and that the pencils $M(t)=tA_1+A_2$ and $M'(t)=tA_1'+A_2'$ have the same ordered signed block data.
Then each characteristic polynomial has at most three distinct roots.
There exist an invertible real $4\times4$ matrix $P$ and real numbers $a,b,c,d$ with $ad-bc>0$ such that
\[
 \widetilde Q_1'(v):=aQ_1'(v)+bQ_2'(v)=Q_1(Pv),\qquad
 \widetilde Q_2'(v):=cQ_1'(v)+dQ_2'(v)=Q_2(Pv)
\]
for every $v\in\RR^4$.
The projective transformation $g$ induced by $P$ maps the primed intersection curve onto the unprimed curve.
For every real plane $H'$, the inputs $(Q_1',Q_2';H')$ and $(Q_1,Q_2;g(H'))$ have the same affine morphology and the same joint signature record.
\end{lemma}

\begin{proof}
Since each projective curve is singular, each characteristic quartic has a repeated root and hence at most three distinct roots in $\PP^1(\CC)$.
To match the roots of the two pencils, we first change the generators of the primed pencil.
The change in the statement gives
\[
 \widetilde M'(t)=(at+c)A_1'+(bt+d)A_2'=(bt+d)\,M'(\varphi(t)),
 \qquad \varphi(t)=\frac{at+c}{bt+d}.
\]

Choose a real fractional linear transformation $\varphi$ with $ad-bc>0$ carrying the roots of $\det M$ to those of $\det M'$.
For three distinct real roots, the unique transformation matching them in increasing order preserves orientation.
For one real root and a nonreal conjugate pair, we match the real roots and send the root in the upper half-plane to its counterpart in the upper half-plane.
With fewer than three distinct roots, an increasing real affine map suffices.
When real roots occur, $\varphi$ preserves the order of the roots and hence has no pole on the interval spanned by the real roots.
After a common change of sign of $a,b,c,d$ if necessary, we have $bt+d>0$ throughout that interval.

The substitution preserves all block sizes.
At a real root $t_0$ of $\det\widetilde M'$, the sign of a block of size $s$ is multiplied by
\[
 \sgn(bt_0+d)\,\sgn(ad-bc)^s .
\]
Indeed, the scalar factor contributes $\sgn(bt_0+d)$.
The local parameter changes with derivative $\varphi'(t_0)=(ad-bc)/(bt_0+d)^2$.
A positive rescaling preserves the sign, while reversing the parameter multiplies the sign by $(-1)^s$, as congruence by $\diag(1,-1,1,\dots)$ in $C_{s,\epsilon}$ shows.
The chosen transformation therefore preserves all signs.

Theorem~\ref{thm:canonical-form} now gives an invertible real matrix $P$ with $\widetilde M'(t)=P^{\mathsf T}M(t)P$.
Comparing coefficients gives the two identities for $\widetilde Q_i'$.
Since the invertible change of generators preserves the ideal $(Q_1',Q_2')$, the induced projective transformation $g$ maps the primed intersection onto the unprimed one.

For $H'=\PP(V')$, choose a basis matrix $L'$ for $V'$.
Since $g(H')=\PP(PV')$, the columns of $PL'$ give a basis of $PV'$ and
\[
 L'^{\mathsf T}\widetilde M'L'=(PL')^{\mathsf T}M(PL').
\]
Thus the parameter change that matches the two pencils also matches the corresponding restricted pencils.
The projective map preserves the affine morphology, and the induced orientation-preserving homeomorphism of the parameter circle preserves the joint signature record.
\end{proof}

For the singular families $5$--$35$, the canonical models in Table~\ref{tab:routes} cover all ordered signed block data~\cite{TWMW08,TWMW09}.
One model suffices for each family except family~16, which requires two.
By Lemma~\ref{lem:transfer}, it therefore suffices to study how an arbitrary real plane $H$ meets each model.
We carry out this analysis in Appendix~\ref{sec:canonical}.

For the smooth families $1$--$4$, a change of generators preserves the cross-ratio of the four distinct roots of $F$.
The roots cannot in general be moved to fixed positions, so Table~\ref{tab:routes} gives only a representative of each smooth family.
We use the formulas in Section~\ref{sec:counting} to compute $\Nb$ and $\#D$ directly from $M$ and $R$.
For smooth quartics, these two counts determine the affine morphology.

\subsection{The affine morphology}
A double conic is singular at every point, although the underlying conic is smooth.
In defining the affine morphology, we therefore record component multiplicities separately and classify singularities on the reduced~curve.

A curve is \emph{nonreduced} if some irreducible component has multiplicity greater than one.
The \emph{reduced curve} $\X_{\mathrm{red}}$ has the same irreducible components over $\CC$ as $\X$, each with multiplicity one.
A point $p\in\X_{\mathrm{red}}$ is singular if and only if some irreducible component is singular at $p$ or two distinct components meet at $p$.

\begin{definition}[Affine morphology]\label{def:morphology}
Assume~\hyp\ and take a real plane $H$ as the plane at infinity.
Write $\Xa=\X(\RR)\setminus H$.
The \emph{affine morphology} of $(Q_1,Q_2;H)$ consists of the following data.
\begin{enumerate}[(M1)]
\item\label{morph:M1} \emph{Complex irreducible components.}
Let $\mathcal C$ be the set of irreducible components of $\X$ over~$\CC$ not contained in $H$.
For each $C\in\mathcal C$, record the degree $d$, the multiplicity $m$ in $\X$, the geometric genus $g$ and the complex conjugate $\overline C\in\mathcal C$.

\item\label{morph:M2} \emph{Real locus and singularities.}
Record the topology of $\Xa$.
Mark the set $\Sigma$ of singular points of $\X_{\mathrm{red}}$ in $\Xa$ and label each by its local real analytic type.

\item\label{morph:M3} \emph{Point--component incidences and arc pairings.}
Label each $p\in\Xa$ by the set
\[
  \mathcal C(p)=\{C\in\mathcal C:p\in C\}.
\]
Each connected component of $\Xa\setminus\Sigma$ lies on a unique $C\in\mathcal C$.
At $s\in\Sigma$, the set $\mathcal C(s)$ also includes any $C$ that contains $s$ but has no real arc there.

For $s\in\Sigma$, intersect $\Xa$ with a sufficiently small ball centered at $s$ and remove $s$.
The resulting connected components are the \emph{incident arcs} at $s$.
Pair the two arcs of each real analytic branch and label the pair by the irreducible component containing the branch.
\end{enumerate}
Two affine morphologies are \emph{equivalent} if there exist a bijection $\beta\colon\mathcal C\to\mathcal C'$ and a homeomorphism $\phi\colon\Xa\to X'_{\mathrm{aff}}$ satisfying the following conditions.
\begin{itemize}[leftmargin=1.6em,nosep]
\item The bijection $\beta$ preserves $(d,m,g)$ and commutes with complex conjugation.
\item The homeomorphism $\phi$ maps $\Sigma$ onto $\Sigma'$ and preserves the local real analytic types.
\item For every $p\in\Xa$, the point labels satisfy
\[
  \beta(\mathcal C(p))=\mathcal C'(\phi(p)).
\]
At every $s\in\Sigma$, the induced map on incident arcs takes pairs labeled $C$ to pairs labeled $\beta(C)$.
\end{itemize}
\end{definition}

In~\ref{morph:M1}, a smooth quartic intersection has genus one.
Every other component has genus zero and admits a rational parametrization over $\CC$.
Thus the genus distinguishes a smooth quartic from a rational quartic even when the singularity of the latter lies at infinity.
Similarly, the branch data in~\ref{morph:M3} distinguish two crossings with the same local topology.
At the node of a figure eight, both branches belong to a single quartic, whereas at a transverse crossing of two smooth conics, one branch belongs to each conic.

The affine morphology determines $\Nb$ and $\Nu$.
Indeed, every connected component of $\Xa$ is closed in the affine chart, so boundedness is equivalent to compactness.
Section~\ref{subsec:scope} describes the scope of the classification.

Table~\ref{tab:local} lists all finite real singularities that occur (Propositions~\ref{prop:easy} and~\ref{prop:cut-determinacy}).

\suppressfloats[t]
\begin{table}[htp]
\centering\small
\begin{tabular}{@{}llc@{}}
\toprule
Finite real singular point of $\X_{\mathrm{red}}$ & reduced local equation & real branches\\
\midrule
crunode $A_1$ & $uv=0$ & $2$\\
acnode $A_1^{*}$ (isolated point) & $u^2+v^2=0$ & $0$\\
cusp $A_2$ & $v^2=u^3$ & $1$\\
tacnode $A_3$ & $v(v-u^2)=0$ & $2$\\
isolated tacnode $A_3^{*}$ & $v^2+u^4=0$ & $0$\\
ordinary triple point $D_4$ & $u(v-u)(v+u)=0$ & $3$\\
triple point $D_4'$ with one real branch & $u(u^2+v^2)=0$ & $1$\\
\bottomrule
\end{tabular}
\par\smallskip
\caption{Local analytic types of finite real singularities on the reduced curve.}
\label{tab:local}
\end{table}

\noindent
\begin{minipage}[c]{0.752\linewidth}
\begin{example}\label{ex:reading-morphology}
Consider \M{M115} in Table~\ref{tab:catalogue}.
\begin{itemize}[leftmargin=2.85em,labelwidth=2.4em,labelsep=0.45em,topsep=2pt,itemsep=1pt,parsep=0pt]
\item[\ref{morph:M1}] The blue ellipse represents a real conic \textcolor{cA}{$C$} with $(d,m,g)=(2,1,0)$.
The dashed lines \textcolor{cB}{$I_+$} and \textcolor{cC}{$I_-$} are complex conjugates, each with $(1,1,0)$.
\item[\ref{morph:M2}] The real affine locus is the ellipse alone, so $(\Nb,\Nu)=(1,0)$.
The black dot marks the only singularity, a triple point $s$ of type $D_4'$.
\item[\ref{morph:M3}] All three components pass through $s$, so $\mathcal C(s)=\{C,I_+,I_-\}$.
Every other point has label $\{C\}$.
Neither line contributes a real arc. The two blue arcs at $s$ form the only real analytic branch, labeled~$C$.
\end{itemize}
\end{example}
\end{minipage}\hfill
\begin{minipage}[c]{0.225\linewidth}
\centering
\begin{tikzpicture}
\node[inner sep=0pt,anchor=south west] (pic) at (0,0)
  {\includegraphics[page=115,width=\linewidth,trim=71bp 18bp 49bp 18bp,clip]{figures.pdf}};
\begin{scope}[x={(pic.south east)},y={(pic.north west)},every node/.style={inner sep=0pt,font=\small}]
\node[cA] at (0.135,0.925) {$C$};
\node[cB] at (0.940,0.815) {$I_+$};
\node[cC] at (0.940,0.155) {$I_-$};
\node at (0.877,0.500) {$s$};
\end{scope}
\end{tikzpicture}
\end{minipage}

\subsection{Joint signature records}
The signature sequences of $M$ and $R$, taken separately, do not determine the affine morphology (Proposition~\ref{prop:necessity}).
The two sequences do not specify how the real roots of $F$ and $G$ interleave or which roots coincide.
We therefore record both signatures on a common parameter circle $S^1$.

\begin{definition}[Joint signature record]\label{def:joint}
Assume~\hyp\ and fix a real plane $H=\PP(V)$.
On $S^1$, mark the zeros of $F=\det M$.
If $G=\det R$ is not identically zero, also mark the zeros of $G$.
Each real projective root gives a pair of antipodal marks.
Let $Z\subset S^1$ be the set of all marked points.
The \emph{enriched joint signature record} consists of four parts.
\begin{enumerate}[(a)]
\item The cyclic sequence of marks on $S^1$, together with the vanishing orders $\ord_\zeta F$ and, when $G\not\equiv0$, $\ord_\zeta G$ at each $\zeta\in Z$.
\item The signatures $\In M(\omega)$ and $\In R(\omega)$ at every mark and on each connected component of $S^1\setminus Z$.
\item A flag indicating whether $G\equiv0$.
\item The Jordan block sizes at each real or nonreal root of $F$ and the block signs at each real root, computed with respect to the chosen orientation of $S^1$.
When $G\not\equiv0$, include the corresponding block data for $R$.
\end{enumerate}

The enriched record is convenient for the proofs.
For the algorithm we use the \emph{reduced joint signature record}, which retains the following data.
\begin{enumerate}[(i)]
\item The real roots on the common parameter circle, with the order, coincidences and multiplicities specified in~(a), and the flag in~(c).
\item The indices $\ip(M(\omega))$ and $\ip(R(\omega))$ at each mark and on each connected component of $S^1\setminus Z$.
\item If $F$ has no real root, distinguish two conjugate pairs of simple roots from a single conjugate pair of double roots.
For double roots, specify whether each root carries one block of size two or two blocks of size one.
\item Suppose $F$ has a real root of multiplicity four, $M$ has corank two at the root, and the index of $M$ on each side exceeds the index at the root by one.
In this case record whether the block partition is $(3,1)$ or $(2,2)$.
\end{enumerate}
A change of generators reparametrizes both pencils in the same way.
We regard two records of the same kind as \emph{equal} if a homeomorphism $h\colon S^1\to S^1$ satisfying $h(-\omega)=-h(\omega)$ matches all the recorded data.
For enriched records, if $h$ reverses orientation, the signs of all odd-sized blocks must also be reversed (see the proof of Lemma~\ref{lem:transfer}).
\end{definition}

When $F$ has a real root, part~(i) already determines the number and multiplicities of the nonreal roots.
A total real multiplicity of four leaves no nonreal roots, and a total of two leaves one simple conjugate pair.

Both records are finite since the signatures of $M$ and $R$ are constant on each connected component of $S^1\setminus Z$ (Section~\ref{subsec:real-blocks}).

\begin{example}\label{ex:joint-records}
Read the parameter circle in \hyperlink{plot:circle}{Figure~\ref*{fig:circle}} (\hyperref[ex:circle]{Example~\ref*{ex:circle}}) clockwise.
Both records specify that $G\not\equiv0$ and list the ten marks cyclically, with the vanishing orders of $F$ and $G$ at each mark.
All roots are simple, and the common roots are $0$ and $\infty$.
Shaded rows correspond to the marks.
\par\smallskip
{\centering\small\setlength{\tabcolsep}{5.4pt}\renewcommand{\arraystretch}{1.06}
\begin{tabular}{lcccccc}
\toprule
&\multicolumn{3}{c}{Upper semicircle from $(-1,0)$}&\multicolumn{3}{c}{Lower semicircle from $(1,0)$}\\
\cmidrule(lr){2-4}\cmidrule(lr){5-7}
&\multicolumn{2}{c}{Enriched} & Reduced &\multicolumn{2}{c}{Enriched} & Reduced\\
$t$ & $\In M$ & $\In R$ & $(\ip(M),\ip(R))$ & $\In M$ & $\In R$ & $(\ip(M),\ip(R))$\\
\midrule
\rowcolor{black!5}$\infty$ & $(1,2,1)^{+}$ & $(1,1,1)^{+}$ & $(1,1)$ & $(2,1,1)^{-}$ & $(1,1,1)^{-}$ & $(2,1)$\\
$(-\infty,-5)$ & $(2,2,0)$ & $(2,1,0)$ & $(2,2)$ & $(2,2,0)$ & $(1,2,0)$ & $(2,1)$\\
\rowcolor{black!5}$-5$ & $(2,2,0)$ & $(1,1,1)^{-}$ & $(2,1)$ & $(2,2,0)$ & $(1,1,1)^{+}$ & $(2,1)$\\
$(-5,0)$ & $(2,2,0)$ & $(1,2,0)$ & $(2,1)$ & $(2,2,0)$ & $(2,1,0)$ & $(2,2)$\\
\rowcolor{black!5}$0$ & $(2,1,1)^{+}$ & $(1,1,1)^{+}$ & $(2,1)$ & $(1,2,1)^{-}$ & $(1,1,1)^{-}$ & $(1,1)$\\
$(0,4)$ & $(3,1,0)$ & $(2,1,0)$ & $(3,2)$ & $(1,3,0)$ & $(1,2,0)$ & $(1,1)$\\
\rowcolor{black!5}$4$ & $(2,1,1)^{-}$ & $(2,1,0)$ & $(2,2)$ & $(1,2,1)^{+}$ & $(1,2,0)$ & $(1,1)$\\
$(4,20)$ & $(2,2,0)$ & $(2,1,0)$ & $(2,2)$ & $(2,2,0)$ & $(1,2,0)$ & $(2,1)$\\
\rowcolor{black!5}$20$ & $(2,1,1)^{+}$ & $(2,1,0)$ & $(2,2)$ & $(1,2,1)^{-}$ & $(1,2,0)$ & $(1,1)$\\
$(20,\infty)$ & $(3,1,0)$ & $(2,1,0)$ & $(3,2)$ & $(1,3,0)$ & $(1,2,0)$ & $(1,1)$\\
\bottomrule
\end{tabular}\par}
\smallskip\noindent
The superscripts $+$ and $-$ denote the signs of the Jordan blocks.
Since all roots are simple, $+$ indicates an increase in the corresponding index and $-$ a decrease as we move clockwise around the circle.
Neither (iii) nor (iv) applies, so the reduced record requires no block data.
\end{example}

\linespread{0.95}\selectfont
\section{Counting formulas for bounded components and real points at infinity}\label{sec:counting}

We first show how to count the bounded connected components of $\Xa$ and the real points at infinity directly from the index functions of Section~\ref{subsec:signature}.
Theorem~\ref{thm:bounded} gives $\Nb$ for any pair of quadrics, and Theorem~\ref{thm:section} gives $\#D$ whenever $D$ is finite.
Both formulas involve only the sets $\Omega^3$, $\Omega^4$, $\Lambda^1$, $\Lambda^2$ and $\Lambda^3$ on the parameter circle.
For the quadrics of Example~\ref{ex:circle} we obtain $\Nb=1$ and $\#D=4$ (Example~\ref{ex:circle-count}).
These counts illustrate the principle behind our classification. For regular pencils, the joint signature record determines the entire affine morphology (Theorem~\ref{thm:sufficiency}).

Throughout this section, $Q_1,Q_2$ are arbitrary real quadratic forms on $\RR^4$ with common real zero set $X\subset\PP^3(\RR)$.
Fix a real plane $H=\PP(V)$ as the plane at infinity, so $D=X\cap H$ and $\Xa=X\setminus H$.
We make no regularity or smoothness assumption.
As in Section~\ref{subsec:signature}, write $M(\omega)$ for the pencil and $R(\omega)$ for the restricted pencil, with index sets $\Omega^j$ and $\Lambda^j$, respectively.
We use $\one_{\{\cdots\}}$ for the indicator of the condition in braces.

In Section~\ref{subsec:relative} we show that the bounded components of $\Xa$ are precisely the connected components of $X$ disjoint from~$H$.
This correspondence gives $\Nb=\dim H_0(X,D)$.
We then use the spectral sequences of Agrachev and Lerario~\cite{AL12}, recalled in Section~\ref{subsec:spectral}, to reduce both counts to computations on the parameter circle (Sections~\ref{subsec:bounded} and~\ref{subsec:infinity}).

\enlargethispage{1.5\baselineskip}
\subsection{Bounded components and relative homology}\label{subsec:relative}
We use singular homology and cohomology with coefficients in $\FF$.
For a pair $Y'\subset Y$, the relative groups $H_k(Y,Y')$ and $H^k(Y,Y')$ fit into the long exact sequences of the pair~\cite[Ch.~2 and~3]{Hat02}.
All spaces under consideration are semialgebraic and have finite Betti numbers $b_i(Y)=\dim H_i(Y)$~\cite{BCR98}.
Since every connected component of a semialgebraic set is path-connected, $b_0(Y)$ counts the connected components of $Y$, with $b_0(\varnothing)=0$.
Thus $b_0(\Xa)=\Nb+\Nu$.

\begin{lemma}\label{lem:H0-relative}
For semialgebraic sets $Y'\subseteq Y$, both $\dim H_0(Y,Y')$ and $\dim H^0(Y,Y')$ equal the number of connected components of $Y$ disjoint from~$Y'$.
\end{lemma}
\begin{proof}
Let $i\colon Y'\hookrightarrow Y$ be the inclusion.
The long exact sequence of the pair gives
\[
 H_0(Y')\xrightarrow{i_*} H_0(Y)\longrightarrow H_0(Y,Y')\longrightarrow 0.
\]
Each connected component of $Y$ contributes one basis vector to $H_0(Y)$, and similarly for $Y'$.
The map $i_*$ sends the basis vector of each component of $Y'$ to that of the component of $Y$ containing it.
Thus $\operatorname{im} i_*$ is spanned by the basis vectors corresponding to the components of $Y$ that meet $Y'$.

By exactness,
\[
 H_0(Y,Y')\cong H_0(Y)/\operatorname{im} i_*.
\]
The dimension of this quotient equals the number of connected components of $Y$ disjoint from~$Y'$.
Over $\FF$, $H^0(Y,Y')$ is the dual of $H_0(Y,Y')$ and has the same dimension.
\end{proof}

\begin{proposition}\label{prop:bounded-relative}
Let $X\subset\PP^3(\RR)$ be the common real zero set of any family of real homogeneous polynomials on $\RR^4$, and let $H$ be a real plane.
Then $X\setminus H$ has exactly $\dim H_0(X,X\cap H)$ bounded connected components.
\end{proposition}
\begin{proof}
Every connected component of $X$ disjoint from $H$ is compact and hence bounded in the affine chart.
Conversely, a bounded component $C$ of $X\setminus H$ is closed in $X\setminus H$ and has no limit point on $H$, so $C$ is closed in $X$.
Since $X\setminus H$ is open in $X$ and has finitely many connected components~\cite{BCR98}, $C$ is also open in $X$.
Thus $C$ is a connected component of $X$.
The result follows from Lemma~\ref{lem:H0-relative}.
\end{proof}

\subsection{The spectral sequences}\label{subsec:spectral}
In a \emph{cohomology spectral sequence} $(E_r,d_r)$, $E_r$ is the $r$-th \emph{page} and $d_r$ is the \emph{differential} on that page~\cite{McC01}, \cite[Chapter~III]{BT82}.
We represent each page by a table and denote the entry in column $i$ and row $j$ by $E_r^{i,j}$.

Both spectral sequences used below start at $r=2$.
The entries $E_r^{i,j}$ on every page are obtained from the relative cohomology groups on page $E_2$.
All entries are finite-dimensional vector spaces over~$\FF$ and vanish if $i<0$ or $j<0$.
The differentials are linear maps
\[
 d_r\colon E_r^{i,j}\to E_r^{i+r,\,j-r+1},\qquad d_r\circ d_r=0.
\]
Taking cohomology with respect to $d_r$ gives the next page $E_{r+1}$.
Thus $E_{r+1}^{i,j}$ is the kernel of the differential leaving $E_r^{i,j}$ modulo the image of the differential entering it.
When the nonzero entries lie in a bounded region, every differential has zero source or target for sufficiently large $r$, and the pages stabilize at $E_\infty$.
An entry $E_2^{i,j}$ \emph{survives} if all incoming and outgoing differentials at $(i,j)$ vanish for every $r\ge2$, so that $E_\infty^{i,j}=E_2^{i,j}$.

The \emph{total degree} of $E_r^{i,j}$ is $i+j$.
The sequence \emph{converges} to $H_{n-*}$ if each $H_{n-k}$ has a finite chain of subspaces with successive quotients $E_\infty^{i,j}$ of total degree $k$.
Adding the dimensions along the diagonal $i+j=k$ gives
\[
 \dim H_{n-k}=\sum_{i+j=k}\dim E_\infty^{i,j}.
\]

We use the following special case of the spectral sequences of Agrachev and Lerario~\cite{AL12}.

\begin{theorem}[Agrachev--Lerario~{\cite[Theorems~A and~D]{AL12}}]\label{thm:AL}
Let $p=(p_1,p_2)$ be a pair of real quadratic forms on $\RR^{n+1}$ with common real zero set $Z(p)\subset\PP^n(\RR)$.
Write $\Omega^j(p)=\{\omega\in S^1:\ip(\omega_1p_1+\omega_2p_2)\ge j\}$ and let $\Disk$ denote the closed unit disk with boundary~$S^1$.
\begin{enumerate}[(a)]
\item A cohomology spectral sequence $(E_r,d_r)_{r\ge2}$ converges to $H_{n-*}(Z(p);\FF)$ and has $E_2^{i,j}=H^i(\Disk,\Omega^{j+1}(p);\FF)$ for $0\le j\le n$.
\item Let $V\subset\RR^{n+1}$ be a hyperplane. The restricted forms $p|_V$ have common real zero set $Z(p|_V)=Z(p)\cap\PP(V)$.
A cohomology spectral sequence $(\widetilde E_r,d_r)_{r\ge2}$ converges to $H_{n-*}(Z(p),Z(p|_V);\FF)$ with second page
\[
 \widetilde E_2^{i,0}=H^i(\Disk,\Omega^1(p);\FF),\qquad \widetilde E_2^{i,j}=H^i(\Omega^j(p|_V),\Omega^{j+1}(p);\FF)\quad(j\ge1).
\]
\end{enumerate}
\end{theorem}

We apply Theorem~\ref{thm:AL}(b) to $p=(Q_1,Q_2)$ with $\PP(V)=H$.
Then $Z(p)=X$, $Z(p|_V)=D$, and the index sets $\Omega^j(p)$ and $\Omega^j(p|_V)$ are $\Omega^j$ and $\Lambda^j$, respectively.
Since $n=3$, we read $\dim H_0(X,D)$ from the diagonal $i+j=3$ of the final page.
Applying part~(a) to the restricted forms instead gives $\dim H_0(D)$ from the diagonal $i+j=2$.

Lemma~\ref{lem:index-sets}(i) gives the inclusions needed in part~(b) of the theorem.
Part~(ii) of the lemma shows that all columns with $i\ge3$ vanish in both applications.
Thus only $d_2$ can be nonzero, and the third page is the final page.

\begin{lemma}\label{lem:index-sets}
\begin{enumerate}[(i)]
\item $\Omega^{j+1}\subseteq\Lambda^j$ for every $j$.
\item For semialgebraic sets $Y\subseteq Y'\subseteq S^1$, the groups $H^i(Y',Y)$ vanish for $i\ge2$ and the groups $H^i(\Disk,Y)$ vanish for $i\ge3$.
\item $\Lambda^3$ is empty or an open arc, and $\Lambda^2\ne S^1$.
\end{enumerate}
\end{lemma}
\begin{proof}
(i) If $\omega\in\Omega^{j+1}$, a $(j+1)$-dimensional subspace on which $M(\omega)$ is positive definite meets $V$ in a positive subspace of dimension at least~$j$.
Hence $\omega\in\Lambda^j$.

(ii) Every proper semialgebraic subset of $S^1$ is a finite disjoint union of points and arcs.
Hence $H^k(Y)=H^k(Y')=0$ for $k\ge2$, and $H^1(Y)=0$ if $Y\ne S^1$.

If $Y=S^1$, then $Y'=Y$ and $H^i(Y',Y)=0$.
Otherwise, for $i\ge2$, the exact sequence of the pair gives
\[
 0=H^{i-1}(Y)\longrightarrow H^i(Y',Y)\longrightarrow H^i(Y')=0,
\]
so $H^i(Y',Y)=0$.
For $i\ge3$, $H^{i-1}(Y)=0$ even when $Y=S^1$.
Since $\Disk$ is contractible, the exact sequence of $(\Disk,Y)$ gives $H^i(\Disk,Y)\cong H^{i-1}(Y)=0$.

(iii) The parameters $\omega\in\RR^2$ for which $R(\omega)$ is positive definite form an open convex cone containing no pair $\pm\omega$.
The intersection of the cone with $S^1$ is therefore empty or an open arc.
By~\eqref{eq:antipodal}, $\ip(R(\omega))+\ip(R(-\omega))=\rank R(\omega)\le3$, so $\Lambda^2$ cannot contain both $\omega$ and $-\omega$.
\end{proof}

\enlargethispage{1.5\baselineskip}
\subsection{The number of bounded components}\label{subsec:bounded}
\begin{theorem}\label{thm:bounded}
For arbitrary real quadratic forms $Q_1,Q_2$ on $\RR^4$ and any real plane $H$,
\begin{equation}\label{eq:bounded}
 \Nb=\dim H^0(\Lambda^3,\Omega^4)+\dim H^1(\Lambda^2,\Omega^3)
 =\one_{\{\Lambda^3\ne\varnothing,\ \Omega^4=\varnothing\}}+\sum_{J\in\pi_0(\Lambda^2)}\max\{n_J-1,0\},
\end{equation}
where $\pi_0(\Lambda^2)$ denotes the set of connected components $J$ of $\Lambda^2$, and $n_J=b_0(J\cap\Omega^3)$ counts the components of $J\cap\Omega^3$.
In particular, the two index functions on $S^1$ determine $\Nb$.
\end{theorem}

\begin{proof}
By Proposition~\ref{prop:bounded-relative}, $\Nb=\dim H_0(X,D)$.
To compute this dimension, we apply Theorem~\ref{thm:AL}(b) with $n=3$ and examine the diagonal $i+j=3$.
On the second page, $\widetilde E_2^{2,1}$ and $\widetilde E_2^{3,0}$ vanish by Lemma~\ref{lem:index-sets}(ii).
The two remaining entries are $\widetilde E_2^{0,3}=H^0(\Lambda^3,\Omega^4)$ and $\widetilde E_2^{1,2}=H^1(\Lambda^2,\Omega^3)$.
No differential can enter either entry, since its source would lie in a negative column.
The outgoing $d_2$ maps have targets in bidegrees $(2,2)$ and $(3,1)$, both zero by Lemma~\ref{lem:index-sets}(ii).
Since all higher differentials vanish, both entries survive and their dimensions add up to $\Nb$.
This proves the first equality.

For the second equality, Lemma~\ref{lem:H0-relative} shows that $\dim H^0(\Lambda^3,\Omega^4)$ counts the connected components of $\Lambda^3$ disjoint from $\Omega^4$.
By Lemma~\ref{lem:index-sets}(i) and~(iii), $\Omega^4\subseteq\Lambda^3$ and $\Lambda^3$ is either empty or a single open arc.
Thus the first summand gives the indicator term.

By Lemma~\ref{lem:index-sets}(iii), each component $J$ of $\Lambda^2$ is an open arc, so $H^1(J)=0$.
Put $A=J\cap\Omega^3$.
If $A=\varnothing$, then $H^1(J,A)=0$.
Otherwise, $H^0(J,A)=0$ by Lemma~\ref{lem:H0-relative}, and the long exact sequence gives
\[
 0=H^0(J,A)\longrightarrow H^0(J)\longrightarrow H^0(A)
 \longrightarrow H^1(J,A)\longrightarrow H^1(J)=0.
\]
Taking dimensions gives
\[
 \dim H^1(J,A)=b_0(A)-b_0(J)=n_J-1.
\]
Geometrically, $n_J-1$ counts the gaps between consecutive components of $A$ along $J$.
Summing over all $J$ proves the second equality.
\end{proof}

\subsection{The number of real points at infinity}\label{subsec:infinity}
The real points at infinity are the common zeros of the two restricted forms in $H$.
Before deriving a formula for $\#D$, we consider what happens when every member of the restricted pencil is singular.

\begin{lemma}\label{lem:singular-ternary}
Let $tB_1+B_2$ be a real symmetric $3\times3$ pencil with identically vanishing determinant.
If the common real zero set $\{[v]\in\PP^2(\RR):v^{\mathsf T}B_1v=v^{\mathsf T}B_2v=0\}$ is finite, the set consists of a single point $[k]$ with $k\in\ker B_1\cap\ker B_2$.
\end{lemma}
\begin{proof}
Write $B(t)=tB_1+B_2$.
Since every $B(t)$ is singular, choose a nonzero vector $v_t\in\ker B(t)$ for each $t\in\RR$.
The identity $v_t^{\mathsf T}B_2v_t=-t\,v_t^{\mathsf T}B_1v_t$ shows that $[v_t]$ is a common zero if and only if $v_t^{\mathsf T}B_1v_t=0$.

We show that at most three values of $t$ fail this condition.
Since $B(s)$ is symmetric, $v_s^{\mathsf T}B(s)=0$.
For $s\ne t$, we therefore have
\[
 (s-t)v_s^{\mathsf T}B_1v_t
 =v_s^{\mathsf T}\bigl(B(s)-B(t)\bigr)v_t=0.
\]
Choose any four distinct parameters $t_1,\ldots,t_4$ and form the $3\times4$ matrix $U=[v_{t_1}\ \cdots\ v_{t_4}]$.
Thus $U^{\mathsf T}B_1U$ is diagonal.
Since $\rank(U^{\mathsf T}B_1U)\le\rank U\le3$, at least one diagonal entry $v_{t_i}^{\mathsf T}B_1v_{t_i}$ must vanish.

Thus infinitely many parameters give common zeros.
Since the common zero set is finite, there exist $s\ne t$ with $[v_s]=[v_t]=[k]$.
Then $B(s)k=B(t)k=0$, so subtraction gives $(s-t)B_1k=0$ and hence $B_1k=B_2k=0$.

If $[u]\ne[k]$ were another common zero, then
\[
 (u+\lambda k)^{\mathsf T}B_i(u+\lambda k)=u^{\mathsf T}B_i u=0
 \qquad (i=1,2,\ \lambda\in\RR).
\]
The entire line through $[u]$ and $[k]$ would consist of common zeros, contradicting finiteness.
\end{proof}

\begin{theorem}\label{thm:section}
For arbitrary real quadratic forms $Q_1,Q_2$ on $\RR^4$ and any real plane $H$ such that $D=X\cap H$ is finite,
\begin{equation}\label{eq:section}
 \#D=b_0(\Lambda^2)+\one_{\{\Lambda^1=S^1\}}-\one_{\{\Lambda^3\ne\varnothing\}}.
\end{equation}
We count points without multiplicity. The complex section $\X\cap H$ need not be finite.
\end{theorem}

\begin{proof}
Apply Theorem~\ref{thm:AL}(a) to the restricted forms with $n=2$ and $Z(p)=D$.
We obtain
\[
 E_2^{i,j}=H^i(\Disk,\Lambda^{j+1}),\qquad
 \#D=\dim H_0(D)=\sum_{i+j=2}\dim E_\infty^{i,j}.
\]
All nonzero entries lie in $0\le i,j\le2$ by Theorem~\ref{thm:AL}(a) and Lemma~\ref{lem:index-sets}(ii).
The differential $d_r$ sends $(i,j)$ to $(i+r,j-r+1)$, so the only maps to consider are
\[
 d_2^{0,2}\colon E_2^{0,2}\longrightarrow E_2^{2,1},
 \qquad
 d_2^{0,1}\colon E_2^{0,1}\longrightarrow E_2^{2,0}.
\]
Since $\Disk$ is contractible, $E_2^{2,j}\cong H^1(\Lambda^{j+1})$.
This group has dimension one if $\Lambda^{j+1}=S^1$ and zero otherwise, as in the proof of Lemma~\ref{lem:index-sets}(ii).
By Lemma~\ref{lem:index-sets}(iii), $\Lambda^2\ne S^1$, so $E_2^{2,1}=0$ and $d_2^{0,2}$ vanishes.

\emph{Case 1. $\Lambda^2\ne\varnothing$.}
By Lemma~\ref{lem:H0-relative}, $E_2^{0,1}=H^0(\Disk,\Lambda^2)=0$, so $d_2^{0,1}$ also vanishes.
Thus $E_2=E_\infty$.
The three dimensions on the diagonal $i+j=2$ are
\[
\begin{aligned}
 \dim E_2^{0,2}&=\dim H^0(\Disk,\Lambda^3)=1-\one_{\{\Lambda^3\ne\varnothing\}},\\
 \dim E_2^{1,1}&=\dim H^1(\Disk,\Lambda^2)=b_0(\Lambda^2)-1,\\
 \dim E_2^{2,0}&=\dim H^2(\Disk,\Lambda^1)=\dim H^1(\Lambda^1)=\one_{\{\Lambda^1=S^1\}}.
\end{aligned}
\]
Lemma~\ref{lem:H0-relative} gives the first line. For the middle line, take dimensions in the exact sequence
\[
 0=H^0(\Disk,\Lambda^2)\longrightarrow H^0(\Disk)\longrightarrow H^0(\Lambda^2)
 \longrightarrow H^1(\Disk,\Lambda^2)\longrightarrow H^1(\Disk)=0.
\]
Adding the three dimensions gives~\eqref{eq:section}.

\emph{Case 2. $\Lambda^2=\varnothing$.}
By~\eqref{eq:antipodal}, each member of the restricted pencil has at most one eigenvalue of each sign.
Thus $G\equiv0$, and Lemma~\ref{lem:singular-ternary} gives $\#D=1$.
Since $\Lambda^3=\varnothing$, it remains to prove that $\Lambda^1=S^1$.

Since $D$ is finite, $H_1(D)=0$.
Hence all terms with $i+j=1$ vanish on the final page.
No differential enters $E_2^{0,1}$, so $\ker d_2^{0,1}=E_3^{0,1}=E_\infty^{0,1}=0$.
Thus $d_2^{0,1}$ is injective.

\enlargethispage{1\baselineskip}
Since $\Lambda^2=\varnothing$, we have $E_2^{0,1}=H^0(\Disk)=\FF$.
By injectivity,
\[
 \dim H^1(\Lambda^1)=\dim E_2^{2,0}\ge\dim E_2^{0,1}=1.
\]
Hence $H^1(\Lambda^1)\ne0$, which forces $\Lambda^1=S^1$.
\end{proof}

The real set $D$ can be finite even when $H$ contains an entire component of $\X$, for example a conic with no real points.
If $D$ contains a real curve, formula~\eqref{eq:section} no longer applies.
Proposition~\ref{prop:affine-graph} treats components contained in $H$.

We can also deduce~\eqref{eq:section} directly from the Betti numbers of $U=\PP^2(\RR)\setminus D$.
With coefficients in $\FF$, Lerario~\cite[Theorem~5]{Ler12} gives $b_k(U)=b_0(\Lambda^{k+1})+b_1(\Lambda^k)$ for $k=1,2$.
When $D$ is finite, $U$ is connected with Euler characteristic $1-\#D$, so $\#D=b_1(U)-b_2(U)$.
Substituting Lerario's formula and applying Lemma~\ref{lem:index-sets}(iii), we obtain~\eqref{eq:section} even when $G\equiv0$.

\begin{samepage}
\begin{remark}[Computing the index functions]\label{rem:index-computation}
The index functions in~\eqref{eq:bounded} and~\eqref{eq:section} can be computed exactly even when a characteristic polynomial vanishes identically.
For each nonzero pencil, choose a minor of maximal order among those that do not vanish identically.
The rank and hence the signature are constant on each arc between consecutive real roots of the minor.
Evaluating the index at every root and once on each arc suffices, with a single evaluation on $S^1$ if the minor has no real roots.
A zero pencil has constant index zero.
\end{remark}
\end{samepage}

\begin{example}\label{ex:circle-count}
\enlargethispage{2\baselineskip}
Returning to the quadrics of Example~\ref{ex:circle}, we read from Figure~\ref{fig:circle} that $\Lambda^3=\varnothing$, $n_{J_1}=n_{J_3}=0$ and $n_{J_2}=2$.
Only $J_2$ contributes to~\eqref{eq:bounded}, so $\Nb=1$.
Since $\Lambda^1=S^1$ and $\Lambda^2$ has three components, \eqref{eq:section} gives $\#D=3+1-0=4$.
Indeed, on $\Hinf$ the equations reduce to $x^2=y^2$ and $z^2=y^2$, with four real solutions $[\pm1:1:\pm1:0]$.

Since $F$ has four distinct roots, the projective curve is smooth.
Its real points with $0\le y\le1-2/\sqrt5$ form a bounded oval.
The remaining real affine points, together with the four points at infinity, form a second oval.
Removing the points at infinity cuts this oval into four unbounded arcs (Figure~\ref{fig:circle-curve}).
Hence $\Nu=4$ and the affine morphology is \M{M007}.
\end{example}
\par\medskip\noindent
\begin{minipage}[c]{0.42\linewidth}
\centering
\begin{tikzpicture}[scale=0.64,line cap=round,line join=round]
 \draw[gray!70,->,>=Stealth] (-4.5,0)--(4.6,0) node[right,black] {\small $x$};
 \draw[gray!70,->,>=Stealth] (0,-3.2)--(0,3.4) node[above,black] {\small $z$};
 \draw[thick,cA] plot coordinates {(0.000,0.447) (0.010,0.447) (0.021,0.446) (0.031,0.445) (0.042,0.443) (0.052,0.441) (0.062,0.439) (0.072,0.435) (0.083,0.432) (0.093,0.428) (0.103,0.423) (0.113,0.418) (0.123,0.413) (0.133,0.407) (0.142,0.401) (0.152,0.394) (0.161,0.387) (0.171,0.380) (0.180,0.372) (0.189,0.363) (0.198,0.355) (0.207,0.346) (0.215,0.337) (0.224,0.327) (0.232,0.317) (0.240,0.307) (0.247,0.296) (0.255,0.285) (0.262,0.274) (0.269,0.263) (0.276,0.251) (0.282,0.239) (0.288,0.227) (0.294,0.215) (0.300,0.202) (0.305,0.190) (0.310,0.177) (0.315,0.164) (0.319,0.151) (0.323,0.137) (0.326,0.124) (0.329,0.110) (0.332,0.097) (0.335,0.083) (0.337,0.069) (0.339,0.056) (0.340,0.042) (0.341,0.028) (0.341,0.014) (0.342,0.000) (0.342,-0.000) (0.341,-0.014) (0.341,-0.028) (0.340,-0.042) (0.339,-0.056) (0.337,-0.069) (0.335,-0.083) (0.332,-0.097) (0.329,-0.110) (0.326,-0.124) (0.323,-0.137) (0.319,-0.151) (0.315,-0.164) (0.310,-0.177) (0.305,-0.190) (0.300,-0.202) (0.294,-0.215) (0.288,-0.227) (0.282,-0.239) (0.276,-0.251) (0.269,-0.263) (0.262,-0.274) (0.255,-0.285) (0.247,-0.296) (0.240,-0.307) (0.232,-0.317) (0.224,-0.327) (0.215,-0.337) (0.207,-0.346) (0.198,-0.355) (0.189,-0.363) (0.180,-0.372) (0.171,-0.380) (0.161,-0.387) (0.152,-0.394) (0.142,-0.401) (0.133,-0.407) (0.123,-0.413) (0.113,-0.418) (0.103,-0.423) (0.093,-0.428) (0.083,-0.432) (0.072,-0.435) (0.062,-0.439) (0.052,-0.441) (0.042,-0.443) (0.031,-0.445) (0.021,-0.446) (0.010,-0.447) (0.000,-0.447) (-0.000,-0.447) (-0.010,-0.447) (-0.021,-0.446) (-0.031,-0.445) (-0.042,-0.443) (-0.052,-0.441) (-0.062,-0.439) (-0.072,-0.435) (-0.083,-0.432) (-0.093,-0.428) (-0.103,-0.423) (-0.113,-0.418) (-0.123,-0.413) (-0.133,-0.407) (-0.142,-0.401) (-0.152,-0.394) (-0.161,-0.387) (-0.171,-0.380) (-0.180,-0.372) (-0.189,-0.363) (-0.198,-0.355) (-0.207,-0.346) (-0.215,-0.337) (-0.224,-0.327) (-0.232,-0.317) (-0.240,-0.307) (-0.247,-0.296) (-0.255,-0.285) (-0.262,-0.274) (-0.269,-0.263) (-0.276,-0.251) (-0.282,-0.239) (-0.288,-0.227) (-0.294,-0.215) (-0.300,-0.202) (-0.305,-0.190) (-0.310,-0.177) (-0.315,-0.164) (-0.319,-0.151) (-0.323,-0.137) (-0.326,-0.124) (-0.329,-0.110) (-0.332,-0.097) (-0.335,-0.083) (-0.337,-0.069) (-0.339,-0.056) (-0.340,-0.042) (-0.341,-0.028) (-0.341,-0.014) (-0.342,-0.000) (-0.342,0.000) (-0.341,0.014) (-0.341,0.028) (-0.340,0.042) (-0.339,0.056) (-0.337,0.069) (-0.335,0.083) (-0.332,0.097) (-0.329,0.110) (-0.326,0.124) (-0.323,0.137) (-0.319,0.151) (-0.315,0.164) (-0.310,0.177) (-0.305,0.190) (-0.300,0.202) (-0.294,0.215) (-0.288,0.227) (-0.282,0.239) (-0.276,0.251) (-0.269,0.263) (-0.262,0.274) (-0.255,0.285) (-0.247,0.296) (-0.240,0.307) (-0.232,0.317) (-0.224,0.327) (-0.215,0.337) (-0.207,0.346) (-0.198,0.355) (-0.189,0.363) (-0.180,0.372) (-0.171,0.380) (-0.161,0.387) (-0.152,0.394) (-0.142,0.401) (-0.133,0.407) (-0.123,0.413) (-0.113,0.418) (-0.103,0.423) (-0.093,0.428) (-0.083,0.432) (-0.072,0.435) (-0.062,0.439) (-0.052,0.441) (-0.042,0.443) (-0.031,0.445) (-0.021,0.446) (-0.010,0.447) (-0.000,0.447)} -- cycle;
 \draw[thick,cA,{Stealth}-{Stealth}] plot coordinates {(4.200,-2.579) (4.199,-2.578) (4.196,-2.575) (4.191,-2.570) (4.185,-2.563) (4.176,-2.554) (4.166,-2.543) (4.153,-2.530) (4.139,-2.515) (4.123,-2.498) (4.106,-2.480) (4.086,-2.459) (4.065,-2.437) (4.043,-2.413) (4.018,-2.387) (3.993,-2.360) (3.965,-2.331) (3.937,-2.300) (3.906,-2.268) (3.875,-2.235) (3.842,-2.200) (3.809,-2.164) (3.774,-2.126) (3.738,-2.087) (3.701,-2.047) (3.663,-2.006) (3.624,-1.964) (3.585,-1.921) (3.545,-1.877) (3.504,-1.833) (3.463,-1.787) (3.421,-1.741) (3.379,-1.695) (3.337,-1.648) (3.295,-1.600) (3.253,-1.552) (3.211,-1.503) (3.169,-1.455) (3.127,-1.406) (3.085,-1.357) (3.044,-1.308) (3.003,-1.259) (2.963,-1.210) (2.923,-1.161) (2.884,-1.112) (2.846,-1.064) (2.809,-1.016) (2.773,-0.967) (2.738,-0.920) (2.703,-0.872) (2.670,-0.825) (2.639,-0.778) (2.608,-0.732) (2.579,-0.686) (2.552,-0.641) (2.526,-0.596) (2.501,-0.551) (2.478,-0.507) (2.457,-0.463) (2.437,-0.419) (2.419,-0.376) (2.403,-0.334) (2.389,-0.291) (2.376,-0.249) (2.366,-0.207) (2.357,-0.165) (2.350,-0.124) (2.346,-0.083) (2.343,-0.041) (2.342,-0.000) (2.343,0.041) (2.346,0.083) (2.350,0.124) (2.357,0.165) (2.366,0.207) (2.376,0.249) (2.389,0.291) (2.403,0.334) (2.419,0.376) (2.437,0.419) (2.457,0.463) (2.478,0.507) (2.501,0.551) (2.526,0.596) (2.552,0.641) (2.579,0.686) (2.608,0.732) (2.639,0.778) (2.670,0.825) (2.703,0.872) (2.738,0.920) (2.773,0.967) (2.809,1.016) (2.846,1.064) (2.884,1.112) (2.923,1.161) (2.963,1.210) (3.003,1.259) (3.044,1.308) (3.085,1.357) (3.127,1.406) (3.169,1.455) (3.211,1.503) (3.253,1.552) (3.295,1.600) (3.337,1.648) (3.379,1.695) (3.421,1.741) (3.463,1.787) (3.504,1.833) (3.545,1.877) (3.585,1.921) (3.624,1.964) (3.663,2.006) (3.701,2.047) (3.738,2.087) (3.774,2.126) (3.809,2.164) (3.842,2.200) (3.875,2.235) (3.906,2.268) (3.937,2.300) (3.965,2.331) (3.993,2.360) (4.018,2.387) (4.043,2.413) (4.065,2.437) (4.086,2.459) (4.106,2.480) (4.123,2.498) (4.139,2.515) (4.153,2.530) (4.166,2.543) (4.176,2.554) (4.185,2.563) (4.191,2.570) (4.196,2.575) (4.199,2.578) (4.200,2.579)};
 \draw[thick,cA,{Stealth}-{Stealth}] plot coordinates {(-4.200,-2.579) (-4.199,-2.578) (-4.196,-2.575) (-4.191,-2.570) (-4.185,-2.563) (-4.176,-2.554) (-4.166,-2.543) (-4.153,-2.530) (-4.139,-2.515) (-4.123,-2.498) (-4.106,-2.480) (-4.086,-2.459) (-4.065,-2.437) (-4.043,-2.413) (-4.018,-2.387) (-3.993,-2.360) (-3.965,-2.331) (-3.937,-2.300) (-3.906,-2.268) (-3.875,-2.235) (-3.842,-2.200) (-3.809,-2.164) (-3.774,-2.126) (-3.738,-2.087) (-3.701,-2.047) (-3.663,-2.006) (-3.624,-1.964) (-3.585,-1.921) (-3.545,-1.877) (-3.504,-1.833) (-3.463,-1.787) (-3.421,-1.741) (-3.379,-1.695) (-3.337,-1.648) (-3.295,-1.600) (-3.253,-1.552) (-3.211,-1.503) (-3.169,-1.455) (-3.127,-1.406) (-3.085,-1.357) (-3.044,-1.308) (-3.003,-1.259) (-2.963,-1.210) (-2.923,-1.161) (-2.884,-1.112) (-2.846,-1.064) (-2.809,-1.016) (-2.773,-0.967) (-2.738,-0.920) (-2.703,-0.872) (-2.670,-0.825) (-2.639,-0.778) (-2.608,-0.732) (-2.579,-0.686) (-2.552,-0.641) (-2.526,-0.596) (-2.501,-0.551) (-2.478,-0.507) (-2.457,-0.463) (-2.437,-0.419) (-2.419,-0.376) (-2.403,-0.334) (-2.389,-0.291) (-2.376,-0.249) (-2.366,-0.207) (-2.357,-0.165) (-2.350,-0.124) (-2.346,-0.083) (-2.343,-0.041) (-2.342,-0.000) (-2.343,0.041) (-2.346,0.083) (-2.350,0.124) (-2.357,0.165) (-2.366,0.207) (-2.376,0.249) (-2.389,0.291) (-2.403,0.334) (-2.419,0.376) (-2.437,0.419) (-2.457,0.463) (-2.478,0.507) (-2.501,0.551) (-2.526,0.596) (-2.552,0.641) (-2.579,0.686) (-2.608,0.732) (-2.639,0.778) (-2.670,0.825) (-2.703,0.872) (-2.738,0.920) (-2.773,0.967) (-2.809,1.016) (-2.846,1.064) (-2.884,1.112) (-2.923,1.161) (-2.963,1.210) (-3.003,1.259) (-3.044,1.308) (-3.085,1.357) (-3.127,1.406) (-3.169,1.455) (-3.211,1.503) (-3.253,1.552) (-3.295,1.600) (-3.337,1.648) (-3.379,1.695) (-3.421,1.741) (-3.463,1.787) (-3.504,1.833) (-3.545,1.877) (-3.585,1.921) (-3.624,1.964) (-3.663,2.006) (-3.701,2.047) (-3.738,2.087) (-3.774,2.126) (-3.809,2.164) (-3.842,2.200) (-3.875,2.235) (-3.906,2.268) (-3.937,2.300) (-3.965,2.331) (-3.993,2.360) (-4.018,2.387) (-4.043,2.413) (-4.065,2.437) (-4.086,2.459) (-4.106,2.480) (-4.123,2.498) (-4.139,2.515) (-4.153,2.530) (-4.166,2.543) (-4.176,2.554) (-4.185,2.563) (-4.191,2.570) (-4.196,2.575) (-4.199,2.578) (-4.200,2.579)};
 \draw[thick,cA,{Stealth}-{Stealth}] plot coordinates {(-1.552,3.000) (-1.551,2.999) (-1.549,2.998) (-1.546,2.995) (-1.542,2.990) (-1.537,2.985) (-1.530,2.978) (-1.522,2.970) (-1.513,2.961) (-1.503,2.951) (-1.491,2.940) (-1.479,2.927) (-1.465,2.914) (-1.451,2.900) (-1.435,2.884) (-1.418,2.867) (-1.400,2.850) (-1.382,2.832) (-1.362,2.812) (-1.342,2.792) (-1.320,2.771) (-1.298,2.749) (-1.275,2.727) (-1.252,2.704) (-1.227,2.680) (-1.202,2.656) (-1.177,2.631) (-1.151,2.605) (-1.124,2.579) (-1.097,2.553) (-1.069,2.527) (-1.041,2.500) (-1.013,2.473) (-0.984,2.445) (-0.955,2.418) (-0.926,2.391) (-0.897,2.363) (-0.867,2.336) (-0.838,2.308) (-0.808,2.281) (-0.778,2.254) (-0.749,2.228) (-0.719,2.201) (-0.690,2.175) (-0.660,2.150) (-0.631,2.125) (-0.602,2.100) (-0.573,2.076) (-0.545,2.053) (-0.516,2.030) (-0.488,2.008) (-0.460,1.987) (-0.432,1.967) (-0.405,1.948) (-0.378,1.930) (-0.351,1.912) (-0.325,1.896) (-0.298,1.880) (-0.272,1.866) (-0.247,1.853) (-0.221,1.841) (-0.196,1.830) (-0.171,1.821) (-0.146,1.812) (-0.122,1.805) (-0.097,1.799) (-0.073,1.795) (-0.048,1.791) (-0.024,1.790) (-0.000,1.789) (0.024,1.790) (0.048,1.791) (0.073,1.795) (0.097,1.799) (0.122,1.805) (0.146,1.812) (0.171,1.821) (0.196,1.830) (0.221,1.841) (0.247,1.853) (0.272,1.866) (0.298,1.880) (0.325,1.896) (0.351,1.912) (0.378,1.930) (0.405,1.948) (0.432,1.967) (0.460,1.987) (0.488,2.008) (0.516,2.030) (0.545,2.053) (0.573,2.076) (0.602,2.100) (0.631,2.125) (0.660,2.150) (0.690,2.175) (0.719,2.201) (0.749,2.228) (0.778,2.254) (0.808,2.281) (0.838,2.308) (0.867,2.336) (0.897,2.363) (0.926,2.391) (0.955,2.418) (0.984,2.445) (1.013,2.473) (1.041,2.500) (1.069,2.527) (1.097,2.553) (1.124,2.579) (1.151,2.605) (1.177,2.631) (1.202,2.656) (1.227,2.680) (1.252,2.704) (1.275,2.727) (1.298,2.749) (1.320,2.771) (1.342,2.792) (1.362,2.812) (1.382,2.832) (1.400,2.850) (1.418,2.867) (1.435,2.884) (1.451,2.900) (1.465,2.914) (1.479,2.927) (1.491,2.940) (1.503,2.951) (1.513,2.961) (1.522,2.970) (1.530,2.978) (1.537,2.985) (1.542,2.990) (1.546,2.995) (1.549,2.998) (1.551,2.999) (1.552,3.000)};
 \draw[thick,cA,{Stealth}-{Stealth}] plot coordinates {(-1.552,-3.000) (-1.551,-2.999) (-1.549,-2.998) (-1.546,-2.995) (-1.542,-2.990) (-1.537,-2.985) (-1.530,-2.978) (-1.522,-2.970) (-1.513,-2.961) (-1.503,-2.951) (-1.491,-2.940) (-1.479,-2.927) (-1.465,-2.914) (-1.451,-2.900) (-1.435,-2.884) (-1.418,-2.867) (-1.400,-2.850) (-1.382,-2.832) (-1.362,-2.812) (-1.342,-2.792) (-1.320,-2.771) (-1.298,-2.749) (-1.275,-2.727) (-1.252,-2.704) (-1.227,-2.680) (-1.202,-2.656) (-1.177,-2.631) (-1.151,-2.605) (-1.124,-2.579) (-1.097,-2.553) (-1.069,-2.527) (-1.041,-2.500) (-1.013,-2.473) (-0.984,-2.445) (-0.955,-2.418) (-0.926,-2.391) (-0.897,-2.363) (-0.867,-2.336) (-0.838,-2.308) (-0.808,-2.281) (-0.778,-2.254) (-0.749,-2.228) (-0.719,-2.201) (-0.690,-2.175) (-0.660,-2.150) (-0.631,-2.125) (-0.602,-2.100) (-0.573,-2.076) (-0.545,-2.053) (-0.516,-2.030) (-0.488,-2.008) (-0.460,-1.987) (-0.432,-1.967) (-0.405,-1.948) (-0.378,-1.930) (-0.351,-1.912) (-0.325,-1.896) (-0.298,-1.880) (-0.272,-1.866) (-0.247,-1.853) (-0.221,-1.841) (-0.196,-1.830) (-0.171,-1.821) (-0.146,-1.812) (-0.122,-1.805) (-0.097,-1.799) (-0.073,-1.795) (-0.048,-1.791) (-0.024,-1.790) (-0.000,-1.789) (0.024,-1.790) (0.048,-1.791) (0.073,-1.795) (0.097,-1.799) (0.122,-1.805) (0.146,-1.812) (0.171,-1.821) (0.196,-1.830) (0.221,-1.841) (0.247,-1.853) (0.272,-1.866) (0.298,-1.880) (0.325,-1.896) (0.351,-1.912) (0.378,-1.930) (0.405,-1.948) (0.432,-1.967) (0.460,-1.987) (0.488,-2.008) (0.516,-2.030) (0.545,-2.053) (0.573,-2.076) (0.602,-2.100) (0.631,-2.125) (0.660,-2.150) (0.690,-2.175) (0.719,-2.201) (0.749,-2.228) (0.778,-2.254) (0.808,-2.281) (0.838,-2.308) (0.867,-2.336) (0.897,-2.363) (0.926,-2.391) (0.955,-2.418) (0.984,-2.445) (1.013,-2.473) (1.041,-2.500) (1.069,-2.527) (1.097,-2.553) (1.124,-2.579) (1.151,-2.605) (1.177,-2.631) (1.202,-2.656) (1.227,-2.680) (1.252,-2.704) (1.275,-2.727) (1.298,-2.749) (1.320,-2.771) (1.342,-2.792) (1.362,-2.812) (1.382,-2.832) (1.400,-2.850) (1.418,-2.867) (1.435,-2.884) (1.451,-2.900) (1.465,-2.914) (1.479,-2.927) (1.491,-2.940) (1.503,-2.951) (1.513,-2.961) (1.522,-2.970) (1.530,-2.978) (1.537,-2.985) (1.542,-2.990) (1.546,-2.995) (1.549,-2.998) (1.551,-2.999) (1.552,-3.000)};
\end{tikzpicture}
\end{minipage}\hfill
\begin{minipage}[c]{0.54\linewidth}
\setlength{\captionindent}{0pt}
\figcaption{The real affine curve in Examples~\ref{ex:circle} and~\ref{ex:circle-count} projects onto one oval and four unbounded arcs in the $(x,z)$-plane, in agreement with $(\Nb,\Nu)=(1,4)$. The identity $y=(x^2-z^2+\frac15)/3$ gives a continuous inverse, so the projection is a homeomorphism onto the image.}
\label{fig:circle-curve}
\end{minipage}
\par\medskip

\begin{remark}[The number of unbounded components]\label{rem:unbounded}
When the projective intersection curve $\X$ is smooth, removing $j>0$ points at infinity from an oval leaves $j$ unbounded arcs.
Thus $\Nu=\#D$, as in Example~\ref{ex:circle-count}.
For singular curves, $\Nb$ and $\#D$ need not determine $\Nu$.
Even the homology groups of $X$ and $(X,D)$ computed by the spectral sequences in Section~\ref{subsec:spectral} can fail to distinguish different values of $\Nu$.

Consider the figure-eight quartic of family~$5$ and two choices of the plane at infinity, each meeting $X$ in two points away from the node (Table~\ref{tab:node}).
If both points lie on the same loop, removing them leaves a loop with two rays attached at the node and a separate open arc (\M{M017}), so $\Nu=2$.
If the points lie on different loops, the affine curve is a cross (\M{M020}), so $\Nu=1$.
Yet in both cases $b_0(X)=1$, $b_1(X)=2$, $\#D=2$, $\Nb=0$ and $\dim H_1(X,D)=3$.
Appendix~\ref{sec:canonical} shows how the joint signature record distinguishes the two configurations and determines $\Nu$.
\end{remark}

\linespread{1}\selectfont
\section{Sufficiency and necessity of the joint signature record}\label{sec:reduced}

The family calculations in Appendix~\ref{sec:canonical} show that the enriched joint signature record determines the affine morphology (Section~\ref{subsec:sufficiency}, Theorem~\ref{thm:sufficiency}).
How much of this information do we need?
The main result of this section is that the reduced record of Definition~\ref{def:joint} suffices (Theorem~\ref{thm:reduced}).

Section~\ref{subsec:real-blocks} shows how the recorded indices determine both signatures.
Together with the root multiplicities, the indices also determine the signed real blocks, with one exception.
Section~\ref{subsec:exceptional} explains how items~(iii) and~(iv) resolve the remaining ambiguities at nonreal and real roots, respectively.
The reduced record determines the affine morphology without classifying the pencils up to congruence.
Finally, the examples in Section~\ref{subsec:necessity} show what can go wrong if we omit part of the reduced record (Proposition~\ref{prop:necessity}).

\subsection{Sufficiency}\label{subsec:sufficiency}
\begin{theorem}\label{thm:sufficiency}
Let $(Q_1,Q_2)$ and $(Q_1',Q_2')$ be two pairs of real quadrics satisfying~\hyp, and let $H$ and $H'$ be real planes.
If the inputs $(Q_1,Q_2;H)$ and $(Q_1',Q_2';H')$ have equal enriched joint signature records (Definition~\ref{def:joint}), then their affine morphologies (Definition~\ref{def:morphology}) are equivalent.
In particular, the two affine curves have the same numbers $\Nb$ and $\Nu$ of bounded and unbounded components.
\end{theorem}

\begin{proof}
To compare the ordered signed block data of Section~\ref{subsec:canonical}, choose corresponding nonsingular members as first generators and orient the parameter circles compatibly.
By Definition~\ref{def:joint}, the two pencils have identical ordered signed block data.
Hence the intersections belong to the same projective family (Section~\ref{subsec:canonical}).
Propositions~\ref{prop:easy} and~\ref{prop:cut-determinacy} show that in each of the $35$ families the enriched record determines the affine morphology.
\end{proof}

We next show that the reduced record determines the signed block data of $M$ up to one ambiguity that does not affect the affine morphology.

\begin{theorem}\label{thm:reduced}
Let $(Q_1,Q_2)$ and $(Q_1',Q_2')$ be two pairs of real quadrics satisfying~\hyp, and let $H$ and $H'$ be real planes.
If the inputs $(Q_1,Q_2;H)$ and $(Q_1',Q_2';H')$ have equal reduced joint signature records (items~(i)--(iv) of Definition~\ref{def:joint}), then the two affine morphologies are equivalent.
\end{theorem}

Outside the two exceptional cases in Definition~\ref{def:joint}(iii) and~(iv), items~(i) and~(ii) alone determine the affine morphology.
The proof occupies Sections~\ref{subsec:real-blocks} and~\ref{subsec:exceptional}.

\subsection{Recovering signatures and real blocks from the index functions}\label{subsec:real-blocks}
Item~(ii) of Definition~\ref{def:joint} gives the indices of $M$ and $R$ at every mark and one pair of values on each component of $S^1\setminus Z$.
On each component, $M$ is nonsingular, so its index is constant.
The same holds for $R$ when $G\not\equiv0$.
When $G\equiv0$, only the zeros of $F$ are marked.
The following lemma shows why these marks suffice.

\begin{lemma}\label{lem:singular-events}
Assume $F\not\equiv0$ and $G\equiv0$.
Away from the roots of $F$, the restricted pencil has rank two and locally constant signature.
\end{lemma}
\begin{proof}
In a basis of $\RR^4$ extending the chosen basis of $V$, the pencil has the block form
\[
 \begin{pmatrix}
 R(\omega) & *\\
 * & *
 \end{pmatrix}.
\]
If $F(\omega)\ne0$, this matrix has rank four.
Deleting the last row and column lowers the rank by at most one per deletion, so $\rank R(\omega)\ge4-1-1=2$.
Since $\det R(\omega)=G(\omega)=0$, the rank is exactly two.

On each arc where $F(\omega)\ne0$, one eigenvalue of $R(\omega)$ is zero.
Since $\rank R(\omega)=2$ throughout the arc, the other two never vanish.
By continuity, neither can change sign, so the signature is constant.
\end{proof}

Thus items~(i) and~(ii) determine both index functions up to the common reparametrization of Definition~\ref{def:joint}.
The signature at $\omega$ follows from the indices at $\omega$ and $-\omega$.
For a pencil of size $n$, \eqref{eq:antipodal} gives
\[
 \im(\omega)=\ip(-\omega),\qquad i^0(\omega)=n-\ip(\omega)-\ip(-\omega).
\]
In particular, the indices at a root and its antipode determine the rank at the root.
The values on the intervening arcs alone do not suffice (Proposition~\ref{prop:necessity}(c)).

To recover the signed blocks of a regular pencil, we compare the index at each real root with its values on the two adjacent arcs.

\begin{lemma}[Local block recovery]\label{lem:block-recovery}
Let $M$ be a regular real symmetric pencil of size $n\le4$, and let $\zeta$ be a real root of $\det M$.
Choose an affine coordinate $t$ so that $t(\zeta)=0$ and $t$ increases in the chosen direction on $S^1$.
For sufficiently small $\delta>0$, set
\[
 k=\ord_0\det M,\qquad c=\corank M(0),\qquad p_\pm=\ip\big(M(\pm\delta)\big)-\ip\big(M(0)\big).
\]
For $n\le3$, the four numbers $k,c,p_-,p_+$ determine the sizes and signs of all canonical blocks at $\zeta$.
For $n=4$, they do so unless $k=4$, $c=2$ and $p_-=p_+=1$.
In this exceptional case the three possibilities are
\begin{equation}\label{eq:ambiguity}
 (3^+,1^-),\qquad (3^-,1^+),\qquad (2^+,2^-)
\end{equation}
with $s^\epsilon$ denoting the block $C_{s,\epsilon}$ of size $s$ and sign $\epsilon$ from Section~\ref{subsec:canonical}.
\end{lemma}

\begin{proof}
Only blocks at $\zeta$ contribute to $p_\pm$.
The matrix $C_{s,+}(t)$ has $t$ on the antidiagonal, $1$ immediately below it and zeros elsewhere.
In each block, exactly one eigenvalue vanishes at $t=0$.
Near zero, the remaining eigenvalues keep their signs. Dividing the determinant by the product of these eigenvalues gives the vanishing eigenvalue.
The block contributes $1$ to $p_\pm$ if this quotient is positive at $\pm\delta$ and $0$ otherwise.
\[
\begin{array}{@{}l@{\qquad}cccc@{}}\toprule
 s&1&2&3&4\\ \midrule
 \det C_{s,+}(t)&t&-t^2&-t^3&t^4\\
 \text{nonzero eigenvalues of } C_{s,+}(0)&\text{none}&1&1,-1&1,1,-1\\ \midrule
 \text{contribution of } C_{s,+}\text{ to }(p_-,p_+)&(0,1)&(0,0)&(0,1)&(0,0)\\
 \text{contribution of } C_{s,-}\text{ to }(p_-,p_+)&(1,0)&(1,1)&(1,0)&(1,1)\\
 \bottomrule
\end{array}
\]
For example, $\det C_{3,+}(t)=-t^3$.
The two eigenvalues near $1$ and $-1$ have negative product, so the third has the sign of $t$.
Hence $C_{3,+}$ contributes $(0,1)$ and $C_{3,-}=-C_{3,+}$ contributes $(1,0)$.

Since $\det C_{s,\epsilon}(t)=\pm t^s$ and $C_{s,\epsilon}(0)$ has corank one, $k$ is the sum of the block sizes and $c$ is the number of blocks.
For $k\le4$, the partition of $k$ into $c$ parts is unique unless $(k,c)=(4,2)$.

We now determine the block signs. Since $p_-$ counts the minus signs, $p_-$ suffices for blocks of equal size.

For $2+1$ and $2+1+1$, let $x$ and $y$ denote the numbers of $1^-$ and $2^-$ blocks, respectively.
Of the $c-1$ blocks of size one, $c-1-x$ have sign $+$.
Thus $(x,y)$ is the unique solution of
\[
 x+y=p_-,\qquad (c-1-x)+y=p_+.
\]

\enlargethispage{1.5\baselineskip}
For $(k,c)=(4,2)$, the partition $3+1$ gives $p_+=2-p_-$ and $2+2$ gives $p_+=p_-$.
If $p_-=0$ or $2$, the two blocks have the same sign and $p_+$ distinguishes the partitions.
If $p_-=1$, both partitions give $p_+=1$ with one block of each sign, yielding exactly~\eqref{eq:ambiguity}.
\end{proof}

Reversing the orientation of $S^1$ exchanges $p_-$ and $p_+$.
As the table shows, this reverses the sign of each odd block and preserves the sign of each even block.
The recovered signs therefore transform under homeomorphisms of $S^1$ as required by Definition~\ref{def:joint}.

\subsection{The two exceptional cases}\label{subsec:exceptional}
Items~(iii) and~(iv) of Definition~\ref{def:joint} distinguish projective families with the same signature sequence for $M$.
The minimal polynomial tests of Tu et al.~\cite[Section~4.4]{TWMW09} recover these data without computing generalized eigenvectors.

Choose independent members $M_0,M_1$ of the pencil with $M_0$ invertible.
Set $T=M_0^{-1}M_1$.
Then
\[
 sM_0-M_1=M_0(sI-T),\qquad
 \chi_T(s)=\det(sI-T)=\frac{\det(sM_0-M_1)}{\det M_0}.
\]
In this coordinate, the roots of $F$ are the eigenvalues of $T$, with the same block sizes (Section~\ref{subsec:canonical}).
Let $m_\alpha$ denote the largest block size at an eigenvalue $\alpha$.
For any polynomial $q$,
\[
 q(T)=0\quad\Longleftrightarrow\quad (s-\alpha)^{m_\alpha}\text{ divides }q(s)\text{ for every eigenvalue }\alpha\text{ of }T.
\]

\paragraph{(iii) No real root of $F$.}
The signature of $M$ is constant on $S^1$ because $M$ is everywhere nonsingular.
Since $M(-\omega)=-M(\omega)$, the constant signature must be $(2,2,0)$.
Three projective families share this signature.

If $\chi_T$ has four simple roots, we obtain family~$4$.
Otherwise $\chi_T=\psi^2$ for an irreducible real quadratic $\psi$.
Each root has multiplicity two in $\chi_T$ and one in $\psi$.
The block sizes agree by conjugation, so
\[
 \begin{aligned}
 \psi(T)=0 &\iff \text{each root has two blocks of size one} &&\text{(family $31$)},\\
 \psi(T)\ne0 &\iff \text{each root has one block of size two} &&\text{(family $11$)}.
 \end{aligned}
\]

\paragraph{(iv) A quadruple real root of $F$.}
Suppose $c=2$ and $p_-=p_+=1$.
Lemma~\ref{lem:block-recovery} leaves the three possibilities in~\eqref{eq:ambiguity}.
Let $\zeta$ be the unique eigenvalue of $T$.
The largest block has size two or three, so
\[
 \begin{aligned}
 (T-\zeta I)^2=0 &\iff \text{the partition is }(2,2) &&\text{(family $35$)},\\
 (T-\zeta I)^2\ne0 &\iff \text{the partition is }(3,1) &&\text{(family $26$)}.
 \end{aligned}
\]
For $(3,1)$, item~(iv) does not specify which block carries the positive sign.

\begin{proposition}\label{prop:31}
Suppose the signed blocks at a quadruple real root of $F$ are $(3^+,1^-)$ or $(3^-,1^+)$.
Then items~(i) and~(ii) of Definition~\ref{def:joint} determine the affine morphology.
\end{proposition}

\begin{proof}
Both sign assignments give family~$26$.
We use the conditions for this family in Table~\ref{tab:routes}, derived in Section~\ref{subsec:conics}.
Let $\xi$ denote the quadruple root of $F$.

Item~(i) specifies whether $G\equiv0$.
If $G\not\equiv0$, item~(i) also gives the order of $G$ at $\xi$ and the number of other distinct real roots of $G$.
The only additional quantity needed is $\rank R(\xi)$, determined by~(ii) as in Section~\ref{subsec:real-blocks}.
Negating both generators interchanges the sign assignments and replaces $R$ by $-R$, leaving all these data unchanged.
\end{proof}

\begin{proof}[Proof of Theorem~\ref{thm:reduced}]
Suppose two inputs have equal reduced records.
If item~(iv) gives the partition $(3,1)$, Proposition~\ref{prop:31} proves the claim.
In every other case we show that the enriched records agree.

Item~(i) gives parts~(a) and~(c) of Definition~\ref{def:joint}, and Section~\ref{subsec:real-blocks} recovers the signatures in~(b) from~(i) and~(ii).
It remains to compare the block data in~(d).
When $G\equiv0$, no block data are required for $R$.

At real roots, Lemma~\ref{lem:block-recovery} determines the block sizes and signs from~(i) and~(ii) except in~\eqref{eq:ambiguity}.
Since we have already treated $(3,1)$, only $(2^+,2^-)$ remains in~\eqref{eq:ambiguity}.

Subtracting the total real multiplicity in~(i) from the degree gives the number of nonreal roots counted with multiplicity.
For $G\not\equiv0$, this number is zero or two.
The same holds for $F$ if $F$ has a real root.
Two nonreal roots necessarily form a simple conjugate pair.
If $F$ has no real root, item~(iii) gives the multiplicities and block sizes at all nonreal roots.

The enriched records therefore agree, and Theorem~\ref{thm:sufficiency} gives the result.
\end{proof}

\subsection{The role of the recorded data}\label{subsec:necessity}
By Theorem~\ref{thm:reduced}, items~(i)--(iv) of Definition~\ref{def:joint} together determine the affine morphology.
The examples below show that no three of these items suffice in general.

\begin{proposition}\label{prop:necessity}
The separate signature sequences of $M$ and $R$ do not determine the affine morphology, as Table~\ref{tab:necessity}\textup{(a)} shows. In each group of~\textup{(b)--(e)}, the affine morphologies are pairwise distinct even though the reduced records differ only in the data shown in bold.
\end{proposition}

\begin{proof}
Write $H=\{h=0\}$, $t=\lambda/\mu$ and $\omega=(0,1)$.

(a) Take $Q_1=xz-y^2$ and $Q_2=w(x-z)+x^2+z^2$. For $h=2w+x+7z$ and $h=2w+x-z+4y$, the monic forms of $G(t)$ are $t^2(t-6)$ and $(t+2)^2(t-2)$, respectively. In both cases the successive interval indices of $R$ on $\mu>0$ are $2,2,1$. The signatures at the double and simple roots are $(1,0,2)$ and $(1,1,1)$. The common root of $F$ and $G$ is $0$ in the first case and $-2$ in the second. Cells $20$ and $8$ of Table~\ref{tab:node} give $\Nu=2$ and $\Nu=1$, respectively.

Even without common roots, the order matters. In cells $4$ (\M{M022}) and $26$ (\M{M019}), all three roots of $G$ are simple with signature $(1,1,1)$. Two lie below $-2$ in cell $4$ and none in cell $26$.

\smallskip
(b$_1$) Take $Q_1=2xy+z^2+w^2$, $Q_2=4w[x-a(y+w)]-(z-w)^2$ and $h=w$. For $a=0,1$ we obtain $F(t)=t^3(2-t)$ and $F(t)=t(2-t)^3$, respectively. Both roots have corank one, so the increase in $\ip(M)$ from $1$ to $3$ requires a jump of $+1$ at each root. The kernel at the triple root gives the cusp, $[0:1:0:0]$ for $a=0$ and $[1:-1:-1:1]$ for $a=1$.

\smallskip
(b$_2$) Take $Q_1=xy$ and $Q_2=x^2+y^2+z^2-w^2$. For $h=x+z+w$ and $h=2x+w$, eliminating $w$ gives $G=-\mu^3$ and $G=-\mu(\lambda^2+12\mu^2)/4$, respectively. Both restrictions have signature $(2,1,0)$ for finite $t$ and $(1,1,1)$ at infinity. Of the two nodes $[0:0:1:\pm1]$, one lies on the first plane and neither lies on the second.

\smallskip
(c) Keep $Q_1$ from (b$_1$) and take $Q_2=ay^2-z^2-2w^2$, $h=y-w$. For $\lambda\ne0$ the $x,y$ blocks of $M$ and $R$ have determinant $-\lambda^2$. At $\omega$ the restricted form $(a-2)y^2-z^2$ has the same signature for $a=0,1$. Only $\ip(M(\omega))$ changes, from $0$ to $1$. Every real affine point has $y\ne0$. Setting $y=1$ gives $z^2+2w^2=a$, with $x$ determined by $Q_1=0$.

\smallskip
(d) Take $Q_1=x^2-y^2+z^2-w^2$, $Q_2=2(xy+byw+kzw)$ and $h=w$. For $(b,k)=(0,2),(1,2),(0,1)$ the polynomials $F(t)$ are $(t^2+1)(t^2+4)$, $(t^2+2)^2$ and $(t^2+1)^2$, respectively. Thus $\ip(M)=2$ throughout $S^1$. In the second case $G(t)=-t(t^2+1)$ is nonzero at both roots of $F$, so each has corank one. In the third, $M$ consists of two identical blocks.

\smallskip
(e) Take $Q_1=z(y+bw)$, $Q_2=y^2+xz-w^2$ and $h=w$. Since $4F=\mu^4$, the index is $2$ for finite $t$ and $1$ at infinity. As $b$ changes from $0$ to $1$, the rank of $(A_2^{-1}A_1)^2$ drops from $1$ to $0$, so the partition changes from $(3,1)$ to $(2,2)$. In the chart $w=1$, the conic $y=-b$, $xz=1-b^2$ splits for $b=1$, doubling the line $y=-1$, $z=0$.

The last column of Table~\ref{tab:necessity} follows from the classification in Table~\ref{tab:routes}.
\end{proof}

\par\smallskip
\noindent\begin{minipage}{\linewidth}
\makeatletter\def\@captype{table}\makeatother
\centering\small
\setlength{\tabcolsep}{2.4pt}
\setlength{\belowcaptionskip}{0pt}
\renewcommand{\arraystretch}{1.23}
\newcommand{\val}[1]{{\boldmath$#1$}}
\begin{tabular*}{\linewidth}{@{\extracolsep{\fill}}llllcll@{}}
\toprule
 & Shared data & Choice & Recorded datum & Value & Affine curve & ID\\
\midrule
(a)& \multirow{2}{*}{\shortstack[l]{$M$ and the signature\\sequence of $R$}} & $h=2w+x+7z$ & \multirow{2}{*}{Common root} & \val{0} & $N_u=2$ & \M{M017}\\
&& $h=2w+x-z+4y$ &&\val{-2}& $N_u=1$ & \M{M020}\\
\midrule
(b$_1$)& \multirow{2}{*}{$R$ and $\ip(M)$} & $a=0$ & \multirow{2}{*}{$(\ord_0 F,\ord_2 F)$} & \val{(3,1)} & No finite cusp & \M{M013}\\
&& $a=1$ && \val{(1,3)} & Finite cusp & \M{M034}\\
\midrule
(b$_2$)& \multirow{2}{*}{$M$ and $\ip(R)$} & $h=x+z+w$ & \multirow{2}{*}{$\ord_\infty G$} & \val{3} & One finite node & \M{M063}\\
&& $h=2x+w$ && \val{1} & Two finite nodes & \M{M056}\\
\midrule
(c)& \multirow{2}{*}{\shortstack[l]{$F,G,\ip(R)$ and\\$\ip(M)$ off $\omega$}} & $a=0$ & \multirow{2}{*}{$\ip(M(\omega))$} & \val{0} & Isolated point & \M{M071}\\
&& $a=1$ && \val{1} & One oval & \M{M028}\\
\midrule
(d)& \multirow{3}{*}{$R$ and $\ip(M)$} & $(b,k)=(0,2)$ & \multirow{3}{*}{\shortstack[l]{Block sizes at each\\nonreal root of $F$}} & \val{(1)} & Smooth quartic & \M{M001}\\
&& $(b,k)=(1,2)$ && \val{(2)} & Cubic and line & \M{M045}\\
&& $(b,k)=(0,1)$ && \val{(1,1)} & Four lines & \M{M131}\\
\midrule
(e)& \multirow{2}{*}{$F,R$ and $\ip(M)$} & $b=0$ & \multirow{2}{*}{\shortstack[l]{Block sizes at\\the quadruple root}} & \val{(3,1)} & Four open arcs & \M{M114}\\
&& $b=1$ && \val{(2,2)} & Cross and line & \M{M138}\\
\bottomrule
\end{tabular*}
\caption{Comparisons for Proposition~\ref{prop:necessity}. Bold entries mark the data that differ within each group. The components in (d) are taken over $\CC$.}
\label{tab:necessity}
\end{minipage}\par\smallskip

\section{The algorithm and the decision routes}\label{sec:algorithm}

The algorithm first identifies the projective family of the intersection and then determines how the plane at infinity cuts the curve.
For each family, the case analysis in Appendix~\ref{sec:canonical} gives a list of mutually exclusive conditions on the joint signature record.
Each condition, which we call a \emph{decision route}, determines a unique affine morphology.
In Sections~\ref{subsec:algorithm}--\ref{subsec:scope} we present the algorithm, apply it to a nodal quartic and discuss the scope of the classification.
Section~\ref{subsec:routes} explains how to use the table of all $197$ routes.

\subsection{The algorithm}\label{subsec:algorithm}
Given $Q_1,Q_2$ and a real plane $H$, we can determine the affine morphology from the pencil $M$ and its restriction to $H$ alone (Theorem~\ref{thm:sufficiency}).

\begin{enumerate}[label=\textbf{Step \arabic*.},leftmargin=*,itemsep=3pt]
\item \emph{Check the input.} Form the matrices $A_1,A_2$ and their restrictions $B_1,B_2$ to $H$.
Compute $F$ and verify that $Q_1,Q_2$ are linearly independent and $F\not\equiv0$.
\item \emph{Construct the joint record.} Compute $G$ and form the set $Z$ of Definition~\ref{def:joint}.
If $G\not\equiv0$, isolate the real roots of both polynomials on the same parameter circle.
Record the cyclic sequence of marks on $S^1$, together with the vanishing orders of $F$ and $G$ at each mark.
If $G\equiv0$, set the corresponding flag and record the sequence for $F$ alone.
Lemma~\ref{lem:singular-events} ensures that the restricted signature is constant on each component of $S^1\setminus Z$.
In either case, compute $\In M$ and $\In R$ at every mark and at one sample point in each connected component of $S^1\setminus Z$.
\item \emph{Resolve exceptional cases.} Skip this step unless item~(iii) or~(iv) of Definition~\ref{def:joint} applies.
Choose an invertible member $M_0$ and an independent member $M_1$ of the pencil $M$.
Form $T=M_0^{-1}M_1$ and $\chi_T(s)=\det(sM_0-M_1)/\det M_0$ (Section~\ref{subsec:exceptional}).

If $F$ has no real root, determine whether $\chi_T$ has two distinct conjugate pairs of simple roots or one pair of double roots.
For a pair of double roots, write $\chi_T=\psi^2$ with $\psi$ a real irreducible quadratic and test whether $\psi(T)=0$.

If $F$ has a quadruple real root in the exceptional case of Lemma~\ref{lem:block-recovery}, let $\zeta$ be the unique eigenvalue of $T$.
Test whether $(T-\zeta I)^2=0$.
\item \emph{Select a route.} Use Lemma~\ref{lem:block-recovery} and the results of Step~3 to recover the block data.
The sign ambiguity in Proposition~\ref{prop:31} does not affect the choice of family.
Identify the projective family and test the corresponding conditions in Table~\ref{tab:routes} using the data from Steps~2 and~3 (Section~\ref{subsec:conventions}).
Exactly one route applies.
\item \emph{Return the affine morphology.} The catalogue entry for the selected route (Section~\ref{subsec:catalogue}) gives the data in Definition~\ref{def:morphology} and the counts $(\Nb,\Nu)$.
\end{enumerate}

\paragraph{Complexity.}
The degrees of $F$ and $G$ are at most four and three, respectively.
Step~2 therefore isolates at most seven distinct real projective roots, corresponding to at most fourteen points of $S^1$ in antipodal pairs.
Each root has degree at most four over the coefficient field.
Calculations in projective coordinates avoid normalization to the unit circle.

The algorithm therefore makes only a constant number of calls to subroutines for polynomials and matrices of bounded size.
These subroutines perform square-free decomposition, real root isolation, sign determination at real algebraic numbers and rank computation~\cite{BPR06}.
For example, we can isolate real roots with Sturm or Sturm--Habicht sequences and determine signs with Tarski queries or Thom encodings.
For rational coefficients, each subroutine and hence the entire algorithm runs in time polynomial in the bit size of the input.
For real algebraic coefficients, the complexity depends on how the coefficients are represented and on the cost of exact sign tests in that representation.

\subsection{A worked example}\label{subsec:example}
\begin{example}[A cross at a finite node]\label{ex:node}
Consider the two quadrics defined by
\[
\begin{aligned}
 q_1&=x^2+y^2-4z^2-2xy+4xz+yz-4x+3y-2z+3,\\
 q_2&=x^2-2y^2+5z^2+4xy-2xz+yz+2x-6y+z-3,
\end{aligned}
\]
with homogenizations $Q_1,Q_2$ and the plane at infinity $\Hinf=\{w=0\}$.
The two determinants are
\[
\begin{aligned}
 F(\lambda,\mu)&=\tfrac34(\lambda-\mu)(\lambda+\mu)(\lambda-2\mu)^2,\\
 G(\lambda,\mu)&=-\tfrac14\big(25\lambda^3-9\lambda^2\mu-129\lambda\mu^2+121\mu^3\big),
\end{aligned}
\]
so~\hyp\ holds.
In the coordinate $t=\lambda/\mu$, the cubic $G$ has no rational root.
Sturm sequences give the isolating intervals $\rho_1\in(-\frac52,-2)$, $\rho_2\in(1,\frac65)$ and $\rho_3\in(\frac32,2)$.
The roots of the two polynomials thus occur in the order $\rho_1<-1<1<\rho_2<\rho_3<2$.

On the semicircle $\mu>0$, the signature $\In M(t)$ equals $(2,1,1)$ at the three roots of $F$, $(3,1,0)$ on $(-1,1)$ and $(2,2,0)$ elsewhere.
The restricted signature $\In R(t)$ equals $(1,1,1)$ at the roots of $G$, $(1,2,0)$ on $(-\infty,\rho_1)$ and $(\rho_2,\rho_3)$, and $(2,1,0)$ elsewhere.
At $(\lambda,\mu)=(1,0)$ both matrices are nonsingular and have the same signatures as on $(2,\infty)$.
At antipodal points the first two entries of each signature are exchanged.

Lemma~\ref{lem:block-recovery} gives one block of size two at $t=2$ and simple blocks at $t=\pm1$.
The member at $t=2$ is indefinite, and the signature on both sides is $(2,2,0)$.
Hence the curve is a figure-eight quartic (family~$5$).
In Figure~\ref{fig:node}(b), the two quadrics are tangent at the node $(1,-1,0)$, the vertex of the cone $2q_1+q_2=0$.
Since $G(2,1)=-\frac{27}{4}\ne0$, the node is finite ($\delta=0$).

We now change the parameter to $t_c=(t+1)/(t-2)$, which sends the roots $-1,1,2$ of $F$ to $0,-2,\infty$ as in~\eqref{eq:node-model}.
The image of $\rho_1$ lies in $(\frac14,\frac13)$, and the images of $\rho_2,\rho_3$ lie in $(-\infty,-2)$.
Cell~$4$ of Table~\ref{tab:node} therefore applies.
Route~\route{N5-S2} gives \M{M022}, a cross at the node and two disjoint open arcs.

As a check, we apply the counting formulas.
Figure~\ref{fig:node}(a) shows that $\Lambda^1=S^1$, $\Lambda^3=\Omega^4=\varnothing$ and $\Lambda^2$ has three components.
The arc $J_1=(\rho_1,\rho_2)$ lies on the upper semicircle, $J_2$ is the antipodal image of $(\rho_2,\rho_3)$, and $J_3$ passes through $t=\infty$.
Theorem~\ref{thm:section} gives $\#D=3+1-0=4$.
Since $\Omega^3=(-1,1)$ lies entirely in $J_1$, Theorem~\ref{thm:bounded} gives $\Nb=0$.
The cross contributes one unbounded component and the two open arcs contribute two more, so $\Nu=3$.
The eight ends approach the four points of $D$ in pairs.
\end{example}

\par\medskip
\noindent\begin{minipage}{\linewidth}
\centering
\begin{minipage}[c][200pt][c]{0.48\linewidth}
\centering
\begin{tikzpicture}[scale=0.97]
\definecolor{omegacol}{RGB}{214,128,0}
\definecolor{lambdacol}{RGB}{0,82,165}
\def\Ro{2.3}
\def\Ri{1.55}
\draw[gray!35] (-3.3,0) -- (3.3,0) node[right,black] {$\lambda$};
\draw[gray!35] (0,-3.3) -- (0,3.3) node[above,black] {$\mu$};
\draw[gray!70] (0,0) circle (\Ro);
\draw[gray!70] (0,0) circle (\Ri);
\draw[omegacol,line width=2.6pt] (72:\Ro) arc (72:112:\Ro);
\draw[lambdacol,line width=2.6pt] (56:\Ri) arc (56:146:\Ri);
\draw[lambdacol,line width=2.6pt] (216:\Ri) arc (216:236:\Ri);
\draw[lambdacol,line width=2.6pt] (-34:\Ri) arc (-34:36:\Ri);
\foreach \a in {18,72,112,198,252,292} \draw[line width=0.6pt] (\a:\Ro-0.13) -- (\a:\Ro+0.13);
\foreach \a in {36,56,146,216,236,326} \draw[line width=0.6pt] (\a:\Ri-0.13) -- (\a:\Ri+0.13);
\foreach \a in {72,112} \filldraw[fill=white,draw=omegacol,line width=0.8pt] (\a:\Ro) circle (1.6pt);
\foreach \a in {36,56,146,216,236,326} \filldraw[fill=white,draw=lambdacol,line width=0.8pt] (\a:\Ri) circle (1.6pt);
\foreach \a/\l in {18/2,36/\rho_3,56/\rho_2,72/1,112/-1,146/\rho_1,198/2,216/\rho_3,236/\rho_2,252/1,292/-1,326/\rho_1} \node[font=\footnotesize] at (\a:\Ro+0.62) {$\l$};
\foreach \a in {0,180} \node[font=\footnotesize,text=gray] at (\a:\Ro+0.62) {$\infty$};
\foreach \a/\v in {9/2,45/2,92/3,129/2,189/2,225/2,272/1,309/2} \node[font=\scriptsize,text=omegacol!70!black] at (\a:\Ro+0.27) {$\v$};
\foreach \a/\v in {18/2,46/1,101/2,163/1,198/1,226/2,281/1,343/2} \node[font=\scriptsize,text=lambdacol!80!black] at (\a:\Ri-0.27) {$\v$};
\node[font=\footnotesize,text=lambdacol] at (101:\Ri-0.72) {$J_1$};
\node[font=\footnotesize,text=lambdacol] at (226:\Ri-0.72) {$J_2$};
\node[font=\footnotesize,text=lambdacol] at (1:\Ri-0.72) {$J_3$};
\end{tikzpicture}
\end{minipage}\hfill
\begin{minipage}[c][200pt][c]{0.48\linewidth}
\centering
\includegraphics[height=200pt,width=\linewidth,keepaspectratio]{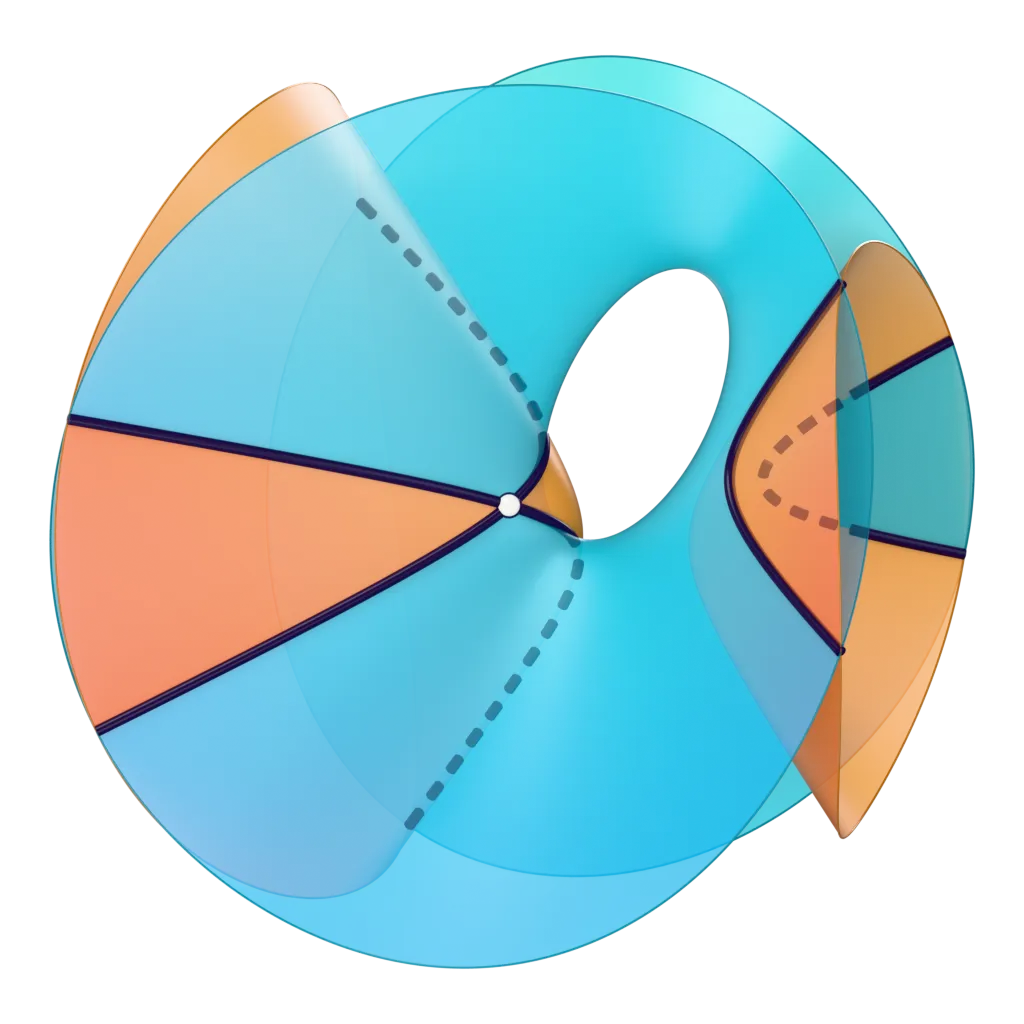}
\end{minipage}\par
\smallskip
\makebox[0.48\linewidth]{\small (a)}\hfill
\makebox[0.48\linewidth]{\small (b)}\par
\setlength{\captionindent}{0pt}
\figcaption{Example~\ref{ex:node}.
(a) The parameter circle follows the conventions of Figure~\ref{fig:circle}. Thick arcs mark $\Omega^3$ and $\Lambda^2=J_1\cup J_2\cup J_3$.
(b) The one-sheeted hyperboloid $q_1=0$ (blue) and the two-sheeted hyperboloid $q_2=0$ (orange) are tangent at the node (white dot).
The two open arcs lie on the other sheet of $q_2=0$.
Dashed lines indicate hidden parts of the intersection curve.}
\label{fig:node}
\end{minipage}
\par\medskip

\subsection{Scope and limitations}\label{subsec:scope}
The classification requires linearly independent $Q_1,Q_2$ with $F\not\equiv0$, as in~\hyp.
The restricted pencil may be singular for every parameter ($G\equiv0$).
If the pencil consists entirely of singular quadrics, as for two cones with a common apex, the real classification involves Kronecker blocks~\cite{DLLP08b,LR05,Tho91}.

The counting formulas apply more generally.
Formula~\eqref{eq:bounded} holds for arbitrary real quadratic forms and any real plane.
Formula~\eqref{eq:section} requires only that the real set $D$ be finite (Theorem~\ref{thm:section}).

The affine morphology of Definition~\ref{def:morphology} does not record the ambient isotopy class of $\Xa$ in $\RR^3$, the orders of contact with the plane at infinity or which ends approach the same point at infinity.
Nonreal singularities enter only through the component data.

\subsection{The decision routes}\label{subsec:routes}
Table~\ref{tab:routes} groups the $35$ projective families of regular pencils~\cite{TWMW09} by the components of the projective curve.
For each family, the table gives the real projective morphology and the corresponding models. Each row lists a witness plane and links the route to the catalogue entry for the affine morphology.
A route name begins with a letter, followed by the family number and a suffix.
Of the $197$ routes, $84$ belong to families without real gluing (\route{E}), $17$ to the crunodal quartics of families~$5$ and~$8$ (\route{N}), $70$ to reducible families with real gluing (\route{R}) and $26$ to line configurations (\route{L}).

\paragraph{How to read the routes.}
First determine the family from the ordered signed block data of the pencil $M$ (Section~\ref{subsec:canonical}).
For the singular families $5$--$35$, use Lemma~\ref{lem:transfer} to transfer the plane to the corresponding canonical model.
On this model, every route condition can be evaluated from the joint signature record (Section~\ref{subsec:conventions}).
For the smooth families $1$--$4$, a change of generators preserves the cross-ratio of the four roots of $F$, so no single model represents every input.
Instead, compute $(\Nb,\#D)$ directly on the input using~\eqref{eq:bounded} and~\eqref{eq:section}.
The two counts alone select the route within each smooth family.
In all families, exactly one route applies.

The route conditions use the following notation.
\begin{itemize}[beginpenalty=10000]
\item Use~\eqref{eq:bounded} for $\Nb$ and, when $D$ is finite,~\eqref{eq:section} for $\#D$ (Theorems~\ref{thm:bounded} and~\ref{thm:section}).
The flag $\delta$ equals $1$ if the distinguished singular point lies on $H$ and $0$ otherwise (Section~\ref{subsec:irreducible}).
\item For conics of $\X$ defined over $\RR$, set $K_{\mathrm{real}}=1$ if $H$ contains a conic with real points and $K_{\mathrm{imag}}=1$ if $H$ contains one without real points.
Each flag is zero otherwise (Lemma~\ref{lem:conic-in-H}).
\item For the canonical generators, put $B_i=Q_i|_H$ and $\rho_i=\rank B_i$.
If $B_1$ is indefinite of rank two, choose a nonzero vector $\xi\in\ker B_1$ and put $\tau=\sgn B_2(\xi)$.
When $Q_i$ has rank three and its kernel lies in $H$, $\eta(B_i)\in\{0,1,2\}$ counts the distinct real zeros of the induced binary form (Section~\ref{subsec:conventions}).
\item For $G\not\equiv0$, the orders $\ord_0G$ and $\ord_\infty G$ refer to $t=0$ ($\lambda=0$) and $t=\infty$ ($\mu=0$), respectively.
\item $\#Z_\RR(G)$ is the number of distinct finite real roots of $G$.
Of these roots, $\#Z_\RR^-(G)$ are negative and $\#Z_\RR^+(G)$ are positive.
\item In family~10 with one finite node, the table assumes that $P_\infty$ is finite ($\rho_1=3$).
If $P_0$ is finite ($\rho_2=3$), replace $\eta(B_2)$ and $\ord_0G$ by $\eta(B_1)$ and $\ord_\infty G$, respectively.
\item In family~28, $v_1,v_2$ count the finite vertices in each of the two pairs.
Set $v_1=0$ if $\rho_2\le1$.
For $\rho_2>1$, set $v_1=2$ if $G\not\equiv0$ and $\ord_0G=1$, and $v_1=1$ otherwise.
The rule for $v_2$ uses $\rho_1$ and $\ord_\infty G$ in place of $\rho_2$ and $\ord_0G$.
\end{itemize}

\paragraph{The figure-eight cells.} When the node in family~$5$ is finite, use Table~\ref{tab:node} to determine which of the $28$ cells of Proposition~\ref{prop:node} contains the restricted cubic.

{\footnotesize
\renewcommand{\arraystretch}{1.02}
\setlength{\tabcolsep}{3pt}
\setlength{\LTpost}{0pt}
\begin{longtable}{@{}p{0.12\linewidth}>{\raggedright\arraybackslash}p{0.49\linewidth}>{\raggedright\arraybackslash}p{0.24\linewidth}l@{}}
\caption{Canonical models and decision routes, grouped by the components of the projective curve. Each shaded header gives the Segre characteristic, the number $r$ of distinct real roots of $F$, the model and the real projective morphology. The models for the smooth families $1$--$4$ are representatives. A witness $(a,b,c,d)$ denotes the plane $ax+by+cz+dw=0$.}\label{tab:routes}\\
\toprule Route & Condition & Witness & ID\\\midrule\endfirsthead
\toprule Route & Condition & Witness & ID\\\midrule\endhead
\bottomrule\endfoot
\multicolumn{4}{@{}l}{\bfseries Irreducible quartics (families 1--9)}\\*
\midrule
\rowcolor{black!7}\multicolumn{4}{@{}p{\linewidth}@{}}{\textbf{Family 1.}\enspace $[1111]$, $r=4$;\enspace $Q_1=x^{2}+y^{2}+z^{2}-w^{2},\ Q_2=4x^{2}+9y^{2}-w^{2}$;\enspace smooth; two contractible ovals.}\\*
\leavevmode\hypertarget{route:E1-0C2R}{\route{E1-0C2R}} & $\Nb=0,\ \#D=2$ & $(2,0,0,-1)$ & \M{M001}\\
\leavevmode\hypertarget{route:E1-0C3R}{\route{E1-0C3R}} & $\Nb=0,\ \#D=3$ & $(7,0,-\sqrt3,-2)$ & \M{M002}\\
\leavevmode\hypertarget{route:E1-0C4R}{\route{E1-0C4R}} & $\Nb=0,\ \#D=4$ & $(1,0,0,0)$ & \M{M003}\\
\leavevmode\hypertarget{route:E1-1C1R}{\route{E1-1C1R}} & $\Nb=1,\ \#D=1$ & $(1,0,\sqrt3,-2)$ & \M{M004}\\
\leavevmode\hypertarget{route:E1-1C2R}{\route{E1-1C2R}} & $\Nb=1,\ \#D=2$ & $(-2,0,4,-3)$ & \M{M005}\\
\leavevmode\hypertarget{route:E1-1C3R}{\route{E1-1C3R}} & $\Nb=1,\ \#D=3$ & $(1,0,5\sqrt3,-8)$ & \M{M006}\\
\end{longtable}
}

\suppressfloats[t]
\begin{table}[htp]
\centering\footnotesize
\setlength{\tabcolsep}{3pt}
\begin{tabular}{@{}rccccccc@{\hspace{2.2em}}rccccccc@{}}
\toprule
cell & $(-\infty,-2)$ & $-2$ & $(-2,0)$ & $0$ & $(0,\infty)$ & $(k_I,k_J)$ & ID & cell & $(-\infty,-2)$ & $-2$ & $(-2,0)$ & $0$ & $(0,\infty)$ & $(k_I,k_J)$ & ID\\
\cmidrule(r{1.1em}){1-8}\cmidrule(l){9-16}
1 & $2$ & -- & -- & $1$ & -- & $(1,2)$ & \M{M021} & 15 & -- & -- & $1,1$ & $1$ & -- & $(0,0)$ & \M{M012}\\
2 & $2$ & -- & -- & -- & $1$ & $(1,2)$ & \M{M021} & 16 & -- & -- & $1,1$ & -- & $1$ & $(0,0)$ & \M{M012}\\
3 & $1,1$ & -- & -- & $1$ & -- & $(2,2)$ & \M{M022} & 17 & -- & -- & $1$ & $2$ & -- & $(0,0)$ & \M{M012}\\
4 & $1,1$ & -- & -- & -- & $1$ & $(2,2)$ & \M{M022} & 18 & -- & -- & $1$ & $1$ & $1$ & $(0,0)$ & \M{M012}\\
5 & $1$ & $1$ & -- & $1$ & -- & $(2,2)$ & \M{M022} & 19 & -- & -- & -- & $3$ & -- & $(0,1)$ & \M{M016}\\
6 & $1$ & $1$ & -- & -- & $1$ & $(2,2)$ & \M{M022} & 20 & -- & -- & -- & $2$ & $1$ & $(0,2)$ & \M{M017}\\
7 & -- & $2$ & -- & $1$ & -- & $(1,1)$ & \M{M020} & 21 & -- & -- & -- & $1$ & $2$ & $(0,3)$ & \M{M018}\\
8 & -- & $2$ & -- & -- & $1$ & $(1,1)$ & \M{M020} & 22 & -- & -- & -- & $1$ & $1,1$ & $(0,4)$ & \M{M019}\\
9 & -- & $1$ & $1$ & $1$ & -- & $(0,0)$ & \M{M012} & 23 & -- & -- & -- & -- & $3$ & $(0,2)$ & \M{M017}\\
10 & -- & $1$ & $1$ & -- & $1$ & $(0,0)$ & \M{M012} & 24 & -- & -- & -- & -- & $2,1$ & $(0,3)$ & \M{M018}\\
11 & -- & $1$ & -- & $2$ & -- & $(0,0)$ & \M{M012} & 25 & -- & -- & -- & -- & $1,2$ & $(0,3)$ & \M{M018}\\
12 & -- & $1$ & -- & $1$ & $1$ & $(0,0)$ & \M{M012} & 26 & -- & -- & -- & -- & $1,1,1$ & $(0,4)$ & \M{M019}\\
13 & -- & -- & $2$ & $1$ & -- & $(0,1)$ & \M{M016} & 27$^*$ & -- & -- & -- & $1$ & -- & $(0,2)$ & \M{M017}\\
14 & -- & -- & $2$ & -- & $1$ & $(0,1)$ & \M{M016} & 28$^*$ & -- & -- & -- & -- & $1$ & $(0,2)$ & \M{M017}\\
\bottomrule
\end{tabular}
\caption{The $28$ cells for a figure-eight quartic with a finite node.
Entries list the multiplicities of the real roots of $G$~\eqref{eq:node-cubic} in increasing order of $t$.
An asterisk indicates two nonreal roots.
The numbers $k_I$ and $k_J$ count distinct cuts~\eqref{eq:node-cut} on the two lobes ($|s|<1$ and $|s|>1$, including $s=\infty$).}
\label{tab:node}
\end{table}

\FloatBarrier

\section{The classification}\label{sec:classification}

Several decision routes can lead to the same affine morphology.
The $197$ routes in Section~\ref{subsec:routes} yield exactly $148$ affine morphologies (Theorem~\ref{thm:classification}).
Section~\ref{subsec:consequences} gives the possible component counts, and Section~\ref{subsec:catalogue} presents the catalogue.

\begin{theorem}\label{thm:classification}
Assume~\hyp.
\begin{enumerate}[(a),beginpenalty=10000]
\item In each family, every real plane satisfies exactly one route condition.
The entry for that route gives the affine morphology of the input.
\item Every route is realized by at least one input.
\item The $197$ routes yield exactly $148$ pairwise inequivalent affine morphologies, listed in Section~\ref{subsec:catalogue}.
The catalogue contains $36$ entries with a quartic component, $17$ with a cubic component, $71$ with a conic component and $23$ with only lines.
In the remaining case (\M{M148}), no geometric component survives.
\end{enumerate}
Thus intersections of two real quadrics in $\RR^3$ with a regular pencil have exactly $148$ affine morphologies up to the equivalence of Definition~\ref{def:morphology}.
\end{theorem}

\begin{proof}
(a) In families $1$--$4$, cutting a circle at $j>0$ points gives $j$ open intervals.
Thus $\Xa$ consists of $\Nb$ circles and $\#D$ open intervals.
Table~\ref{tab:routes} covers all possible pairs $(\Nb,\#D)$ since $\#D\le4$ and every noncontractible circle meets $H$.
For families $5$--$35$, the case analyses in Appendix~\ref{sec:canonical} assign each plane to exactly one route and determine the corresponding affine morphology.

(b) We verified the witness planes in Table~\ref{tab:routes} by exact arithmetic.
For smooth quartics, we computed $(\Nb,\#D)$ using Theorems~\ref{thm:bounded} and~\ref{thm:section}.
For singular curves, we checked the surviving components, the cuts and the incidences at finite real singularities.
Table~\ref{tab:node-witness} also gives a witness for each cell of Table~\ref{tab:node}.

(c) For each route, represent $\Xa$ by a graph with vertex set $\Sigma$ and one edge, ray, open arc or oval for each connected component of $\Xa\setminus\Sigma$.
Record the component data, local analytic types, point labels and branch pairings of Definition~\ref{def:morphology}.
Component labels determine the pairings except at crunodes in families $5$ and $8$, where the pairing is unique up to equivalence (Sections~\ref{subsec:irreducible} and~\ref{subsec:node}).

An equivalence induces a graph isomorphism preserving these data under the component bijection.
Conversely, any such isomorphism extends over the arcs and circles to the required homeomorphism.
Comparing canonical forms of the $197$ graphs gives $36,17,71,23$ classes with largest surviving degree $4,3,2,1$, respectively.
The four routes with no surviving component form a single class, \M{M148}, bringing the total to $148$ (Table~\ref{tab:catalogue}).
\end{proof}

\subsection{Consequences}\label{subsec:consequences}
Table~\ref{tab:NbNu} groups the $148$ affine morphologies by the numbers $\Nb$ and $\Nu$ of bounded and unbounded connected components of $\Xa$.

\begin{table}[!ht]
\centering\small
\begin{tabular}{@{}c|ccccc|c@{}}
\toprule
$\Nb\backslash\Nu$ & $0$ & $1$ & $2$ & $3$ & $4$ & total\\
\midrule
$0$ & $11$ & $42$ & $35$ & $17$ & $7$ & $112$\\
$1$ & $18$ & $4$ & $4$ & $2$ & $2$ & $30$\\
$2$ & $6$ & -- & -- & -- & -- & $6$\\
\bottomrule
\end{tabular}
\caption{Number of affine morphologies for each pair $(\Nb,\Nu)$.}
\label{tab:NbNu}
\end{table}

\begin{corollary}\label{cor:counts}
Assume~\hyp.
Then $\Nb\le2$, $\Nu\le4$ and $\Nb+\Nu\le5$.
The set of possible pairs $(\Nb,\Nu)$ is $\{0,1\}\times\{0,\dots,4\}\cup\{(2,0)\}$.
Exactly two affine morphologies attain $\Nb+\Nu=5$.
In \M{M007}, a smooth quartic has one uncut oval and one oval cut at four points.
In \M{M027}, a rational quartic has a finite acnode and four unbounded arcs.
The reduced curve $\X_{\mathrm{red}}$ has at most four finite real singular points, with equality only for the skew quadrilateral of lines (\M{M125}).
The real affine curve is empty precisely in the eleven cases of Table~\ref{tab:empty}.
\end{corollary}

\begin{proof}
All assertions follow by inspection of the catalogue, which is complete by Theorem~\ref{thm:classification}.
\end{proof}

The condition $(\Nb,\Nu)=(0,0)$ means that every real point of $\X$ lies in $H$.
The eleven affine morphologies in Table~\ref{tab:empty} differ in the complex components that survive outside $H$.

The $148$ affine morphologies give $43$ distinct homeomorphism types of the real affine curve $\Xa$.
For example, the real affine locus is a single open arc both for the cuspidal quartic \M{M033} and for the parabola \M{M124}.

\begin{table}[!ht]
\centering\small
\begin{tabular}{@{}l>{\raggedright\arraybackslash}p{0.30\linewidth}>{\raggedright\arraybackslash}p{0.52\linewidth}@{}}
\toprule
ID & surviving components & families; position of $H$\\
\midrule
\M{M009} & smooth quartic & $2$; $\X$ has no real point\\
\M{M031} & rational quartic & $7$; the acnode, the only real point, lies in $H$\\
\M{M070} & two conjugate conics & $15$, $16$, $22$; their real common points, if any, lie in $H$\\
\M{M073} & two imaginary conics & $16$; $\X$ has no real point, and neither conic lies in $H$\\
\M{M083} & imaginary double conic & $20$; $\X$ has no real point, and the conic does not lie in $H$\\
\M{M109} & imaginary conic and two conjugate lines & $25$; the real common point of the lines lies in $H$\\
\M{M123} & one imaginary conic & $16$, $17$, $25$; $H$ contains the other imaginary conic, the real conic, or the two conjugate lines\\
\M{M128} & two conjugate pairs of lines & $29$, $30$; the real points of $\X$, if any, lie in $H$\\
\M{M135} & two conjugate double lines & $33$; their real common point lies in $H$\\
\M{M145} & two conjugate lines & $27$, $34$; $H$ contains the real conic or the real double line\\
\M{M148} & none & $19$, $20$, $32$, $33$; $\X_{\mathrm{red}}\subset H$\\
\bottomrule
\end{tabular}
\caption{The eleven affine morphologies with empty real affine locus. An imaginary conic is a conic defined over $\RR$ with no real points. Family numbers refer to Table~\ref{tab:routes}.}
\label{tab:empty}
\end{table}

\FloatBarrier

\subsection{Catalogue of the 148 affine morphologies}\label{subsec:catalogue}
Table~\ref{tab:catalogue} groups the affine morphologies by the largest degree of a surviving component.
Each row shows the affine curve schematically and gives the counts $(\Nb,\Nu)$.
For each surviving complex component, the triple $(d,m,g)$ gives the degree, multiplicity and geometric genus.
The next column lists the finite real singularities by local analytic type (Table~\ref{tab:local}) and identifies all components through each point.
The last column links each affine morphology to the corresponding routes in Table~\ref{tab:routes}.

We use ``conj.''\ for a component exchanged with another by complex conjugation and ``imag.''\ for a component defined over $\RR$ with no real arc.
For conics with real arcs, ``ell.'', ``par.''\ and ``hyp.''\ stand for ellipse, parabola and hyperbola, respectively.
An ellipse has no real point on $H$, a parabola is tangent to $H$ and a hyperbola meets $H$ in two distinct real points.

As in~\cite{TWMW09}, solid curves represent components with real arcs.
Dashed curves represent conjugate components or components defined over $\RR$ with only isolated real points or no real points.
The colors match those in the component list, and disjoint pieces of a single component share a color.
We draw a component of multiplicity two only once, with a thicker stroke.

Black dots mark finite real singular points, and arrows mark unbounded ends without identifying their limiting points at infinity.
A dashed curve meets another curve only at a black dot.
The affine drawings omit intersections at nonreal points, even when the projective drawings in~\cite{TWMW09} show such intersections.
In particular, two conjugate lines with no finite real common point appear as parallel dashed segments.
A crossing of solid curves without a black dot arises from the planar projection.
The diagrams do not specify an embedding in $\RR^3$.
Only \M{M148} carries the symbol $\varnothing$, since no component survives.

{\footnotesize\setlength{\tabcolsep}{2.5pt}\renewcommand{\arraystretch}{1.05}
\setlength{\aboverulesep}{0.29ex}\setlength{\belowrulesep}{0.44ex}
\begin{longtable}{@{}>{\raggedright\arraybackslash}m{11mm}m{37mm}>{\centering\arraybackslash}m{13mm}>{\raggedright\arraybackslash}m{36mm}>{\raggedright\arraybackslash}m{27mm}>{\raggedright\arraybackslash}m{22mm}@{}}
\caption{The $148$ affine morphologies.}\label{tab:catalogue}\\
\toprule ID & \centering drawing & $(\Nb,\Nu)$ & components $(d,m,g)$ & finite real singular points & routes\\\midrule\endfirsthead
\toprule ID & \centering drawing & $(\Nb,\Nu)$ & components $(d,m,g)$ & finite real singular points & routes\\\midrule\endhead
\bottomrule\endfoot
\multicolumn{6}{@{}l}{\bfseries\small Curves with a quartic component (\M{M001}--\M{M036})}\\*
\midrule
\phantomsection\label{type:M001}\textbf{M001} & \includegraphics[page=1,width=\linewidth,trim=0 23.0pt 0 23.5pt,clip]{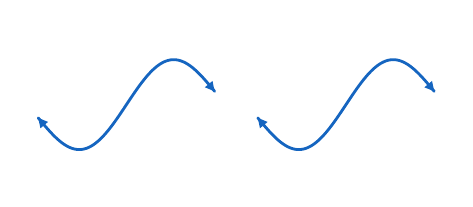} & $(0,2)$ & \textcolor{cA}{$Q$}\,$(4,1,1)$ & -- & {\scriptsize\textsf{\hyperlink{route:E1-0C2R}{E1-0C2R}, \hyperlink{route:E3-0C2R}{E3-0C2R}, \hyperlink{route:E4-2R}{E4-2R}}}\\
\arrayrulecolor{black!20}\midrule\arrayrulecolor{black}
\phantomsection\label{type:M002}\textbf{M002} & \includegraphics[page=2,width=\linewidth,trim=0 23.0pt 0 23.5pt,clip]{figures.pdf} & $(0,3)$ & \textcolor{cA}{$Q$}\,$(4,1,1)$ & -- & {\scriptsize\textsf{\hyperlink{route:E1-0C3R}{E1-0C3R}, \hyperlink{route:E3-0C3R}{E3-0C3R}, \hyperlink{route:E4-3R}{E4-3R}}}\\
\arrayrulecolor{black!20}\midrule\arrayrulecolor{black}
\phantomsection\label{type:M003}\textbf{M003} & \includegraphics[page=3,width=\linewidth,trim=0 23.0pt 0 23.5pt,clip]{figures.pdf} & $(0,4)$ & \textcolor{cA}{$Q$}\,$(4,1,1)$ & -- & {\scriptsize\textsf{\hyperlink{route:E1-0C4R}{E1-0C4R}, \hyperlink{route:E3-0C4R}{E3-0C4R}, \hyperlink{route:E4-4R}{E4-4R}}}\\
\arrayrulecolor{black!20}\midrule\arrayrulecolor{black}
\phantomsection\label{type:M004}\textbf{M004} & \includegraphics[page=4,width=\linewidth,trim=0 19.0pt 0 20.0pt,clip]{figures.pdf} & $(1,1)$ & \textcolor{cA}{$Q$}\,$(4,1,1)$ & -- & {\scriptsize\textsf{\hyperlink{route:E1-1C1R}{E1-1C1R}}}\\
\arrayrulecolor{black!20}\midrule\arrayrulecolor{black}
\phantomsection\label{type:M005}\textbf{M005} & \includegraphics[page=5,width=\linewidth,trim=0 19.0pt 0 20.0pt,clip]{figures.pdf} & $(1,2)$ & \textcolor{cA}{$Q$}\,$(4,1,1)$ & -- & {\scriptsize\textsf{\hyperlink{route:E1-1C2R}{E1-1C2R}}}\\
\end{longtable}}

\section*{Acknowledgments}
This work was supported by National Natural Science Foundation for Young Scholars (Type~A) (12525114),
the Key Project of the National Natural Science Foundation of China (12494550 and 12494551),
the Strategic Priority Research Program of the Chinese Academy of Sciences (XDB0640000 and XDB0640200),
and the CAS Project for Young Scientists in Basic Research under Grant YSBR-034.

The authors used ChatGPT to assist with computational experiments, checking mathematical arguments, and improving the exposition of the manuscript. The authors assume responsibility for all content.

\clearpage
\appendix

\section{The affine morphology family by family}\label{sec:canonical}

To prove Theorem~\ref{thm:sufficiency}, we recover the affine morphology from the enriched joint signature record in each of the $35$ projective families of Table~\ref{tab:routes}.
For the smooth quartics, the two counts $\Nb$ and $\#D$ suffice.
For a singular curve, Lemma~\ref{lem:transfer} allows us to fix a canonical model and vary the plane at infinity~$H$.

The main issue is where $H$ meets the real curve.
For instance, two points at infinity on a figure eight can lie on the same lobe or on different lobes.
To distinguish the two possibilities, we count the points over $H$ on each arc of the normalization (Section~\ref{subsec:topology}).
Sections~\ref{subsec:conventions} and~\ref{subsec:tests} give the notation and the tests on the restricted pencil.
Proposition~\ref{prop:easy} covers the families in which the distribution of the cuts is forced or immaterial.
For the remaining families, Sections~\ref{subsec:node}--\ref{subsec:lines} locate the cuts arc by arc, and Proposition~\ref{prop:cut-determinacy} completes the proof.

\subsection{Recovering the affine curve from the normalization}\label{subsec:topology}

The normalization $\nu\colon\widetilde\X\to\X_{\mathrm{red}}$ separates the local analytic branches at each singularity~\cite[Ch.~7]{Ful69}, \cite[Sec.~I.6]{Har77}.
The smooth projective curve $\widetilde\X$ is the disjoint union of the normalizations of the irreducible components.
The map $\nu$ is finite and is an isomorphism over the smooth locus.
Over a singular point, each local analytic branch contributes one preimage.

Complex conjugation lifts to $\widetilde\X$.
A preimage is real if and only if the corresponding branch is real.
A crunode has two real preimages and a cusp has one.
An acnode has none, since conjugation exchanges the two branches.
The real locus $\widetilde X=\widetilde\X(\RR)$ is a disjoint union of finitely many circles~\cite{GH81}, possibly empty.

\begin{proposition}[Reconstruction of the real affine curve]\label{prop:affine-graph}
Assume~\hyp\ and let $H$ be a real plane.
Put $D=X\cap H$ and $\Xa=X\setminus D$.
The following operations on $\widetilde X$ give a space homeomorphic to $\Xa$.
\begin{enumerate}[(1)]
\item Discard the circles belonging to components contained in~$H$.
\item On each remaining circle, delete every point over $D$.
\item At each finite real singular point of $\X_{\mathrm{red}}$, identify all real preimages of that point.
\item Adjoin the isolated real points of $X$ outside~$H$.
\end{enumerate}
Each deletion in step~(2) leaves two \emph{open ends}, one on each side of the deleted point.
A connected component of $\Xa$ is unbounded if and only if it has an open end.
\end{proposition}

\begin{proof}
First consider the projective curve.
The image $\nu(\widetilde X)$ consists of the nonisolated points of~$X$.
Indeed, each real smooth point has a unique preimage, fixed by conjugation.
Since $\X_{\mathrm{red}}$ has only finitely many singularities, every nonisolated point is a limit of such smooth points and belongs to the compact image $\nu(\widetilde X)$.
Conversely, a real preimage lies on a circle.
No neighborhood of the preimage can map to a single point, since every fiber is finite.

Identifying the real preimages of each singular point and adjoining the finitely many isolated points gives a compact space mapping continuously and bijectively to the Hausdorff space~$X$.
The map is therefore a homeomorphism.
Removing $D$ removes entire fibers, so only the identifications over finite singularities remain.
On a component contained in $H$ the entire normalization is removed.
On any other component only finitely many points are removed, since a plane meets a curve in finitely many points unless it contains the curve.

At an open end the connected component has a limit point on $H$ and is therefore unbounded.
A component without open ends is an isolated point or the image of finitely many compact arcs and circles, hence compact.
\end{proof}

On a surviving circle, call the points over $D$ \emph{cuts} and the points over finite real singularities \emph{marks}.
Each distinct preimage counts as one cut, regardless of the order of contact with $H$.
Consecutive marks delimit a closed \emph{arc}.
A circle with one mark has a single arc whose endpoints coincide.

\begin{lemma}[Arc rule]\label{lem:arc-rule}
Consider an arc with endpoints $p,p'$ and $k$ interior cuts.
If $k=0$, the arc gives an edge between the marks, or a loop if $p=p'$.
If $k>0$, the arc gives a ray at each endpoint and $k-1$ disjoint open intervals.
An unmarked circle with $k$ cuts remains a circle if $k=0$ and gives $k$ open intervals if $k>0$.
\end{lemma}
\begin{proof}
Parametrize the arc by $[0,1]$, allowing $0$ and $1$ to represent the same mark.
Deleting $k>0$ points leaves two half-open intervals at the ends and $k-1$ open intervals between successive cuts.
On an unmarked circle, the $k$ cuts delimit $k$ open intervals.
Only marks are identified in Proposition~\ref{prop:affine-graph}, so every open interval between cuts is a separate connected component.
\end{proof}

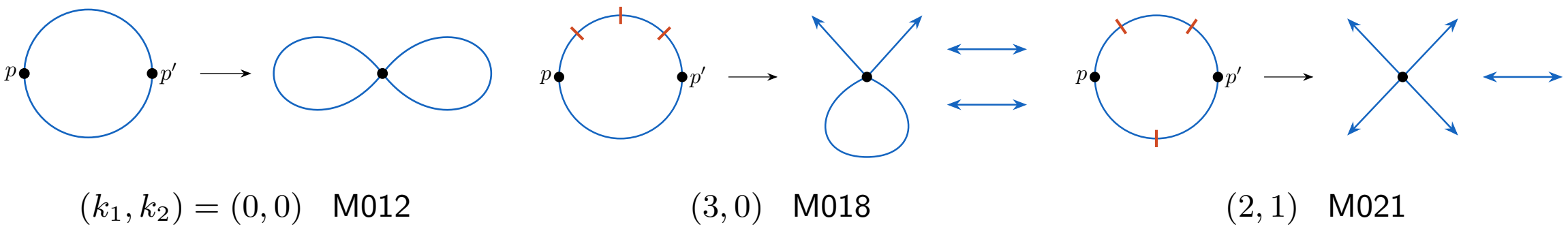
\begin{figure}[htp]
\centering
\tikzset{cutmark/.style={line width=1.3pt,cB},>=Stealth,line cap=round}
\newcommand{\cutat}[1]{\draw[cutmark] ({1.14*cos(#1)},{1.14*sin(#1)})--({0.86*cos(#1)},{0.86*sin(#1)});}
\newcommand{\normcircle}{\draw[thick,cA] (0,0) circle (1);\fill (-1,0) circle (2.4pt) node[left] {$p$};\fill (1,0) circle (2.4pt) node[right] {$p'$};}
\begin{tabular}{@{}c@{\hspace{4mm}}c@{\hspace{4mm}}c@{}}
\resizebox{0.30\linewidth}{!}{\begin{tikzpicture}
 \normcircle
 \draw[->] (1.75,0)--(2.55,0);
 \begin{scope}[xshift=4.6cm]
  \draw[thick,cA] (0,0) .. controls (0.7,0.9) and (1.7,0.6) .. (1.7,0) .. controls (1.7,-0.6) and (0.7,-0.9) .. (0,0)
         .. controls (-0.7,0.9) and (-1.7,0.6) .. (-1.7,0) .. controls (-1.7,-0.6) and (-0.7,-0.9) .. (0,0);
  \fill (0,0) circle (2.4pt);
 \end{scope}
 \path (0,-1.45) -- (0,1.45);
\end{tikzpicture}}&
\resizebox{0.30\linewidth}{!}{\begin{tikzpicture}
 \normcircle
 \cutat{135}\cutat{90}\cutat{45}
 \draw[->] (1.75,0)--(2.55,0);
 \begin{scope}[xshift=4.0cm]
  \draw[thick,cA] (0,0) .. controls (0.9,-0.4) and (0.9,-1.3) .. (0,-1.3) .. controls (-0.9,-1.3) and (-0.9,-0.4) .. (0,0);
  \draw[thick,cA,->] (0,0)--(-0.9,1.0); \draw[thick,cA,->] (0,0)--(0.9,1.0);
  \fill (0,0) circle (2.4pt);
  \draw[thick,cA,<->] (1.3,0.45)--(2.6,0.45); \draw[thick,cA,<->] (1.3,-0.45)--(2.6,-0.45);
 \end{scope}
 \path (0,-1.45) -- (0,1.45);
\end{tikzpicture}}&
\resizebox{0.30\linewidth}{!}{\begin{tikzpicture}
 \normcircle
 \cutat{125}\cutat{55}\cutat{270}
 \draw[->] (1.75,0)--(2.55,0);
 \begin{scope}[xshift=4.0cm]
  \draw[thick,cA,->] (0,0)--(-0.9,0.95); \draw[thick,cA,->] (0,0)--(0.9,0.95);
  \draw[thick,cA,->] (0,0)--(-0.9,-0.95); \draw[thick,cA,->] (0,0)--(0.9,-0.95);
  \fill (0,0) circle (2.4pt);
  \draw[thick,cA,<->] (1.3,0)--(2.6,0);
 \end{scope}
 \path (0,-1.45) -- (0,1.45);
\end{tikzpicture}}\\[2pt]
\small $(k_1,k_2)=(0,0)$ \enspace \M{M012} & \small $(3,0)$ \enspace \M{M018} & \small $(2,1)$ \enspace \M{M021}
\end{tabular}
\caption{The arc rule at a crunode. Remove $k_1$ cuts from the upper arc and $k_2$ from the lower arc (red marks), then identify $p$ and $p'$. Three cuts give three connected components in \M{M018} and two in \M{M021}.}
\label{fig:cutglue}
\end{figure}

{\interlinepenalty=10000
Each piece inherits the component label of its circle.
At a finite singularity, the two sides of each mark give the two incident arcs of one real analytic branch.
The point label must also include any component passing through the singularity without a real branch there, as in Example~\ref{ex:reading-morphology}.
Figure~\ref{fig:cutglue} shows the effect of distributing three cuts differently between the two arcs of a nodal quartic.\par}

\suppressfloats[t]

\subsection{Notation for the canonical models}\label{subsec:conventions}
Write $[x:y:z:w]$ for the coordinates of a canonical model and let
\[
 H=\PP(V),\qquad V=\ker h^{\mathsf T},\qquad h=(a,b,c,d)^{\mathsf T}\ne0.
\]
We use the same letter $h$ for the linear form $ax+by+cz+dw$.
A component $C$ \emph{survives} if $C\not\subset H$.
If $\nu_C\colon\PP^1\to C$ is the normalization map, we call $h\circ\nu_C$ the \emph{cut form} of $C$.
The form vanishes identically if and only if $C\subset H$.
On a surviving component parametrized over $\RR$, the distinct real projective zeros of the cut form are the cuts.

Use the symmetric matrix $A_i$ of $Q_i$, with each mixed coefficient split equally between the two off-diagonal entries.
Write $B_i=Q_i|_V$ and $\rho_i=\rank B_i$, identifying a quadratic form with its symmetric matrix in a chosen basis.
We use the parameter $t=\lambda/\mu$ and write
\[
 M(t)=tA_1+A_2,\qquad R(t)=tB_1+B_2.
\]
The parameters $0$ and $\infty$ correspond to $Q_2$ and $Q_1$, respectively.
Thus $\rho_2$ and $\rho_1$ are the ranks of the restricted pencil at $[0:1]$ and $[1:0]$.

To compute the restricted characteristic polynomial without choosing a basis of $V$, we use
\[
 G(\lambda,\mu)=h^{\mathsf T}\adj(M(\lambda,\mu))h,\qquad G(t)=G(t,1),
\]
where $\adj$ denotes the adjugate.
By Lemma~\ref{lem:adjugate}, this convention changes $\det R$ only by a positive constant.
For $G\not\equiv0$, $\ord_0G$ is the order of vanishing of $G(t)$ at zero and $\ord_\infty G=3-\deg_tG$.
Write $Z_\RR(G)$ for the set of distinct finite real roots of $G(t)$ and $Z_\RR^-(G),Z_\RR^+(G)$ for the subsets of negative and positive roots.
We checked the determinant formulas for the canonical models by symbolic expansion over~$\QQ$.

The \emph{radical} of a quadratic form with matrix $T$ is $\ker T$, and $\PP(\ker T)$ is the singular locus of the quadric.
Suppose $\rank A_i=3$ and $\ker A_i\subset V$.
Then $B_i$ induces a binary form on $V/\ker A_i$.
The form is nonzero because a rank-three quadric cannot contain a plane.
Let $\eta(B_i)$ count its distinct real projective zeros.
Lemma~\ref{lem:binary} expresses $\eta(B_i)$ in terms of the restricted signature.
\[
 \eta(B_i)=
 \begin{cases}
  0 & \text{if $B_i$ is semidefinite of rank two},\\
  1 & \text{if $B_i$ has rank one},\\
  2 & \text{if $B_i$ is indefinite}.
 \end{cases}
\]

\subsection{Tests on the restricted pencil}\label{subsec:tests}
Several canonical models have a singular point at the vertex of a rank-three quadric.
The first test decides whether such a point lies at infinity.

\begin{lemma}[Restriction and the vertex of a cone]\label{lem:adjugate}
Let the columns of $L$ form a basis of $V=\ker h^{\mathsf T}$.
For every symmetric $4\times4$ matrix $M$,
\[
 \det(L^{\mathsf T}ML)=c_L\,h^{\mathsf T}\adj(M)h
\]
with $c_L>0$ independent of $M$.
If $\rank M=3$ and $\ker M=\RR p$, the restriction is singular if and only if $[p]\in H$.
\end{lemma}
\begin{proof}
Complete an orthonormal basis of $V$ by the unit vector $h/\|h\|$.
In this basis the determinant of the restriction is the last diagonal cofactor, equal to $h^{\mathsf T}\adj(M)h/\|h\|^2$.
Changing the basis of $V$ by a matrix $T$ multiplies the determinant by $(\det T)^2$.
For $\rank M=3$, we have $\adj(M)=\kappa pp^{\mathsf T}$ for some $\kappa\ne0$.
The restriction is therefore singular if and only if $h^{\mathsf T}p=0$.
\end{proof}

For configurations of conics and lines, we often need to decide whether $B_2$ vanishes on the radical of a rank-two form $B_1$.
In two families the sign of $B_2$ on this radical also matters.

\begin{lemma}[Binary forms and the radical sign]\label{lem:binary}
A nonzero real binary quadratic form has zero, one or two distinct real projective zeros according as the form is definite, has rank one, or is indefinite.

Let $B_1,B_2$ be real ternary quadratic forms with $\ker B_1=\RR\xi$ for some $\xi\ne0$.
The coefficient of $u$ in $\det(B_1+uB_2)$ vanishes if and only if $B_2(\xi)=0$.
If $B_2(\xi)\ne0$, the eigenvalue tending to zero has the sign of $B_2(\xi)$ for all sufficiently small $u>0$.
\end{lemma}
\begin{proof}
Diagonalization gives the three possibilities for a binary form.
For the ternary forms, normalize $\xi$ to have unit length and choose an orthonormal eigenbasis of $B_1$ with last vector $\xi$.
Writing $B_1=\diag(r,s,0)$ with $rs\ne0$, expansion of the determinant gives
\[
 \det(B_1+uB_2)=rs\,B_2(\xi)u+O(u^2).
\]
The product of the two eigenvalues tending to $r$ and $s$ tends to $rs$.
Dividing the determinant by this product gives the sign of the remaining eigenvalue.
\end{proof}

For $B_1$ indefinite of rank two, set $\tau=\sgn B_2(\xi)$, where $\xi$ spans $\ker B_1$.
Since $G(1,u)$ is proportional to $\det(B_1+uB_2)$, Lemma~\ref{lem:binary} gives
\[
 \tau=0\quad\Longleftrightarrow\quad
 G\equiv0\ \text{ or }\ (G\not\equiv0\ \text{ and }\ \ord_\infty G\ge2).
\]
If $\tau\ne0$, approach $Q_1$ along the semicircle containing $Q_2$.
The two nonzero eigenvalues of $B_1$ have opposite signs.
Hence the positive index of $B_1+uB_2$ for small $u>0$ is $2$ if $\tau=1$ and $1$ if $\tau=-1$.
The same test works at $-Q_1$ on this semicircle, with $-B_1$ in place of $B_1$.

Replacing $Q_2$ by $-Q_2$ exchanges the semicircles and reverses $\tau$.
In families~13 and~23 the signatures of $M$ distinguish the two semicircles (Section~\ref{subsec:conics}).
In family~18 the substitution $(x,y,z,w)\mapsto(y,x,w,z)$ preserves $Q_1=xy$, negates $Q_2=x^2-y^2+z^2-w^2$ and exchanges the planes $w=0$ and $z=0$.
The planes have equal records and opposite radical signs.
In that family we only need to know whether $\tau$ vanishes.

\begin{lemma}[A nonsingular conic in $H$]\label{lem:conic-in-H}
Suppose $\X$ is a curve.
The plane $H$ contains a nonsingular conic of $\X$ defined over $\RR$ if and only if $B_1$ and $B_2$ span a one-dimensional space generated by a nonsingular ternary form.
The conic has real points if and only if the generator is indefinite.
\end{lemma}
\begin{proof}
Every quadratic form on $H$ vanishing on a nonsingular conic is a multiple of the equation of the conic.
At least one restriction is nonzero, since otherwise $H\subset\X$.
Conversely, if $B_1,B_2$ span the stated space, the common zero set in $H$ is the conic defined by the generator.
The last assertion follows by diagonalization.
\end{proof}

Thus we test whether $R$ has rank zero at one parameter and rank three at another.
If so, $(K_{\mathrm{real}},K_{\mathrm{imag}})$ is $(1,0)$ for an indefinite generator and $(0,1)$ for a definite generator.
Otherwise both indicators vanish.

\subsection{Irreducible quartics}\label{subsec:irreducible}
An irreducible quartic intersection of two quadrics cannot lie in a plane, since each quadric would then contain the plane.
Hence $D$ is finite, and formulas~\eqref{eq:bounded} and~\eqref{eq:section} give $\Nb$ and $\#D$.
For a smooth quartic these two counts suffice.
For a singular quartic we must also locate the singular point relative to $H$.

\emph{Smooth quartics (families 1--4).}
When $F$ has four distinct roots, $\X$ is smooth of genus one and $X$ consists of at most two circles.
Each uncut circle remains compact, and a circle with $j>0$ cuts gives $j$ open intervals.
Thus $\Xa$ consists of $\Nb$ circles and $\#D$ open intervals, all on the same component with $(d,m,g)=(4,1,1)$.
Table~\ref{tab:routes} lists the possible pairs $(\Nb,\#D)$ in each family.

\emph{Singular quartics (families 5--9).}
Each quartic has a unique singular point $p$. The component data $(d,m,g)=(4,1,0)$ are unchanged when $p\in H$.
At the unique multiple root of $F$, the corresponding member of $M$ has rank three and projective kernel $p$.
Set $\delta=1$ if $p\in H$ and $\delta=0$ otherwise.
By Lemma~\ref{lem:adjugate}, $\delta=1$ if and only if $G$ vanishes at the multiple root of $F$.
In this case $1\le\#D\le3$, since the plane section has degree four and multiplicity at least two at $p$.

\emph{Families 6 and 7 (acnode).}
The two branches at $p$ are conjugate, so $p$ has no real preimage on the normalization.
The isolated point $p$ remains in $\Xa$ if and only if $\delta=0$.
In family~7 there are no other real points.
In family~6 the circle $X\setminus\{p\}$ has $\#D-\delta$ cuts.
Lemma~\ref{lem:arc-rule} gives the corresponding circle or open intervals.

\emph{Families 5 and 8 (crunode).}
The node $p$ has two real preimages on the normalization circle.
If $p\in H$, both preimages are cuts, so deleting the $\#D+1$ cuts leaves $\#D+1$ open intervals.
If $p\notin H$, the two preimages divide the circle into two arcs, one for each lobe.
In family~5 the distribution of the cuts between these arcs matters, as we show in Section~\ref{subsec:node}.

In family~8 each arc must contain a cut when $p\notin H$.
Indeed, the model $Q_1=2xy+z^2-w^2$, $Q_2=y^2+2zw$ has $F=\lambda^2(\lambda^2+\mu^2)$ and normalization
\[
 \nu([u:v])=[v^4-4u^4:\ 8u^2v^2:\ -8u^3v:\ 4uv^3].
\]
The endpoints $[0:1]$ and $[1:0]$ both map to $p=[1:0:0:0]$.
The cut form $h\circ\nu$ has even degree, so its sign is well defined on $\PP^1(\RR)$.
The values at $(0,1)$ and $(1,0)$ are $a$ and $-4a$, of opposite signs since $p\notin H$.
Thus the cut form has at least one zero in the interior of each arc.
By Lemma~\ref{lem:arc-rule}, an arc with $k>0$ cuts contributes two rays at the node and $k-1$ open intervals.
The result is a cross and $\#D-2$ open intervals.
Since all four rays have the same component label, any two branch pairings are equivalent by a permutation of the rays (Definition~\ref{def:morphology}\ref{morph:M3}).

\emph{Family 9 (cusp).}
The model $Q_1=xw-y^2$, $Q_2=yw-z^2$ has normalization $[u^4:u^2v^2:uv^3:v^4]$.
Only $[1:0]$ maps to the cusp $p=[1:0:0:0]$, so the number of cuts is $\#D$ whether or not $p\in H$.
If $\delta=0$, the cusp lies on the uncut circle when $\#D=0$ and on one of the $\#D$ open intervals otherwise.
If $\delta=1$, all $\#D$ open intervals are smooth.

\subsection{Families determined by counts and incidence tests}\label{subsec:easy}
\begin{proposition}\label{prop:easy}
In families $1$--$4$, $6$--$9$, $11$, $14$--$17$, $19$, $20$, $22$, $24$, $25$, $27$, $29$--$31$, $33$ and $34$, the enriched joint signature record determines the affine morphology.
\end{proposition}

\begin{proof}
Section~\ref{subsec:irreducible} settles the irreducible quartics in the statement.
In the remaining families, at most one real branch passes through each real singular point.
We use the models in Table~\ref{tab:routes} to identify the components in $H$, locate the finite real singular points and count the cuts on each surviving real component.
Every surviving real line has one cut.
A real plane containing a nonreal component also contains its conjugate.

\emph{Family 11 (a space cubic and a line).}
The cubic and the line meet at two nonreal conjugate points.
Each component meets $H$ in at least one real point by odd degree, so $\#D\ge2$ whenever $D$ is finite.
If $G\equiv0$, Lemma~\ref{lem:singular-ternary} therefore forces $D$ to be infinite.
Then $H$ contains the line, since the cubic is not planar.
Conversely, if $H$ contains the line, every restricted conic contains the line, so $G\equiv0$.
In this case the two conjugate points account for two of the three intersections of $H$ with the cubic, leaving one real cut.
Otherwise the cubic has $\#D-1$ cuts.

\emph{Family 14 (two real conics).}
The conics meet at two nonreal conjugate points.
If $K_{\mathrm{real}}=1$, then $H$ contains one conic by Lemma~\ref{lem:conic-in-H}.
The other meets $H$ only at the two common points and hence gives an ellipse.
If both conics survive, the cut counts $j_1,j_2\in\{0,1,2\}$ sum to $\#D$.
Exactly $\Nb$ of the counts are zero, so the pair $(\Nb,\#D)$ determines $\{j_1,j_2\}$ up to interchange.

\emph{Families 15, 16 and 22 (two conics with finite real locus).}
In families~15 and~22 the conics lie in the conjugate planes $x=\pm iy$.
No real plane contains either conic.
Every real point is isolated, so $\Nb$ counts the finite real singular points.
Family~15 has two acnodes.
Family~22 has one isolated tacnode $A_3^*$, with local equation $y^2+z^4=0$ obtained by eliminating $x$ in the chart $w=1$.

In family~16 the real locus is empty in both models.
The signature of the rank-two member of $M$ tells us how conjugation acts on the conics.
If the member is indefinite, the two planes are real and each contains an imaginary conic.
Then $K_{\mathrm{imag}}=1$ if and only if $H$ contains one of the conics.
If the member is semidefinite, conjugation exchanges the two planes and hence the two conics, both of which survive.

\emph{Family 17 (a real conic and an imaginary conic).}
If $K_{\mathrm{real}}=1$, only the imaginary conic survives.
If $K_{\mathrm{imag}}=1$, the real conic meets $H$ only at the two nonreal common points and gives an ellipse.
If both conics survive, all real cuts lie on the real conic.
The pairs $(\Nb,\#D)=(1,0),(0,1),(0,2)$ give an ellipse, a parabola and a hyperbola, respectively.

\emph{Families 19 and 20 (a double conic).}
The rank-one form $Q_1=x^2$ restricts to zero if and only if $H$ contains the conic.
Thus $\rho_1=0$ removes the entire curve.
For $\rho_1=1$ the conic retains multiplicity two.
In family~19 the pair $(\Nb,\#D)$ distinguishes an ellipse, a parabola and a hyperbola as in family~17.
In family~20 the conic has no real points.

\emph{Families 24 and 25 (a conic and two conjugate lines meeting off the conic).}
The conic lies in $x=0$ and the lines span $y=0$.
The lines meet at the acnode $p=[1:0:0:0]$.
Since $Q_1=xy$, the condition $\rho_1=0$ means that $H$ is one of these two planes.
For $H=\{x=0\}$, we have $\rho_2=3$. Both lines survive and $p$ is finite.
For $H=\{y=0\}$, we have $\rho_2=2$, and the conic survives as an ellipse in family~24 or an imaginary conic in family~25.

If $\rho_1>0$, all components survive.
Since $p$ is the vertex of $Q_2$, Lemma~\ref{lem:adjugate} gives $\delta=1$ if and only if $G(0)=0$.
In family~24 the conic has $\#D-\delta$ cuts, and in family~25 the acnode is the only real projective point.

\emph{Family 27 (a real conic and two conjugate lines meeting on the conic).}
In the model $Q_1=yz$, $Q_2=y^2+xz+w^2$, the conic lies in $y=0$ and the lines span $z=0$.
In the chart $x=1$, substituting $z=-y^2-w^2$ gives $y(y^2+w^2)=0$.
Thus $P=[1:0:0:0]$ is a triple point $D_4'$ with just one real branch, on the conic.
The restricted cubic is
\[
 4G(t)=-(at-b)^2-4ac-d^2 .
\]
If $a\ne0$, then $\ord_\infty G=1$, and the conic has a mark at $P$ and $\#D$ cuts.
If $a=0$, then $P\in H$ and $4G(t)=-b^2-d^2$.
Hence $G\equiv0$ if and only if $H=\{z=0\}$. This plane contains both lines and leaves a parabola.
If $a=0$ and $G\not\equiv0$, then $\ord_\infty G=3$ and the rank $\rho_1$ distinguishes the remaining three cases.
For $\rho_1=0$ the plane $H=\{y=0\}$ contains the conic.
For $\rho_1=1$ we have $d=0$ and $bc\ne0$, so $H$ cuts the conic only at $P$.
For $\rho_1=2$ we have $d\ne0$, so $cz+dw=0$ cuts the conic $xz+w^2=0$ in two distinct real points.
The last two cases give a parabola and a hyperbola, respectively.

\emph{Families 29--31, 33 and 34 (lines).}
In family~29 each line is skew to its conjugate, so no real plane contains a line.
All four lines survive and the real locus is empty.

In family~30 the model $Q_1=xy$, $Q_2=z^2+w^2$ gives two conjugate pairs with acnodes at $e_x=[1:0:0:0]$ and $e_y=[0:1:0:0]$.
The restricted cubic is
\[
  4G(t)=-t\bigl(4ab+(c^2+d^2)t\bigr).
\]
Thus $G\equiv0$ if and only if $H$ is $x=0$ or $y=0$, leaving one conjugate pair with its acnode.
For $G\not\equiv0$ all four lines survive.
Both acnodes are finite when $\ord_0G=1$ since $ab\ne0$.
When $\ord_0G=2$, at least one acnode lies in $H$.
Both lie in $H$ if and only if $a=b=0$, equivalently $\rho_2=1$ since $Q_2=z^2+w^2$.

In family~31 the two nonreal lines are skew to each other, as are the two real lines.
Every real plane meets the two real lines in distinct points or contains one of the lines.
The same argument as in family~11 gives $G\equiv0$ if and only if $H$ contains one real line.

In family~33 the conjugate double lines $\{z=0,\ x=\pm iy\}$ meet at $P=[0:0:0:1]$, an acnode of the reduced curve.
Since $4G(t)=4d^2t-(a^2+b^2+4cd)$, the condition $G\equiv0$ means $H=\{z=0\}$, removing both lines.
Otherwise $P$ is finite if and only if $d\ne0$, equivalently $\ord_\infty G=2$.

In family~34 the two conjugate lines $\{y=\pm iw,\ x=\mp iz\}$ are skew, so both survive.
The only real points lie on the double line $L_0=\{y=w=0\}$.
Since $4G(t)=t^2\bigl((ad+bc)t-(a^2+c^2)\bigr)$, we have $G\equiv0$ if and only if $a=c=0$, or equivalently $L_0\subset H$.
\end{proof}

\subsection{The figure-eight quartic}\label{subsec:node}
In family~$5$, the two lobes of the quartic meet at a crunode $p$.
When $p$ is finite, the total number of cuts need not determine the affine curve.
We show how the joint signature record determines the number of cuts on each lobe, up to interchanging the lobes.

\paragraph{The model and its normalization.}
Place the double root of $F$ at $0$ and the two simple real roots at $\pm1$.
Theorem~\ref{thm:canonical-form} gives the generators
\[
 2\epsilon xy+\epsilon_3z^2+\epsilon_4w^2,\qquad
 \epsilon y^2-\epsilon_3z^2+\epsilon_4w^2.
\]
At $[1:0:0:0]$ the tangent cone $-\epsilon_3z^2+\epsilon_4w^2=0$ has two real lines, so $\epsilon_3=\epsilon_4$.
Negating both generators if necessary gives $\epsilon_3=\epsilon_4=1$.
If $\epsilon=-1$, replace $x$ by $-x$, interchange $z$ and $w$, and negate the second generator to obtain $\epsilon=1$.
Thus the two signature sequences in~\cite[Section~4.3]{TWMW09} represent the same family up to a change of generators.
By Lemma~\ref{lem:transfer} we may work with the model of Table~\ref{tab:routes},
\begin{equation}\label{eq:node-model}
 Q_1=xz-y^2,\qquad Q_2=w(x-z)+x^2+z^2,\qquad F(\lambda,\mu)=\tfrac14\lambda\mu^2(\lambda+2\mu).
\end{equation}
In this model the simple roots are $-2$ and $0$, and the double root is $\infty$.
The node $p=[0:0:0:1]$ is the vertex of the cone $Q_1=0$.
Parametrizing the rulings by $[x:y:z]=[u^2:uv:v^2]$ and solving $Q_2=0$ gives the normalization
\begin{equation}\label{eq:node-nu}
 \nu([u:v])=\big[u^2(u^2-v^2):uv(u^2-v^2):v^2(u^2-v^2):-(u^4+v^4)\big].
\end{equation}
In the coordinate $s=u/v$, the two preimages $s=\pm1$ of $p$ divide the normalization circle into $I=(-1,1)$ and $J=\PP^1(\RR)\setminus[-1,1]$.
Each arc maps to a lobe with the node removed, and $s=\infty$ belongs to $J$.
Both lobes lie in the chart $w\ne0$ and hence are contractible in $\PP^3(\RR)$.

If $G$ vanishes at $t=\infty$, then $p\in H$ and $\Xa$ consists of $\#D+1$ open intervals (Section~\ref{subsec:irreducible}).

\paragraph{The restricted cubic for a finite node.}
Suppose henceforth that $p\notin H$.
Write $x_\pm=x\pm z$ and scale the equation $h=0$ of $H$ so that
\[
 h=w+\ell(x,y,z),\qquad \ell(x,y,z)=\alpha x_++\beta x_-+\gamma y.
\]
Substitution of $w=-\ell(x,y,z)$ into~\eqref{eq:node-model} gives the restricted pencil in coordinates $(x_+,x_-,y)$,
\[
 R(t)=tB_1+B_2=
 \begin{pmatrix}(t+2)/4&-\alpha/2&0\\-\alpha/2&(2-t)/4-\beta&-\gamma/2\\0&-\gamma/2&-t\end{pmatrix}.
\]
The monic restricted characteristic polynomial is
\begin{equation}\label{eq:node-cubic}
 G(t)=16\det R(t)=t^3+4\beta t^2+(4\alpha^2+8\beta-4-\gamma^2)t-2\gamma^2.
\end{equation}
In particular, $G(0)=-2\gamma^2$ and $G(-2)=-8\alpha^2$.
Conversely, any monic real cubic with $G(0)\le0$ and $G(-2)\le0$ arises from such a plane.
Take $4\beta$ to be the coefficient of $t^2$ and set
\[
 \alpha=\sqrt{-G(-2)/8},\qquad \gamma=\sqrt{-G(0)/2}.
\]
The resulting monic cubic agrees with $G$ in the quadratic coefficient and at two distinct arguments, hence equals $G$.
This choice gives a plane varying continuously with $G$.
The coordinate changes $x_+\mapsto-x_+$ and $y\mapsto-y$ preserve both quadrics and realize the other sign choices.
On the normalization the two changes act by $s\mapsto-1/s$ and $s\mapsto-s$, respectively.
Only the first interchanges $I$ and $J$.

To specify a \emph{cell} of admissible cubics, fix the number of nonreal roots and list the distinct real roots in increasing order.
For each real root prescribe its multiplicity and its location in one of the five sets
\[
 (-\infty,-2),\quad \{-2\},\quad (-2,0),\quad \{0\},\quad (0,\infty).
\]
The signatures of $M$ distinguish the two simple roots of $F$ in the record.
Choose the semicircle bounded by the two copies of the double root and containing the arc of signature $(3,1,0)$.
In~\eqref{eq:node-model} this is the semicircle $\mu>0$, with signature $(3,1,0)$ on $-2<t<0$.
Starting at the endpoint of signature $(1,2,1)$, we traverse the semicircle in decreasing order of $t$, meeting $0$ before $-2$.
Thus the order, coincidences and multiplicities of the marks identify the cell.

\paragraph{From the cubic to the cuts.}
The cuts are the real zeros of the binary quartic $h\circ\nu$, given in the chart $s=u/v$ by
\begin{equation}\label{eq:node-cut}
 P(s)=(h\circ\nu)(s,1)=(\alpha+\beta-1)s^4+\gamma s^3-2\beta s^2-\gamma s+\beta-\alpha-1.
\end{equation}
Since $P(\pm1)=-2$, no cut can pass through an endpoint of either arc.
To rule out collisions of cuts within a cell, we relate the root multiplicities of the quartic to those of $G$.
Each ruling of $Q_1=0$ meets $H$ at a single point
\[
 \pi([u:v])=[u^2:uv:v^2:-\ell(u^2,uv,v^2)].
\]
The map $\pi$ parametrizes the nonsingular conic $V(B_1)$ in $H$, and substitution gives $B_2\circ\pi=-h\circ\nu$.

\begin{lemma}[Root multiplicities on a conic]\label{lem:dictionary}
Let $B_1,B_2$ be complex ternary quadratic forms with $V(B_1)$ nonsingular and $V(B_1,B_2)$ finite.
Let $\varphi$ be the pullback of $B_2$ under a parametrization $\PP^1\cong V(B_1)$.
For $G=\det(\lambda B_1+\mu B_2)$, the table gives the multiplicities of the complex projective roots of $\varphi$.
\[
\begin{array}{c|c|c}
\text{multiplicities for }G & \text{corank at the repeated root} & \text{multiplicities for }\varphi\\ \hline
1+1+1 & - & 1+1+1+1\\
2+1 & 1 & 2+1+1\\
2+1 & 2 & 2+2\\
3 & 1 & 3+1\\
3 & 2 & 4
\end{array}
\]
\end{lemma}
\begin{proof}
A multiple root of $\varphi$ gives a point $[v]\in V(B_1,B_2)$ where the gradients are dependent.
Since $B_1v\ne0$, some member $N=\zeta B_1+B_2$ satisfies $Nv=0$.
If $N$ has corank one, then $\adj(N)=\kappa vv^{\mathsf T}$ and Jacobi's formula gives
\[
 G'(\zeta)=\operatorname{tr}(\adj(N)B_1)=\kappa v^{\mathsf T}B_1v=0.
\]
For higher corank the adjugate vanishes.
Thus a multiple root of $\varphi$ forces a repeated root of $G$, proving the first row.

Conversely, let $\zeta$ be a repeated root of $G$, necessarily finite since $B_1$ is invertible.
For corank one, the same derivative formula with $\kappa\ne0$ puts the kernel point of $N$ on $V(B_1)$.
For corank two, the kernel line meets the conic over $\CC$.
Corank three would make the two forms proportional.
Choose a point of $\PP(\ker N)\cap V(B_1)$ and take coordinates in which the point is $[0:0:1]$ and $B_1=xz-y^2$.
Then $N=ax^2+2bxy+cy^2$.
In these coordinates, parametrizing the conic by $[r^2:rs:s^2]$ gives
\[
 4\det(N+uB_1)=u^2(u-c),\qquad
 \varphi(r,s)=r^2(ar^2+2brs+cs^2).
\]
If $c\ne0$, then $\zeta$ is double and the quadratic factor does not vanish at $r=0$.
The factor has distinct roots for corank one ($ac-b^2\ne0$) and a double root for corank two ($ac-b^2=0$).
If $c=0$, the root $\zeta$ is triple and $\varphi=r^3(ar+2bs)$.
The corank is one for $b\ne0$ and two for $b=0$, giving the last two rows.
\end{proof}

\begin{lemma}[Persistence of cuts]\label{lem:persistence}
Let $f_s$ be a continuous family of nonzero real binary forms of fixed degree over a connected space $S$.
Suppose the complex roots have the same multiplicity partition for every $s\in S$.
Let $E\subset\PP^1(\RR)$ be a finite set on which no $f_s$ vanishes.
The number of distinct real roots of $f_s$ in each component of $\PP^1(\RR)\setminus E$ is constant on $S$.
\end{lemma}
\begin{proof}
Fix $s_0\in S$ and choose disjoint discs in $\PP^1(\CC)$ about the distinct roots of $f_{s_0}$, avoiding $E$.
Take conjugation-invariant discs about real roots and discs disjoint from $\PP^1(\RR)$ about nonreal roots.
By continuity of roots with multiplicity, each disc still contains a root for $s$ near $s_0$.
The total number of distinct roots is fixed, so each disc contains exactly one distinct root.
In a conjugation-invariant disc the unique root must be real.
The counts are therefore locally constant and hence constant on $S$.
\end{proof}

\begin{lemma}\label{lem:node-cells}
Every nonempty cell is connected.
Within a cell, the restricted pencil has constant Segre characteristic and constant signatures at corresponding roots and on corresponding arcs.
\end{lemma}
\begin{proof}
For three real roots counted with multiplicity, the prescribed order and positions give a convex set of distinct root coordinates.
The signs of $G(-2)$ and $G(0)$ are fixed on this set, so the admissibility conditions retain either the entire set or none of it.
For a conjugate pair, write $G(t)=(t-r)(t-z)(t-\bar z)$ with $r\in\RR$ and $\operatorname{Im}z>0$.
Admissibility reduces to $r\ge0$, giving two connected cells according as $r=0$ or $r>0$.

Every simple root has corank one.
At a repeated root $t\notin\{-2,0\}$ the principal minor on rows and columns $1,3$ equals $-t(t+2)/4\ne0$, so the corank is again one.
At a repeated root $0$, we have $\gamma=0$ and the last diagonal block of $R(t)$ is $-t$.
The complementary block must be singular at $0$ because the root is repeated, and has rank one since its first entry is $1/2$.
At a repeated root $-2$, we have $\alpha=0$ and the first diagonal block is $(t+2)/4$.
The complementary block is again singular with a nonzero diagonal entry.
Thus both exceptional positions give corank two.
For a cubic, the multiplicities and coranks determine the block sizes.
Continuity and constant rank at each corresponding root and on each intervening arc now give constant signatures.
\end{proof}

\begin{proposition}\label{prop:node}
Suppose $p\notin H$.
Let $k_I$ and $k_J$ count the cuts on $I$ and $J$, respectively. The joint signature record determines the cell in Table~\ref{tab:node} and hence the pair $(k_I,k_J)$ up to order.
The real affine curve is
\begin{enumerate}[(a)]
\item a compact figure eight if $k_I=k_J=0$,
\item a loop and two rays at the node, together with $k-1$ disjoint open intervals, if $\{k_I,k_J\}=\{0,k\}$ with $k>0$,
\item a cross at the node and $k_I+k_J-2$ disjoint open intervals if $k_I,k_J>0$.
\end{enumerate}
\end{proposition}

\begin{proof}
By Lemmas~\ref{lem:dictionary} and~\ref{lem:node-cells}, the complex root multiplicities of $B_2\circ\pi=-h\circ\nu$ are fixed throughout each cell.
For the continuous choice $\alpha,\gamma\ge0$, Lemma~\ref{lem:persistence} with marked points $\{-1,1\}$ gives constant counts on $I$ and $J$.
Other sign choices can only exchange the counts.

Lemma~\ref{lem:arc-rule} gives (a)--(c) after identifying the endpoints $s=\pm1$.
Each preimage of $p$ joins one end of $I$ to one end of $J$ in a single local branch.
Thus a branch pairs an end of each loop in (a) and an end of the loop with a ray in (b).
In (c) all pairings of the four rays are equivalent under graph automorphisms.
This determines the branch incidences in Definition~\ref{def:morphology}\ref{morph:M3}.

To enumerate the cells with three real roots, write $r_1\le r_2\le r_3$.
Since $G$ is monic, $G(t)\le0$ exactly on $(-\infty,r_1]\cup[r_2,r_3]$.
For $r_1<0$, both $G(-2)$ and $G(0)$ are nonpositive if and only if $r_3\ge0$ and
\[
 r_2\in
 \begin{cases}
 [r_1,-2] & \text{if }r_1<-2,\\
 [-2,0] & \text{if }r_1=-2,\\
 [r_1,0] & \text{if }-2<r_1<0.
 \end{cases}
\]
In each row, $r_2$ can lie at either endpoint or in the interior.
The third root is zero or positive, giving $3\cdot3\cdot2=18$ cells.
For $r_1=0$ and for $r_1>0$, either inequality in $r_1\le r_2\le r_3$ may be an equality, giving four cells in each case.
Including the two cells with a nonreal pair gives $18+4+4+2=28$ cells.

It remains to count cuts for one plane per cell.
Table~\ref{tab:node-witness} gives rational choices of $\alpha,\beta,\gamma$ and the roots of~\eqref{eq:node-cubic}.
Apply Sturm's rule to the square-free part of $P$ in~\eqref{eq:node-cut}.
The count on $(-1,1)$ gives $k_I$.
For $k_J$, add the counts on $(-\infty,-1)$ and $(1,\infty)$ and include one cut at $s=\infty$ if $\deg P<4$.
For instance, in cell~$19$ the witness gives $P=-2$, so the only cut is at infinity.
These counts give Table~\ref{tab:node}.
\end{proof}

Cases (a), (b) and (c) give \M{M012}, \M{M016}--\M{M019} and \M{M020}--\M{M022}, respectively.

\begin{table}[htp]
\centering\footnotesize
\renewcommand{\arraystretch}{1.15}
\setlength{\tabcolsep}{4pt}
\begin{tabular}{@{}rrrrl@{\qquad\qquad}rrrrl@{}}
\toprule
cell & $\alpha$ & $\beta$ & $\gamma$ & roots of $G$ & cell & $\alpha$ & $\beta$ & $\gamma$ & roots of $G$\\
\midrule
1 & $1$ & $2$ & $0$ & $-4,\ -4,\ 0$ & 15 & $3/16$ & $11/16$ & $0$ & $-15/8,\ -7/8,\ 0$\\
2 & $5/16$ & $31/32$ & $15/8$ & $-5/2,\ -5/2,\ 9/8$ & 16 & $3/4$ & $1/8$ & $1/2$ & $-1,\ -1/2,\ 1$\\
3 & $3/4$ & $9/4$ & $0$ & $-13/2,\ -5/2,\ 0$ & 17 & $1/2$ & $3/8$ & $0$ & $-3/2,\ 0,\ 0$\\
4 & $3$ & $2$ & $8$ & $-8,\ -4,\ 4$ & 18 & $3/2$ & $-3/2$ & $0$ & $-1,\ 0,\ 7$\\
5 & $0$ & $2$ & $0$ & $-6,\ -2,\ 0$ & 19 & $1$ & $0$ & $0$ & $0,\ 0,\ 0$\\
6 & $0$ & $3/2$ & $3/2$ & $-9/2,\ -2,\ 1/2$ & 20 & $2$ & $-3/2$ & $0$ & $0,\ 0,\ 6$\\
7 & $0$ & $1$ & $0$ & $-2,\ -2,\ 0$ & 21 & $2$ & $-1$ & $0$ & $0,\ 2,\ 2$\\
8 & $0$ & $1/2$ & $2$ & $-2,\ -2,\ 2$ & 22 & $3$ & $-9/4$ & $0$ & $0,\ 2,\ 7$\\
9 & $0$ & $3/4$ & $0$ & $-2,\ -1,\ 0$ & 23 & $125/64$ & $-27/32$ & $27/32$ & $9/8,\ 9/8,\ 9/8$\\
10 & $0$ & $1/2$ & $1$ & $-2,\ -1,\ 1$ & 24 & $25/16$ & $-17/32$ & $3/8$ & $1/2,\ 1/2,\ 9/8$\\
11 & $0$ & $1/2$ & $0$ & $-2,\ 0,\ 0$ & 25 & $35/16$ & $-33/32$ & $9/8$ & $9/8,\ 3/2,\ 3/2$\\
12 & $0$ & $0$ & $0$ & $-2,\ 0,\ 2$ & 26 & $3$ & $-7/4$ & $2$ & $1,\ 2,\ 4$\\
13 & $1/2$ & $1/2$ & $0$ & $-1,\ -1,\ 0$ & 27 & $1$ & $1$ & $0$ & $0,\ -2\pm 2i$\\
14 & $5/32$ & $19/32$ & $21/16$ & $-7/4,\ -7/4,\ 9/8$ & 28 & $2$ & $-1/2$ & $2$ & $2,\ \pm 2i$\\
\bottomrule
\end{tabular}
\par\smallskip
\caption{Witness planes $w+\alpha x_++\beta x_-+\gamma y=0$ for Table~\ref{tab:node}. Roots of $G$ are listed with multiplicity.}
\label{tab:node-witness}
\end{table}

\FloatBarrier
\subsection{A space cubic and a line}\label{subsec:cubic}
A surviving line $L$ has one cut.
On the space cubic $C$, we count the distinct real zeros of $h\circ\nu_C$ in the parameter $[u:v]$. Write $s=u/v$ for $v\ne0$.
If $C$ and $L$ meet at two finite points, we count the cuts separately on the two arcs of $C$ between the points.

\paragraph{A space cubic and a secant (family 10).}
One model covers both signature sequences listed for family~10 in~\cite[Section~4.3]{TWMW09}.
Send the two double roots of $F$ to $\infty$ and $0$.
Theorem~\ref{thm:canonical-form} gives $\alpha xz+\beta y^2$ and $\gamma yw+\delta z^2$ at these roots, with all four coefficients nonzero.
Rescaling the generators gives $\beta=\delta=-1$, and rescaling $x,w$ gives $\alpha=\gamma=1$.
Thus
\[
 Q_1=xz-y^2,\quad Q_2=yw-z^2,\qquad
 \nu_C([u:v])=[u^3:u^2v:uv^2:v^3],\qquad L=\{y=z=0\}.
\]
The cubic and the line meet transversely at $P_0=[1:0:0:0]$ ($v=0$) and $P_\infty=[0:0:0:1]$ ($u=0$).
The nodes are the vertices of the rank-three quadrics $Q_2$ at $t=0$ and $Q_1$ at $t=\infty$, respectively.
Lemma~\ref{lem:adjugate} gives
\[
 P_0\notin H\iff a\ne0\iff\rho_2=3,\qquad
 P_\infty\notin H\iff d\ne0\iff\rho_1=3.
\]
The characteristic polynomials are
\[
 F(t)=\tfrac1{16}t^2,\qquad 4G(t)=a^2+act+bdt^2+d^2t^3.
\]

\emph{Both nodes finite.}
For $ad\ne0$, the cuts on $C$ are the real roots of $f(s)=as^3+bs^2+cs+d$.
We may assume $d/a>0$ since the substitution $(x,z)\mapsto(-x,-z)$ preserves both quadrics and reverses the signs of $s$ and $x/w$.
The cut on $L$ is then at $x/w=-d/a<0$.
The identity $4G(t)=(a^2/d)f(dt/a)$ gives $\#Z_\RR^-(G)$ cuts on $s<0$ and $\#Z_\RR^+(G)$ on $s>0$.
To distinguish the signs of $t$, consider consecutive zeros of $F$ on $S^1$.
The quadrics $Q_2$ and $Q_1$ both have signature $(1,2,1)$, and their negatives have signature $(2,1,1)$.
Thus $t>0$ on the arcs with equal endpoint signatures and $t<0$ on the other two.
The line contributes an edge between the nodes and a ray at each node.
Both arcs of $C$ have the same endpoints and label, so the unordered pair of cut counts suffices for the affine morphology.

\emph{One finite node.}
Assume $a=0\ne d$, so only $P_\infty$ is finite.
The cut at $P_0$ occurs on both components.
To count the other cuts on $C$, compare the quadratic factor of the cut form with the restriction of $Q_2$ obtained by eliminating $w$.
\[
 h\circ\nu_C=v(bu^2+cuv+dv^2),\qquad B_2=-\frac1d(by^2+cyz+dz^2).
\]
Thus $\eta(B_2)$ counts the real projective zeros of the quadratic factor.
We must exclude $v=0$ from this count if $b=0$, since $P_0$ is already a cut.
As $4G(t)=dt^2(b+dt)$, the condition $b=0$ is equivalent to $\ord_0G=3$.
By the arc rule, the two components form a cross at $P_\infty$ and $C$ contributes
$\eta(B_2)-\one_{\{\ord_0G=3\}}$ additional open intervals.
If $d=0\ne a$, exchanging $x,w$ and $y,z$ interchanges the generators, so we use $B_1$ and $\ord_\infty G$ instead.

\emph{Neither node finite.}
Here $a=d=0$, or equivalently $G\equiv0$.
The plane contains $L$, and the cut form of $C$ is $uv(bu+cv)$.
If $bc\ne0$, the three cuts are distinct and $\rho_1=\rho_2=2$.
Otherwise there are two distinct cuts and $\{\rho_1,\rho_2\}=\{1,2\}$.

\paragraph{A space cubic and a tangent line (family 12).}
Take
\[
 Q_1=yw+z^2,\quad Q_2=xw+yz,\qquad
 \nu_C([u:v])=[u^3:-u^2v:uv^2:v^3],\qquad L=\{z=w=0\}.
\]
The point of tangency $P=[1:0:0:0]$ is the vertex of $Q_1$, so $P$ is finite if and only if $\rho_1=3$.
The characteristic polynomials are
\[
 F(\lambda,\mu)=\tfrac1{16}\mu^4,\qquad 4G(t)=ad+bc-(ac+b^2)t+2abt^2-a^2t^3.
\]
Thus $F$ has a unique root of multiplicity four at $t=\infty$.

\emph{Finite point of tangency.}
If $a\ne0$, the cuts on $C$ are the real roots of $f(s)=as^3-bs^2+cs+d$.
Since $4G(t)=a f(b/a-t)$, there are $\#Z_\RR(G)$ distinct cuts.
Each component contributes two rays at $P$, and $C$ also contributes $\#Z_\RR(G)-1$ open intervals.

\emph{Point of tangency at infinity.}
If $a=0\ne b$, then $\ord_\infty G=2$.
We again compare the cut form with the restriction, now eliminating $y$ from $Q_1$.
\[
 h\circ\nu_C=v(-bu^2+cuv+dv^2),\qquad B_1=-\frac1b(-bz^2+czw+dw^2).
\]
The quadratic factor has $\eta(B_1)$ distinct real zeros, none at $v=0$.
Including the cut at $P$ on each component gives $\eta(B_1)+2$ disjoint open intervals.

If $a=b=0$, or equivalently $G\equiv0$, the plane contains $L$.
The cut form $v^2(cu+dv)$ gives two distinct cuts on $C$ for $c\ne0$ ($\rho_1=2$) and one for $c=0$ ($\rho_1=1$).

\subsection{Two conics or a conic with two lines}\label{subsec:conics}
In each of the five families considered here, a rank-two member splits into two real planes.
For the reduction to canonical form, choose coordinates with $Q_1=xy$. The two plane sections of $Q_2=0$ by $x=0$ and $y=0$ form the curve.
The restriction of $Q_2$ to $\ker A_1=\{x=y=0\}$ determines where the two sections meet.

If the restriction is indefinite, completing squares in $z,w$ and adding a multiple of $xy$ gives
\[
 Q_2=\kappa_1x^2+\kappa_2y^2+z^2-w^2 .
\]
Both plane sections are nonsingular conics if $\kappa_1\kappa_2\ne0$.
Equal signs give family~$13$ and opposite signs give family~$18$.
If just one coefficient vanishes, one section splits into two lines (family~$23$).

If the restriction has rank one, take it to be $z^2$.
Completing the square in $z$ and adjusting the coefficient of $xy$ gives
\[
 Q_2=z^2+w(\alpha x+\beta y)+\kappa_1x^2+\kappa_2y^2 .
\]
Regularity excludes $\alpha=\beta=0$, since the two forms would have a common kernel vector.
If $\alpha\beta\ne0$, replacing $w$ by $w+px+qy$ removes both square terms in $x,y$ up to a multiple of $xy$.
Rescaling gives $Q_2=z^2+w(x+y)$ (family~$21$).
If exactly one of $\alpha,\beta$ vanishes, we may assume $\beta=0$ by interchanging $x,y$.
The same substitution gives $Q_2=z^2+\alpha xw+\kappa y^2$.
Now $F=-\frac14\alpha^2\kappa\mu^4$, so $\kappa\ne0$.
The section in $x=0$ consists of two real lines for $\kappa<0$ (family~$26$) and two conjugate lines for $\kappa>0$ (family~$27$, Section~\ref{subsec:easy}).
Rescaling and permuting the coordinates gives the models in Table~\ref{tab:routes}.

\paragraph{Locating the two common points (families 13, 18 and 23).}
The plane sections meet at $P_\pm=[0:0:\pm1:1]$.
Both points lie in $H$ if and only if $c=d=0$, equivalently $\rho_1<2$.
Otherwise $B_1$ has rank two and radical spanned by $\xi=(0,0,d,-c)$.
Set $\sigma=c^2-d^2$.
Then
\[
 h(P_+)h(P_-)=d^2-c^2=B_2(\xi),\qquad \tau=-\sgn\sigma .
\]
Exactly one node lies in $H$ for $\tau=0$, and both are finite for $\tau\ne0$.
Changing the sign of $z$ exchanges the nodes.

When both nodes are finite, we locate the cuts on the two arcs of each conic between $P_+$ and $P_-$.
Choose a chart containing the entire real conic.
Opposite signs of $h$ at the endpoints force a cut on each arc, hence exactly one on each since the cut form is quadratic.
If the signs agree, all cuts lie on one arc. Indeed, two distinct cuts are simple, so a cut on each arc would force opposite signs.
For a conic in $x=0$, changing the sign of $y$ exchanges the arcs and fixes the section in $y=0$ pointwise.
The analogous statement holds with $x,y$ interchanged.

\paragraph{Two conics with all roots of $F$ real (family 13).}
Take $Q_1=xy$, $Q_2=x^2+y^2+z^2-w^2$ and denote the conics in $x=0$ and $y=0$ by $C_1$ and $C_2$, respectively.
The conics meet transversely at $P_\pm$, and
\[
 F(t)=\tfrac14t^2-1,\qquad G(t)=\tfrac\sigma4t^2+abt-(a^2+b^2+\sigma).
\]
For $-2<t<2$, the signature of $M$ is $(3,1,0)$ on the semicircle containing $Q_2$ and $(1,3,0)$ on the opposite semicircle.
Hence the record determines the sign of $\tau$ by Lemma~\ref{lem:binary}.

Suppose both nodes are finite.
The chart $w=1$ contains both real conics, so $\tau<0$ gives one cut on each arc of each conic.
For $\tau>0$ we need only the two cut counts, up to interchanging $x,y$.
On the circle $y^2+z^2=1$, the equation $by+cz+d=0$ has zero, one or two solutions according as $\Delta_b=b^2+\sigma$ is negative, zero or positive.
The same test for $C_2$ uses $\Delta_a=a^2+\sigma$.
To recover the unordered pair of signs, use
\[
 \disc G=\Delta_a\Delta_b,\qquad G(\pm2)=-(a\mp b)^2 .
\]
Nonreal roots give opposite signs.
Since $\sigma<0$, the parabola opens downwards and neither $-2$ nor $2$ can lie strictly between two real roots.
The midpoint $t_*=-2ab/\sigma$ tells us whether both roots lie in $[-2,2]$ or on the same exterior ray.
Indeed, if both factors of $\disc G$ are nonpositive and at least one is negative, then $|ab|<-\sigma$ and $|t_*|<2$.
If both are nonnegative and at least one is positive, then $|ab|>-\sigma$ and $|t_*|>2$.
Equality holds when both vanish.
\begin{center}\small
\begin{tabular}{@{}lcc@{}}
\toprule
Finite roots of $G$ for $\tau>0$ & Signs of $\Delta_a,\Delta_b$ (up to order) & Cut counts\\
\midrule
Two distinct roots in $[-2,2]$ & $(-,-)$ & $(0,0)$\\
A double root in $(-2,2)$ & $(-,0)$ & $(0,1)$\\
A nonreal conjugate pair & $(-,+)$ & $(0,2)$\\
A double root at $\pm2$ & $(0,0)$ & $(1,1)$\\
A double root outside $[-2,2]$ & $(0,+)$ & $(1,2)$\\
Two distinct roots in one closed exterior ray & $(+,+)$ & $(2,2)$\\
\bottomrule
\end{tabular}
\end{center}
For $\tau>0$ each conic retains at least one edge between the nodes.
By Lemma~\ref{lem:arc-rule}, the first cut replaces the other edge by a ray at each node, and a second cut adds a separate open interval.

If just one node lies in $H$, each conic already has a cut at that node.
A second cut occurs on $C_1$ exactly when $b\ne0$, and on $C_2$ exactly when $a\ne0$, since $\sigma=0$.
Now $G(t)=abt-a^2-b^2$.
The number of conics with a second cut is $2$, $1$ or $0$ according as $\ord_\infty G=2$, $\ord_\infty G=3$ or $G\equiv0$.
Each second cut adds one open interval to the cross at the finite node.

If both nodes lie in $H$, then $h=ax+by$.
For $\rho_1=1$ we have $ab\ne0$ and both conics are hyperbolas.
For $\rho_1=0$ one conic lies in $H$ and the other is a hyperbola.

\paragraph{Two conics with two nonreal roots of $F$ (family 18).}
Take $Q_1=xy$ and $Q_2=x^2-y^2+z^2-w^2$.
With $C_1,C_2$ in the same coordinate planes as before, we obtain
\[
 F(t)=1+\tfrac14t^2,\qquad G(t)=\tfrac\sigma4t^2+abt+a^2-b^2+\sigma,\qquad
 \disc G=(a^2+\sigma)(b^2-\sigma).
\]
Suppose both nodes are finite.
On $C_1$ the chart $z=1$ gives the circle $y^2+w^2=1$.
The values of $h$ at the two nodes are $c\pm d$, with product $\sigma$.
On $C_2$ the chart $w=1$ gives $x^2+z^2=1$ and the values $d\pm c$, with product $-\sigma$.
Thus one conic has a cut on each arc, and all cuts of the other lie on a single arc.

The cut discriminants, up to a positive factor, are $b^2-\sigma$ for $C_1$ and $a^2+\sigma$ for $C_2$.
The factor for the conic cut on both arcs is positive.
The other factor therefore has the sign of $\disc G$, so the other conic has $\#Z_\RR(G)$ cuts.
The transformation $(x,y,z,w)\mapsto(y,x,w,z)$ exchanges the conics, so we need only know whether $\tau$ vanishes.
If one or both nodes lie in $H$, the same tests as in family~$13$ apply, now with $G(t)=abt+a^2-b^2$.

\paragraph{Two tangent conics (family 21).}
For $Q_1=xy$ and $Q_2=z^2+w(x+y)$ the conics are parametrized by $[0:-u^2:uv:v^2]$ and $[-u^2:0:uv:v^2]$.
The conics are tangent at $P=[0:0:0:1]$.
The characteristic polynomials are
\[
 F(t)=\tfrac t4,\qquad 4G(t)=-d^2t^2+\big(c^2+2(a+b)d\big)t-(a-b)^2 .
\]
Thus $P$ is finite if and only if $d\ne0$, equivalently $\ord_\infty G=1$.

Suppose $P$ is finite.
Each conic has just one marked point, and interchanging $x,y$ exchanges the conics.
We therefore need only the unordered cut counts for the forms
\[
 -bu^2+cuv+dv^2,\qquad -au^2+cuv+dv^2 .
\]
The discriminants are $\Delta_b=c^2+4bd$ and $\Delta_a=c^2+4ad$, respectively.
For the two finite roots $t_1,t_2$ of $G$ we have
\[
 \disc(4G)=\Delta_a\Delta_b,\qquad t_1+t_2=\frac{\Delta_a+\Delta_b}{2d^2},\qquad
 t_1t_2=\frac{(a-b)^2}{d^2}.
\]
Nonreal roots give opposite signs for $\Delta_a,\Delta_b$.
For real roots the product $t_1t_2$ is nonnegative, so the signs of the roots determine the sign of their sum.
That sign is common to the two discriminants for distinct roots.
For a double root at least one discriminant vanishes, and the sum gives the sign of the other.

The record distinguishes $t<0$ from $t>0$ by the signatures of $M$.
For $t<0$ the two antipodal signatures are $(3,1,0)$ and $(1,3,0)$.
For $t>0$ both are $(2,2,0)$.
\begin{center}\small
\begin{tabular}{@{}lc@{\qquad}lc@{}}
\toprule
Finite roots of $G$ & Cut counts & Finite roots of $G$ & Cut counts\\
\midrule
Two distinct nonpositive roots & $(0,0)$ & A double root at $0$ & $(1,1)$\\
A negative double root & $(0,1)$ & A positive double root & $(1,2)$\\
A nonreal conjugate pair & $(0,2)$ & Two distinct nonnegative roots & $(2,2)$\\
\bottomrule
\end{tabular}
\end{center}
An uncut conic gives a loop at $P$.
A conic with $j>0$ cuts gives two rays at $P$ and $j-1$ separate open intervals.

If $P\in H$, then $d=0$ and both cut forms have the factor $u$.
For $c\ne0$ both conics have a second cut, $\rho_1=2$ and $\ord_\infty G=2$.
For $c=0$ the forms reduce to $-bu^2$ and $-au^2$.
If $\rho_1=1$, then $ab\ne0$ and the tangency is the only cut on either conic, even for $a=b$ when $G\equiv0$.
If $\rho_1=0$, one conic lies in $H$ and the other has only the cut at $P$.

\paragraph{A conic and two lines forming a triangle (family 23).}
For $Q_1=xy$ and $Q_2=y^2+z^2-w^2$, the lines $L_\pm=\{y=0,\ z=\pm w\}$ meet at $P_0=[1:0:0:0]$.
Each $L_\pm$ meets the conic $C$ in $x=0$ at $P_\pm$.
We have
\[
 F(t)=\tfrac14t^2,\qquad G(t)=-a^2+abt+\tfrac\sigma4t^2,\qquad
 \disc G=a^2(b^2+\sigma).
\]
The rank-three form $Q_2$ has projective kernel $P_0$, so $P_0$ is finite if and only if $\rho_2=3$ ($a\ne0$).
For $P_\pm$ use $\rho_1$ and $\tau$ as above.
At $t=0$ the signatures $(2,1,1)$ and $(1,2,1)$ distinguish $Q_2$ from $-Q_2$, so the record determines the sign of $\tau$.

Suppose $P_+$ and $P_-$ are finite.
In $w=1$, the test for the number $j$ of cuts on $C$ is the sign of $b^2+\sigma$.
For $\tau<0$ there is one cut on each arc.
For $\tau>0$ all cuts lie on a single arc.
To recover $j$, distinguish the two positions of $P_0$.
\begin{itemize}
\item If $P_0$ is finite, $\disc G$ has the sign of $b^2+\sigma$, so $j=\#Z_\RR(G)$.
Each $L_\pm$ gives an edge from $P_0$ to $P_\pm$ and a ray at each endpoint.
On $L_\pm$ the cut has $x/w=-(d\pm c)/a$.
The product of the two ratios has sign $\tau$, and changing the sign of $x$ reverses both signs.
\item If $P_0\in H$, the quotient $V/\RR e_x$ identifies with $V\cap\{x=0\}$.
The induced binary form is $Q_2$ on that subspace, so $j=\eta(B_2)$.
Each $L_\pm$ gives two rays at $P_\pm$.
\end{itemize}

If exactly one of $P_\pm$ lies in $H$, then $G(t)=-a^2+abt$.
If $P_0$ is finite, $b\ne0$ gives a second conic cut and $\ord_\infty G=2$, whereas $b=0$ gives no second cut and $\ord_\infty G=3$.
For $P_0\in H$, the line through the two deleted nodes lies in $H$ and $G\equiv0$.
The induced binary form on $V/\RR e_x$ vanishes at the deleted conic node.
Hence rank $\rho_2=1$ gives just that cut, and $\rho_2=2$ gives a second cut.

If both $P_\pm$ lie in $H$, then $h=ax+by$.
For $a\ne0$ the two lines form a cross at $P_0$.
The conic is a disjoint hyperbola if $\rho_1=1$ and lies in $H$ if $\rho_1=0$.
For $a=0$ the plane $H=\{y=0\}$ contains both lines and leaves a hyperbola.

\paragraph{A conic and two concurrent lines (family 26).}
Take $Q_1=yz$ and $Q_2=y^2+xz-w^2$.
The conic $C=\{y=0,\ xz=w^2\}$ and the lines $L_\pm=\{z=0,\ y=\pm w\}$ pass through $P=[1:0:0:0]$.
The parametrization $[u^2:0:v^2:uv]$ of $C$ gives the cut form $au^2+duv+cv^2$.
We have
\[
 F(t)=\tfrac14,\qquad 4G(t)=a^2t^2-2abt+b^2+4ac-d^2 .
\]
If $P$ is finite, then $a\ne0$ and $\ord_\infty G=1$.
Since $\disc(4G)=4a^2(d^2-4ac)$, the conic has $j=\#Z_\RR(G)$ cuts.
Each line contributes two rays at $P$.
The conic contributes a loop for $j=0$, two rays for $j=1$, or two rays and a separate open interval for $j=2$.

If $P\in H$, then $a=0$, $4G=b^2-d^2$ and the conic cut form is $v(du+cv)$.
The line $L_\pm$ lies in $H$ if and only if $d\pm b=0$.
Thus $G\equiv0$ detects whether $H$ contains at least one line.
Since $y,z$ are independent on $H$ exactly when $d\ne0$, we can separate the remaining cases by the rank of $yz$ on $H$.
\begin{itemize}
\item If $\rho_1=2$, then $d\ne0$, so $C$ has two cuts.
If $G\equiv0$, then $H$ contains exactly one line, up to the symmetry $y\mapsto-y$.
If $G\not\equiv0$, both lines survive.
\item If $\rho_1=1$, then $d=0$ and $bc\ne0$.
Both lines survive and the only cut on $C$ is at $P$.
\item If $\rho_1=0$, then $H=\{y=0\}$ for $G\not\equiv0$ and $H=\{z=0\}$ for $G\equiv0$.
The first plane contains $C$ and leaves both lines.
The second contains both lines and leaves $C$ with a single cut at $P$.
\end{itemize}

\subsection{Line configurations}\label{subsec:lines}
Each real line not contained in $H$ has one cut.
We need only determine which lines survive and which intersection points remain finite.

\paragraph{Four real lines (family 28).}
For $Q_1=xy$ and $Q_2=zw$, each vertex of the pair $e_x,e_y$ is joined by a line to each vertex of the pair $e_z,e_w$.
A line lies in $H$ if and only if both its vertices lie in $H$.
The numbers $v_1,v_2$ of finite vertices in the two pairs count the nonzero entries in $(a,b)$ and $(c,d)$, respectively.
Rescaling coordinates normalizes each nonzero coefficient of $h$ to $1$.
These rescalings, swaps within pairs and exchange of the pairs preserve the pencil, so only the unordered pair $\{v_1,v_2\}$ matters.

The restrictions of $z,w$ to $H$ are linearly dependent if and only if $a=b=0$.
Thus $v_1=0$ if and only if $\rho_2\le1$.
To distinguish $v_1=1$ from $v_1=2$, use
\[
 F=\tfrac1{16}\lambda^2\mu^2,\qquad G=\tfrac14\lambda\mu(ab\mu+cd\lambda).
\]
Both vertices of the first pair are finite if and only if $ab\ne0$, or equivalently $G\not\equiv0$ and $\ord_0G=1$.
The same tests with $\rho_1$ and $\ord_\infty G$ give $v_2$.

\paragraph{Two real double lines (family 32).}
For $Q_1=z^2$ and $Q_2=xy+zw$, the reduced curve $\{z=0,\ xy=0\}$ consists of two lines meeting at $P=[0:0:0:1]$.
Each line has multiplicity two in $\X$.
We have
\[
 F=\tfrac1{16}\mu^4,\qquad G=\tfrac14\mu^2\big(\mu(ab+cd)-\lambda d^2\big).
\]
For $G\not\equiv0$, both lines survive.
If $\ord_\infty G=2$, then $d\ne0$ and $P$ is finite.
If $\ord_\infty G=3$, then $d=0$ and $ab\ne0$, so both lines have their cut at $P$.

If $G\equiv0$, then $d=0$ and $ab=0$.
On $z=0$ the equation of $H$ reduces to $ax+by=0$.
If $\rho_1=1$, exactly one of $a,b$ is nonzero and the plane contains one line.
If $\rho_1=0$, then $H=\{z=0\}$ contains both lines.
Section~\ref{subsec:easy} treats the conjugate case $Q_2=x^2+y^2+zw$ (family~33).

\paragraph{A double line and two simple lines (family 35).}
For $Q_1=xw+zy$ and $Q_2=yw$, the double line $L_0=\{y=w=0\}$ meets the simple lines $L_+=\{z=w=0\}$ and $L_-=\{x=y=0\}$ at $P_+=e_x$ and $P_-=e_z$, respectively.
The symmetry $(x,y,z,w)\mapsto(z,w,x,y)$ exchanges $L_+$ and $L_-$.
The characteristic polynomials are
\[
 F=\tfrac1{16}\lambda^4,\qquad G=\tfrac14\lambda^2\big(\lambda(ad+bc)-\mu ac\big).
\]
If $G\not\equiv0$, all three lines survive.
For $\ord_0G=2$ we have $ac\ne0$, so both crossings are finite.
The substitution $(x,w)\mapsto(-x,-w)$ exchanges the two arcs of $L_0$ between the crossings and preserves the pencil.
For $\ord_0G=3$ we have $ac=0$ and $ad+bc\ne0$, so exactly one crossing is finite.

If $G\equiv0$, then $ac=ad+bc=0$.
When $\rho_2=2$, the restrictions of $y,w$ to $H$ are independent, so at least one of $a,c$ is nonzero.
By symmetry take $c\ne0$.
Then $a=b=0$, so $H$ contains only $L_+$ and $P_-$ remains finite.
When $\rho_2<2$, we have $a=c=0$ and $H$ contains $L_0$.
Restricting $yw$ to $by+dw=0$ gives rank one if $bd\ne0$, in which case both simple lines survive.
Rank zero means $b=0$ or $d=0$, so $H$ contains one simple line as well.
Section~\ref{subsec:easy} treats the conjugate case $Q_2=y^2+w^2$ (family~34).

\subsection{Local analytic types and cut determinacy}\label{subsec:cutdet}

In the reducible curves of Sections~\ref{subsec:cubic}--\ref{subsec:lines}, every irreducible component is smooth.
The singularities of $\X_{\mathrm{red}}$ are therefore the intersections of distinct components.
In families~10, 13, 18, 23 and~28 the components meet transversely in pairs, giving crunodes.
For the remaining families, we eliminate one coordinate in a chart about each intersection point.
The last column gives the local analytic type after removing multiplicities.
\begin{center}
\small
\begin{tabular}{@{}clllc@{}}
\toprule
Family & Chart & Substitution & Local equation & Type on $\X_{\mathrm{red}}$\\
\midrule
12 & $x=1$ & $w=-yz$ & $z(z-y^2)=0$ & $A_3$\\
21 & $w=1$ & $y=-x-z^2$ & $x(x+z^2)=0$ & $A_3$\\
26 & $x=1$ & $z=w^2-y^2$ & $y(w-y)(w+y)=0$ & $D_4$\\
32 & $w=1$ & $z=-xy$ & $x^2y^2=0$ & $A_1$\\
35 & $x=1$ & $w=-zy$ & $zy^2=0$ & $A_1$\\
35 & $z=1$ & $y=-xw$ & $xw^2=0$ & $A_1$\\
\bottomrule
\end{tabular}
\end{center}

\begin{proposition}[Cut determinacy]\label{prop:cut-determinacy}
Let $H$ be a real plane and let $\X$ belong to one of the families $5$, $10$, $12$, $13$, $18$, $21$, $23$, $26$, $28$, $32$ and $35$.
Up to real projective automorphisms of the model curve, the enriched joint signature record determines
\begin{enumerate}[(i)]
\item the irreducible components contained in $H$,
\item the finite real singularities of $\X_{\mathrm{red}}$, their local analytic types and branch incidences, and
\item the number of cuts on each arc between consecutive marks and on each unmarked circle of a surviving component.
\end{enumerate}
Consequently, the record determines the affine morphology.
\end{proposition}

\begin{proof}
By Lemma~\ref{lem:transfer}, we may work on the canonical models.
For family~5, Section~\ref{subsec:irreducible} treats a node at infinity and Proposition~\ref{prop:node} treats a finite node.
For the reducible curves, Sections~\ref{subsec:cubic}--\ref{subsec:lines} determine which components and intersection points lie in $H$ and count the cuts on the remaining circles and arcs.
The calculations above give the local analytic types at the finite intersections.

The surviving components inherit their degrees, multiplicities, genera and conjugation from the model.
By Lemma~\ref{lem:arc-rule}, the cut counts determine the pieces between marks.
Proposition~\ref{prop:affine-graph} identifies the marks over each finite singular point, and the two sides of each mark form one branch on the corresponding component.
This gives all the data of Definition~\ref{def:morphology}.
\end{proof}


\begin{thebibliography}{99}

\bibitem{Agr88}
A.~A. Agrachev, Homology of intersections of real quadrics, \emph{Soviet Math. Dokl.} 37 (1988), 493--496.

\bibitem{AL12}
A.~Agrachev, A.~Lerario, Systems of quadratic inequalities, \emph{Proc. Lond. Math. Soc. (3)} 105 (2012), 622--660.

\bibitem{BPR06}
S.~Basu, R.~Pollack, M.-F. Roy, \emph{Algorithms in Real Algebraic Geometry}, 2nd ed., Algorithms and Computation in Mathematics~10, Springer, Berlin, 2006.

\bibitem{BCR98}
J.~Bochnak, M.~Coste, M.-F. Roy, \emph{Real Algebraic Geometry}, Ergebnisse der Mathematik und ihrer Grenzgebiete (3)~36, Springer, Berlin, 1998.

\bibitem{BT82}
R.~Bott, L.~W. Tu, \emph{Differential Forms in Algebraic Topology}, Graduate Texts in Mathematics~82, Springer, New York, 1982.

\bibitem{CCWKE09}
Y.-K. Choi, J.-W. Chang, W.~Wang, M.-S. Kim, G.~Elber, Continuous collision detection for ellipsoids, \emph{IEEE Trans. Vis. Comput. Graph.} 15 (2009), 311--324.

\bibitem{DLLP08a}
L.~Dupont, D.~Lazard, S.~Lazard, S.~Petitjean, Near-optimal parameterization of the intersection of quadrics: I. The generic algorithm, \emph{J. Symbolic Comput.} 43 (2008), 168--191.

\bibitem{DLLP08b}
L.~Dupont, D.~Lazard, S.~Lazard, S.~Petitjean, Near-optimal parameterization of the intersection of quadrics: II. A classification of pencils, \emph{J. Symbolic Comput.} 43 (2008), 192--215.

\bibitem{DLLP08c}
L.~Dupont, D.~Lazard, S.~Lazard, S.~Petitjean, Near-optimal parameterization of the intersection of quadrics: III. Parameterizing singular intersections, \emph{J. Symbolic Comput.} 43 (2008), 216--232.

\bibitem{FNO89}
R.~T. Farouki, C.~A. Neff, M.~A. O'Conner, Automatic parsing of degenerate quadric-surface intersections, \emph{ACM Trans. Graph.} 8 (1989), 174--203.

\bibitem{Ful69}
W.~Fulton, \emph{Algebraic Curves. An Introduction to Algebraic Geometry}, W.~A.~Benjamin, New York, 1969.

\bibitem{GH81}
B.~H.~Gross, J.~Harris, Real algebraic curves, \emph{Ann. Sci. \'Ecole Norm. Sup. (4)} 14 (1981), 157--182.

\bibitem{Har77}
R.~Hartshorne, \emph{Algebraic Geometry}, Graduate Texts in Mathematics~52, Springer, New York, 1977.

\bibitem{Hat02}
A.~Hatcher, \emph{Algebraic Topology}, Cambridge University Press, Cambridge, 2002.

\bibitem{HP52}
W.~V.~D. Hodge, D.~Pedoe, \emph{Methods of Algebraic Geometry}, Vol.~II, Cambridge University Press, Cambridge, 1952.

\bibitem{JTMW20}
X.~Jia, C.~Tu, B.~Mourrain, W.~Wang, Complete classification and efficient determination of arrangements formed by two ellipsoids, \emph{ACM Trans. Graph.} 39 (2020), no.~3, Art.~27, 12~pp.

\bibitem{LR05}
P.~Lancaster, L.~Rodman, Canonical forms for Hermitian matrix pairs under strict equivalence and congruence, \emph{SIAM Rev.} 47 (2005), 407--443.

\bibitem{LPP06}
S.~Lazard, L.~M. Pe\~naranda, S.~Petitjean, Intersecting quadrics: an efficient and exact implementation, \emph{Comput. Geom.} 35 (2006), 74--99.

\bibitem{Ler12}
A.~Lerario, Convex pencils of real quadratic forms, \emph{Discrete Comput. Geom.} 48 (2012), 1025--1047.
\bibitem{Lev76}
J.~Levin, A parametric algorithm for drawing pictures of solid objects composed of quadric surfaces, \emph{Comm. ACM} 19 (1976), 555--563.

\bibitem{Lev79}
J.~Levin, Mathematical models for determining the intersections of quadric surfaces, \emph{Comput. Graph. Image Process.} 11 (1979), 73--87.

\bibitem{McC01}
J.~McCleary, \emph{A User's Guide to Spectral Sequences}, 2nd ed., Cambridge University Press, Cambridge, 2001.

\bibitem{Seg83}
C.~Segre, Studio sulle quadriche in uno spazio lineare ad un numero qualunque di dimensioni, \emph{Mem. Reale Accad. Sci. Torino (2)} 36 (1883), 3--86.

\enlargethispage{4\baselineskip}
\bibitem{SC23}
W.~Shao, F.~Chen, Topological classification of the intersection curves of two quadrics using a set of discriminants, \emph{Comput. Aided Geom. Design} 107 (2023), 102244.

\bibitem{Tho91}
R.~C. Thompson, Pencils of complex and real symmetric and skew matrices, \emph{Linear Algebra Appl.} 147 (1991), 323--371.

\bibitem{TWMW08}
C.~Tu, W.~Wang, B.~Mourrain, J.~Wang, Using signature sequences to classify intersection curves of two quadrics, Technical Report TR-2008-15, Department of Computer Science, The University of Hong Kong, 2008.
\bibitem{TWMW09}
C.~Tu, W.~Wang, B.~Mourrain, J.~Wang, Using signature sequences to classify intersection curves of two quadrics, \emph{Comput. Aided Geom. Design} 26 (2009), 317--335.

\bibitem{TWW02}
C.~Tu, W.~Wang, J.~Wang, Classifying the nonsingular intersection curve of two quadric surfaces, \emph{Geometric Modeling and Processing 2002} (Wako, Japan), IEEE Computer Society, 2002, pp.~23--32.

\bibitem{Uhl76}
F.~Uhlig, A canonical form for a pair of real symmetric matrices that generate a nonsingular pencil, \emph{Linear Algebra Appl.} 14 (1976), 189--209.

\bibitem{WGT03}
W.~Wang, R.~Goldman, C.~Tu, Enhancing Levin's method for computing quadric-surface intersections, \emph{Comput. Aided Geom. Design} 20 (2003), 401--422.

\bibitem{WJG02}
W.~Wang, B.~Joe, R.~Goldman, Computing quadric surface intersections based on an analysis of plane cubic curves, \emph{Graph. Models} 64 (2002), 335--367.

\bibitem{WWK01}
W.~Wang, J.~Wang, M.-S. Kim, An algebraic condition for the separation of two ellipsoids, \emph{Comput. Aided Geom. Design} 18 (2001), 531--539.

\bibitem{WM93}
I.~Wilf, Y.~Manor, Quadric-surface intersection curves: shape and structure, \emph{Comput.-Aided Des.} 25 (1993), 633--643.

% DOI 10.1145/3730908
\bibitem{YJWYXY25}
Y.~Yang, X.~Jia, B.~Wang, J.~Yang, S.~Xin, D.-M. Yan, Boolean operation for CAD models using a hybrid representation, \emph{ACM Trans. Graph.} 44 (2025), no.~4, Art.~114, 17~pp.
\end{thebibliography}
\end{document}